\documentclass[11pt]{amsart}
\usepackage[margin=1in]{geometry}
\usepackage{amsmath,amssymb,amsthm,mathtools}
\usepackage{booktabs,longtable,array}
\usepackage{tikz}
\usepackage{graphicx}
\usepackage{pgfplots}
\pgfplotsset{compat=1.17}
\usepackage{xcolor}
\usepackage{placeins}
\usepackage{algorithm}  \usepackage{algpseudocode}
\usepackage[colorlinks=true,linkcolor=blue!50!black,citecolor=blue!50!black,urlcolor=blue!50!black]{hyperref}
\usetikzlibrary{arrows.meta,decorations.pathreplacing,shapes.multipart,patterns}
\definecolor{oiblue}{HTML}{0072B2}
\definecolor{oivermillion}{HTML}{D55E00}
\definecolor{oiorange}{HTML}{E69F00}
\definecolor{oigreen}{HTML}{009E73}
\definecolor{oiyellow}{HTML}{F0E442}
\definecolor{oipurple}{HTML}{CC79A7}
\colorlet{chaincol}{black!65}          
\colorlet{rungcol}{oiblue}             
\colorlet{brokencol}{oivermillion}     
\colorlet{balcol}{oiorange}            
\colorlet{greencol}{oigreen}           
\colorlet{greentext}{oigreen!70!black}
\colorlet{greenfill}{oigreen!12}
\colorlet{redcell}{oivermillion!35}    
\colorlet{bluecell}{oiblue!45}         
\colorlet{redcelldark}{oivermillion!65}
\colorlet{bluecelldark}{oiblue!75}
\colorlet{yellowcell}{oiyellow!70}     
\colorlet{purplecol}{oipurple!65!black}       
\colorlet{pathcol}{oiblue}             
\colorlet{seamcol}{oiorange!85!black}  
\colorlet{seamtext}{oiorange!60!black}

\tikzset{
  pedge/.style={draw=black!70, line width=0.6pt},
  rung/.style={draw=rungcol, line width=0.6pt},
  pgold/.style={circle, fill=balcol, draw=black, line width=0.4pt, inner sep=1.6pt},
  psm/.style={circle, fill=black, inner sep=1.2pt}
}

\newtheorem{theorem}{Theorem}[section]
\newtheorem{lemma}[theorem]{Lemma}
\newtheorem{proposition}[theorem]{Proposition}

\theoremstyle{definition}
\newtheorem{definition}[theorem]{Definition}
\newtheorem{example}[theorem]{Example}

\newcommand{\Lin}{\mathcal{L}}

\newcommand{\Reg}{\mathrm{Reg}}

\title[Serendipitous Posets]{Serendipitous posets with small balance constants}
\author{Eric Dolores-Cuenca}
\address{Department of Mathematics, Yonsei University, Seoul, South Korea}
\email{eric.rubiel@yonsei.ac.kr}
\thanks{Corresponding author: Eric Dolores-Cuenca.}
\author{Jose L. Mendoza-Cortes}
\address{Department of Chemical Engineering \& Materials Science and Department of Physics \& Astronomy, Michigan State University, East Lansing, Michigan 48824, United States}
\email{jmendoza@msu.edu}

\begin{document}

\begin{abstract}
We show two results related to the search for posets with the lowest balance constant. First, we describe a poset that has the smallest balance constant on record among posets with 23 points and width 2; this disproves Peczarski's conjecture that the worst-balanced posets are ladders with broken rungs. Second, we find a family of posets whose balance constants decrease to the limit
\[
0.348843459592795\ldots,
\]
which is below all previously known constructions; its member with $82$ points already has a smaller balance constant than every previously known poset.

\end{abstract}

\maketitle
\section{Introduction}
Given  a finite partially ordered set (poset) $P$, a linear extension is a linear order compatible with the order of the poset. The set of linear extensions is denoted by $\Lin(P)$, and $e(P)=|\Lin(P)|$. For $x,y\in P$ we write $e(P;x\prec y)=\#\{L\in\Lin(P): x\prec_L y\}$ for the number of linear extensions in which $x$ comes before $y$. The balance constant of a poset is defined as $$\delta(P)=\max_{x,y,\, x\neq y}\min\Bigl\{\frac{e(P;x\prec y)}{e(P)},\frac{e(P;y\prec x)}{e(P)}\Bigr\}.$$ For $x\neq y$ we write $$\delta(P;x,y)=\min\Bigl\{\frac{e(P;x\prec y)}{e(P)},\frac{e(P;y\prec x)}{e(P)}\Bigr\},$$ so $\delta(P)$ is the largest value of $\delta(P;x,y)$.

The $\tfrac13$--$\tfrac23$ conjecture (Kislitsyn 1968~\cite{Kislitsyn}, Fredman 1976~\cite{Fredman}, Linial 1984~\cite{Linial}) states that $\delta(P)\ge\tfrac13$ for every poset $P$ that is not a chain. Recently Bai and Chan announced a reduction of the conjecture to a statement about a finite family of posets~\cite{finite}, and Heilman announced a computer-assisted proof~\cite{early}.

For every poset $P$ that is not a chain, Kahn and Saks~\cite{KS} proved $\delta(P)\ge 3/11$, and Brightwell, Felsner and Trotter~\cite{BFT} improved this to $\delta(P)\ge(5-\sqrt5)/10=0.2763\ldots$. Aires, Chan, Pak and Panova~\cite{barrier} recently improved the bound of~\cite{BFT}. Aires, Bai, Chan and Heilman~\cite{verification} subsequently announced a formal verification in Lean~4 of the bound $\delta(P)>\tfrac13+\tfrac{11}{30000}=0.3337$ for every finite poset $P$ that is not an ordinal sum of copies of $\{a\}$ and $\mathcal E=\{a,b,c\mid b<c\}$, they call these posets \emph{pagodas}. This implies the $\tfrac13$--$\tfrac23$ conjecture.
Aires and Kahn~\cite{large} showed that $\delta(P)$ tends to $1/2$ when $P$ has width $\Omega(n)$, and that $\delta(P)\ge 1/e-o(1)$ when $P$ has width $\omega(\sqrt n)$ or height $o(n)$, where $n=|P|$.

Sah~\cite{wi2} observes that the ordinal sum $P\oplus Q$ and the disjoint union $P\sqcup Q$ satisfy $\delta(P\oplus Q)=\max\{\delta(P),\delta(Q)\}$ and $\delta(P\sqcup Q)\ge\max\{\delta(P),\delta(Q)\}$. Both operations are lexicographic sums. Dolores-Cuenca, Guzm\'an-S\'aenz and Kim~\cite{lexsum} treat general lexicographic sums: for the lexicographic sum $P(Q_1,\dots,Q_n)$, in which every element $i$ of $P$ is replaced by a poset $Q_i$, they show that $\prod_i e(Q_i)$ divides $e(P(Q_1,\dots,Q_n))$ and that $\delta(P(Q_1,\dots,Q_n))\ge\max_i\delta(Q_i)$.

The worst-balanced posets with up to $13$ elements were determined in~\cite{DeLoof}, and a table of posets holding records for the minimum balance constant was computed in~\cite{table}. Gupta~\cite{cycles} extended the exhaustive computation to $14$ elements.

One of the remaining open questions is to understand the possible values of the balance constant: how close the balance constant can approach $1/3$, and for which posets. In~\cite{merging}, Aigner proved that if a width-two poset achieves $\delta(P)=1/3$, then the poset is a pagoda.  

The first goal is to report the accidental (see Section~\ref{serendipity}) discovery of a poset $Q$ (Theorem~\ref{Thm:Q}) with 23 points that is not a ladder with broken rungs and has a lower balance constant than all ladders with broken rungs with 23 points, contradicting a conjecture of Peczarski~\cite{table} and implying that posets with low balance constant are more complex than expected.

The paper~\cite{family} introduces a family of posets whose balance constants converge to $$\frac{1}{32}(93-\sqrt{6697})=0.34889999217940447360778039521887\ldots$$ Later, Sah~\cite{wi2} proved that every poset of width two that is not a pagoda satisfies $\delta(P)\geq \frac{-3+5\sqrt{17}}{52}=0.33876\dots$.

Recently, Xu~\cite{small} discovered a family with limit $$\gamma=0.3488434595928454\ldots,$$ and constructed a finite poset with balance constant $$\gamma-7.7\times10^{-37}.$$

The second goal is to report the discovery of a family of posets (Definition~\ref{def:Ua}); in Theorems~\ref{prop:limit} and~\ref{thm:main} we prove that their balance constants have limit $$\rho=0.348843459592\underline{79543062811346033569}\dots$$ The digits are underlined to help the reader compare the constant with the relevant numbers below in a colour-blind-safe way.

The member $U_3$ of the family has 82 points and already has a lower balance constant than Xu's posets:
$$\delta(U_3)=\frac{207661922230219}{595286844341620}=0.3488434595928\underline{128}\dots$$
(see Table~\ref{tab:values}). For comparison, Xu's lowest value, attained by a $248$-element poset, is $\gamma-7.7\times10^{-37}=0.3488434595928\underline{454}\ldots$.

Together with the bounds above, this narrows the question of how close the balance constant can approach $1/3$. The infimum of $\delta(P)$ over all finite posets that are not pagodas lies between $0.3337$ and $0.348843459592795\ldots$, the limit of our family; for posets of width two, it lies between Sah's bound $0.33876\ldots$ and the same limit. 
Note that Peczarski~\cite{table} asks whether there is a largest $\beta$ such that no poset has balance constant in the range $(1/3,\beta)$, and suggests that $\beta\approx0.348843$.

\subsection*{Organization of the paper}
Section~\ref{sec:n23}  presents the $23$-element poset $Q$. Section~\ref{sec:family} defines the family $U_a$, Section~\ref{sec:grid} recalls the dictionary between width-two posets and lattice paths, and Section~\ref{sec:transfer} shows the structure of the members of $U_a$. Sections~\ref{sec:closed} and~\ref{sec:limit} compute $\delta(U_a;x_1,y_1)$ and $ \rho$.  Appendix~\ref{sec:dominance} shows that no other pair is better balanced. Appendix~\ref{app:code} gives the pseudocode of the two C programs.

\section{Almost a ladder}\label{sec:n23}
Recall that a pagoda is a finite poset $P$ that is an ordinal sum of copies of $\{a\}$ and $\mathcal E=\{a,b,c\mid b<c\}$. 

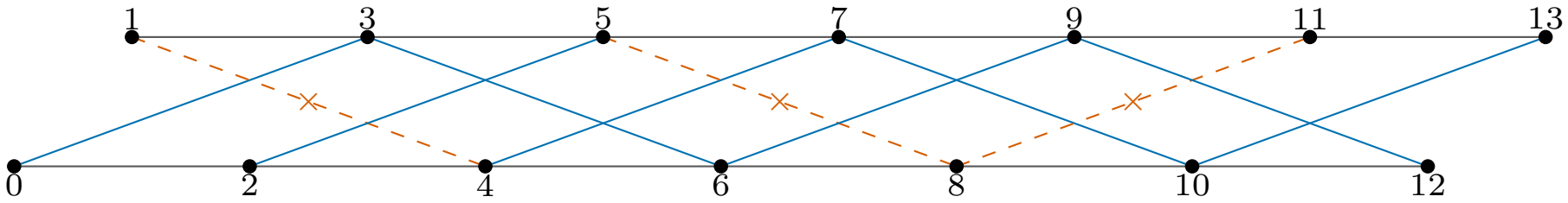
\begin{figure}[htb]
\centering
\begin{tikzpicture}[x=0.9cm,y=0.9900000000000001cm]
\draw[chaincol] (0.0,0)--(2.0,0);
\draw[chaincol] (1.0,1)--(3.0,1);
\draw[chaincol] (2.0,0)--(4.0,0);
\draw[chaincol] (3.0,1)--(5.0,1);
\draw[chaincol] (4.0,0)--(6.0,0);
\draw[chaincol] (5.0,1)--(7.0,1);
\draw[chaincol] (6.0,0)--(8.0,0);
\draw[chaincol] (7.0,1)--(9.0,1);
\draw[chaincol] (8.0,0)--(10.0,0);
\draw[chaincol] (9.0,1)--(11.0,1);
\draw[chaincol] (10.0,0)--(12.0,0);
\draw[chaincol] (11.0,1)--(13.0,1);
\draw[rungcol] (0.0,0)--(3.0,1);
\draw[brokencol,dashed] (1.0,1)--(4.0,0); \node[brokencol,font=\tiny] at (2.5,0.5) {$\times$};
\draw[rungcol] (2.0,0)--(5.0,1);
\draw[rungcol] (3.0,1)--(6.0,0);
\draw[rungcol] (4.0,0)--(7.0,1);
\draw[brokencol,dashed] (5.0,1)--(8.0,0); \node[brokencol,font=\tiny] at (6.5,0.5) {$\times$};
\draw[rungcol] (6.0,0)--(9.0,1);
\draw[rungcol] (7.0,1)--(10.0,0);
\draw[brokencol,dashed] (8.0,0)--(11.0,1); \node[brokencol,font=\tiny] at (9.5,0.5) {$\times$};
\draw[rungcol] (9.0,1)--(12.0,0);
\draw[rungcol] (10.0,0)--(13.0,1);
\node[circle,fill=black,inner sep=1.1pt] at (0.0,0) {};
\node[below,font=\tiny,inner sep=1.5pt] at (0.0,0) {0};
\node[circle,fill=black,inner sep=1.1pt] at (1.0,1) {};
\node[above,font=\tiny,inner sep=1.5pt] at (1.0,1) {1};
\node[circle,fill=black,inner sep=1.1pt] at (2.0,0) {};
\node[below,font=\tiny,inner sep=1.5pt] at (2.0,0) {2};
\node[circle,fill=black,inner sep=1.1pt] at (3.0,1) {};
\node[above,font=\tiny,inner sep=1.5pt] at (3.0,1) {3};
\node[circle,fill=black,inner sep=1.1pt] at (4.0,0) {};
\node[below,font=\tiny,inner sep=1.5pt] at (4.0,0) {4};
\node[circle,fill=black,inner sep=1.1pt] at (5.0,1) {};
\node[above,font=\tiny,inner sep=1.5pt] at (5.0,1) {5};
\node[circle,fill=black,inner sep=1.1pt] at (6.0,0) {};
\node[below,font=\tiny,inner sep=1.5pt] at (6.0,0) {6};
\node[circle,fill=black,inner sep=1.1pt] at (7.0,1) {};
\node[above,font=\tiny,inner sep=1.5pt] at (7.0,1) {7};
\node[circle,fill=black,inner sep=1.1pt] at (8.0,0) {};
\node[below,font=\tiny,inner sep=1.5pt] at (8.0,0) {8};
\node[circle,fill=black,inner sep=1.1pt] at (9.0,1) {};
\node[above,font=\tiny,inner sep=1.5pt] at (9.0,1) {9};
\node[circle,fill=black,inner sep=1.1pt] at (10.0,0) {};
\node[below,font=\tiny,inner sep=1.5pt] at (10.0,0) {10};
\node[circle,fill=black,inner sep=1.1pt] at (11.0,1) {};
\node[above,font=\tiny,inner sep=1.5pt] at (11.0,1) {11};
\node[circle,fill=black,inner sep=1.1pt] at (12.0,0) {};
\node[below,font=\tiny,inner sep=1.5pt] at (12.0,0) {12};
\node[circle,fill=black,inner sep=1.1pt] at (13.0,1) {};
\node[above,font=\tiny,inner sep=1.5pt] at (13.0,1) {13};
\end{tikzpicture}
\caption{The ladder with broken rungs $L_{14,1,5,8}$. Grey: the chain relations $i<i+2$ (even labels below, odd labels above). Blue: the rungs $i<i+3$. Red dashed with $\times$: the broken rungs $1<4$, $5<8$, $8<11$.}
\label{fig:ladder small}
\end{figure}

The \emph{ladder} $L_n$ is the poset on $\{0,1,\dots,n-1\}$ generated by the relations $i<i+2$ ($0\le i\le n-3$) and the \emph{rungs} $i<i+3$ ($0\le i\le n-4$). A \emph{ladder with broken rungs}~\cite{table} $L_{n,j_1,\dots,j_m}$ omits the rungs $j_k<j_k+3$. The even labels form one chain and the odd labels the other, so these posets have width two. Adjacent labels are always incomparable. Figure~\ref{fig:ladder small} shows a small example.

Peczarski~\cite{table} conjectured that for $n\ge12$ the worst-balanced $n$-element poset that is not an ordinal sum is a ladder with broken rungs, and for $n=23$ he lists $L_{23,1,5,8,11,14,18}$ with $\delta=28148/80675=0.3489061\ldots$.

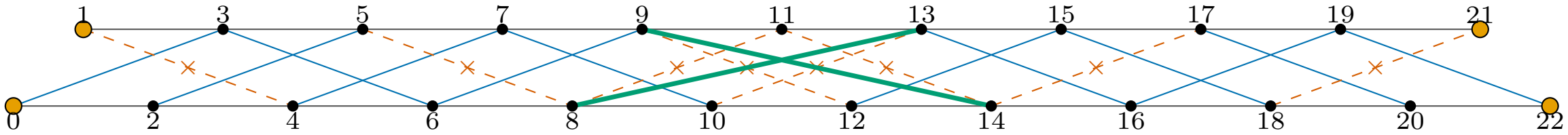
\begin{figure}[htb]
\centering
\begin{tikzpicture}[x=0.68cm,y=0.7480000000000001cm]
\draw[chaincol] (0.0,0)--(2.0,0);
\draw[chaincol] (1.0,1)--(3.0,1);
\draw[chaincol] (2.0,0)--(4.0,0);
\draw[chaincol] (3.0,1)--(5.0,1);
\draw[chaincol] (4.0,0)--(6.0,0);
\draw[chaincol] (5.0,1)--(7.0,1);
\draw[chaincol] (6.0,0)--(8.0,0);
\draw[chaincol] (7.0,1)--(9.0,1);
\draw[chaincol] (8.0,0)--(10.0,0);
\draw[chaincol] (9.0,1)--(11.0,1);
\draw[chaincol] (10.0,0)--(12.0,0);
\draw[chaincol] (11.0,1)--(13.0,1);
\draw[chaincol] (12.0,0)--(14.0,0);
\draw[chaincol] (13.0,1)--(15.0,1);
\draw[chaincol] (14.0,0)--(16.0,0);
\draw[chaincol] (15.0,1)--(17.0,1);
\draw[chaincol] (16.0,0)--(18.0,0);
\draw[chaincol] (17.0,1)--(19.0,1);
\draw[chaincol] (18.0,0)--(20.0,0);
\draw[chaincol] (19.0,1)--(21.0,1);
\draw[chaincol] (20.0,0)--(22.0,0);
\draw[rungcol] (0.0,0)--(3.0,1);
\draw[brokencol,dashed] (1.0,1)--(4.0,0); \node[brokencol,font=\tiny] at (2.5,0.5) {$\times$};
\draw[rungcol] (2.0,0)--(5.0,1);
\draw[rungcol] (3.0,1)--(6.0,0);
\draw[rungcol] (4.0,0)--(7.0,1);
\draw[brokencol,dashed] (5.0,1)--(8.0,0); \node[brokencol,font=\tiny] at (6.5,0.5) {$\times$};
\draw[rungcol] (6.0,0)--(9.0,1);
\draw[rungcol] (7.0,1)--(10.0,0);
\draw[brokencol,dashed] (8.0,0)--(11.0,1); \node[brokencol,font=\tiny] at (9.5,0.5) {$\times$};
\draw[brokencol,dashed] (9.0,1)--(12.0,0); \node[brokencol,font=\tiny] at (10.5,0.5) {$\times$};
\draw[brokencol,dashed] (10.0,0)--(13.0,1); \node[brokencol,font=\tiny] at (11.5,0.5) {$\times$};
\draw[brokencol,dashed] (11.0,1)--(14.0,0); \node[brokencol,font=\tiny] at (12.5,0.5) {$\times$};
\draw[rungcol] (12.0,0)--(15.0,1);
\draw[rungcol] (13.0,1)--(16.0,0);
\draw[brokencol,dashed] (14.0,0)--(17.0,1); \node[brokencol,font=\tiny] at (15.5,0.5) {$\times$};
\draw[rungcol] (15.0,1)--(18.0,0);
\draw[rungcol] (16.0,0)--(19.0,1);
\draw[rungcol] (17.0,1)--(20.0,0);
\draw[brokencol,dashed] (18.0,0)--(21.0,1); \node[brokencol,font=\tiny] at (19.5,0.5) {$\times$};
\draw[rungcol] (19.0,1)--(22.0,0);
\draw[greencol,line width=1.3pt] (8.0,0)--(13.0,1);
\draw[greencol,line width=1.3pt] (9.0,1)--(14.0,0);
\node[circle,fill=balcol,draw=black,line width=0.4pt,inner sep=1.6pt] at (0.0,0) {};
\node[below,font=\tiny,inner sep=1.5pt] at (0.0,0) {0};
\node[circle,fill=balcol,draw=black,line width=0.4pt,inner sep=1.6pt] at (1.0,1) {};
\node[above,font=\tiny,inner sep=1.5pt] at (1.0,1) {1};
\node[circle,fill=black,inner sep=1.1pt] at (2.0,0) {};
\node[below,font=\tiny,inner sep=1.5pt] at (2.0,0) {2};
\node[circle,fill=black,inner sep=1.1pt] at (3.0,1) {};
\node[above,font=\tiny,inner sep=1.5pt] at (3.0,1) {3};
\node[circle,fill=black,inner sep=1.1pt] at (4.0,0) {};
\node[below,font=\tiny,inner sep=1.5pt] at (4.0,0) {4};
\node[circle,fill=black,inner sep=1.1pt] at (5.0,1) {};
\node[above,font=\tiny,inner sep=1.5pt] at (5.0,1) {5};
\node[circle,fill=black,inner sep=1.1pt] at (6.0,0) {};
\node[below,font=\tiny,inner sep=1.5pt] at (6.0,0) {6};
\node[circle,fill=black,inner sep=1.1pt] at (7.0,1) {};
\node[above,font=\tiny,inner sep=1.5pt] at (7.0,1) {7};
\node[circle,fill=black,inner sep=1.1pt] at (8.0,0) {};
\node[below,font=\tiny,inner sep=1.5pt] at (8.0,0) {8};
\node[circle,fill=black,inner sep=1.1pt] at (9.0,1) {};
\node[above,font=\tiny,inner sep=1.5pt] at (9.0,1) {9};
\node[circle,fill=black,inner sep=1.1pt] at (10.0,0) {};
\node[below,font=\tiny,inner sep=1.5pt] at (10.0,0) {10};
\node[circle,fill=black,inner sep=1.1pt] at (11.0,1) {};
\node[above,font=\tiny,inner sep=1.5pt] at (11.0,1) {11};
\node[circle,fill=black,inner sep=1.1pt] at (12.0,0) {};
\node[below,font=\tiny,inner sep=1.5pt] at (12.0,0) {12};
\node[circle,fill=black,inner sep=1.1pt] at (13.0,1) {};
\node[above,font=\tiny,inner sep=1.5pt] at (13.0,1) {13};
\node[circle,fill=black,inner sep=1.1pt] at (14.0,0) {};
\node[below,font=\tiny,inner sep=1.5pt] at (14.0,0) {14};
\node[circle,fill=black,inner sep=1.1pt] at (15.0,1) {};
\node[above,font=\tiny,inner sep=1.5pt] at (15.0,1) {15};
\node[circle,fill=black,inner sep=1.1pt] at (16.0,0) {};
\node[below,font=\tiny,inner sep=1.5pt] at (16.0,0) {16};
\node[circle,fill=black,inner sep=1.1pt] at (17.0,1) {};
\node[above,font=\tiny,inner sep=1.5pt] at (17.0,1) {17};
\node[circle,fill=black,inner sep=1.1pt] at (18.0,0) {};
\node[below,font=\tiny,inner sep=1.5pt] at (18.0,0) {18};
\node[circle,fill=black,inner sep=1.1pt] at (19.0,1) {};
\node[above,font=\tiny,inner sep=1.5pt] at (19.0,1) {19};
\node[circle,fill=black,inner sep=1.1pt] at (20.0,0) {};
\node[below,font=\tiny,inner sep=1.5pt] at (20.0,0) {20};
\node[circle,fill=balcol,draw=black,line width=0.4pt,inner sep=1.6pt] at (21.0,1) {};
\node[above,font=\tiny,inner sep=1.5pt] at (21.0,1) {21};
\node[circle,fill=balcol,draw=black,line width=0.4pt,inner sep=1.6pt] at (22.0,0) {};
\node[below,font=\tiny,inner sep=1.5pt] at (22.0,0) {22};
\end{tikzpicture}
\caption{The poset $Q$, drawn as a ladder: even labels below, odd labels above, elements increasing from left to right. Grey: $i<i+2$. Blue: rungs. Red dashed with $\times$: the broken rungs $1,5,8,9,10,11,14,18$ of $L_{23,1,5,8,9,10,11,14,18}$. Green: the two braces $8<13$ and $9<14$ that make $Q$ more than a ladder. Orange: the two most balanced pairs $\{0,1\}$ and $\{21,22\}$.}
\label{fig:first record}
\end{figure}

Let $Q=L_{23,1,5,8,9,10,11,14,18}/\{8<13,\ 9<14\}$ be the ladder with broken rungs $L_{23,1,5,8,9,10,11,14,18}$ (elements labelled $0,1,\dots,22$ as in Peczarski) together with the two extra relations $8<13$ and $9<14$, closed transitively. The extra relations are ``braces'' of span five placed on two broken rungs. They are not implied by the other relations, so $Q$ is not a ladder with broken rungs in the labelling given. Figure~\ref{fig:first record} shows the Hasse diagram.

\begin{theorem}\label{Thm:Q}
    The poset $Q$ has a smaller balance constant than every ladder with broken rungs on 23 points.
\end{theorem}
\begin{proof}
    
One can directly compute (for example with  $\texttt{nx.all\_topological\_sorts}$~\cite{NX}) that 
$e(Q)=100409$, and over all $30$ incomparable pairs the largest value of $\delta(Q;p,q)$ is
\[
\delta(Q)=\frac{35030}{100409}=\frac{1130}{3239}=0.34887310898\ldots,
\]
attained at $\{0,1\}$ and at its dual pair $\{21,22\}$. Here the relabelling $v\mapsto 22-v$ reverses every relation of $Q$: it maps the rung $i<i+3$ to the rung $19-i<22-i$ and it exchanges the two braces. Hence a pair $\{p,q\}$ and its \emph{dual pair} $\{22-q,22-p\}$ satisfy $\delta(Q;p,q)=\delta(Q;22-q,22-p)$. Table~\ref{tab:n23pairs} lists the most balanced pairs.

\begin{table}[htb]
\centering\small\renewcommand{\arraystretch}{1.6}
\begin{tabular}{@{}rllll@{}}
\toprule
\# & pair & dual pair & $e(Q;p\prec q)/e(Q)$ & $\delta(Q;p,q)$\\
\midrule
 1 & $\{0,1\}$   & $\{21,22\}$ & $\tfrac{2109}{3239}$    & $\mathbf{0.348873108}$\\
 2 & $\{10,11\}$ & $\{11,12\}$ & $\tfrac{65517}{100409}$ & $0.347498730$\\
 3 & $\{5,6\}$   & $\{16,17\}$ & $\tfrac{2114}{3239}$    & $0.347329422$\\
 4 & $\{3,4\}$   & $\{18,19\}$ & $\tfrac{2135}{3239}$    & $0.340845940$\\
 5 & $\{7,8\}$   & $\{14,15\}$ & $\tfrac{2183}{3239}$    & $0.326026551$\\
 6 & $\{9,10\}$  & $\{12,13\}$ & $\tfrac{68600}{100409}$ & $0.316794311$\\
 7 & $\{1,2\}$   & $\{20,21\}$ & $\tfrac{2260}{3239}$    & $0.302253782$\\
 8 & $\{8,9\}$   & $\{13,14\}$ & $\tfrac{2277}{3239}$    & $0.297005248$\\
\bottomrule
\end{tabular}
\caption{The most balanced pairs of $Q$ ($p<q$). The values $\delta(Q;p,q)$ are truncated to nine decimals. All other pairs have $\delta(Q;p,q)<0.2640$.}
\label{tab:n23pairs}
\end{table}
 Using the program \texttt{ladder\_scan.c} (Algorithm~\ref{alg:scan}), which computes the order of each ladder by full transitive closure, we enumerated \emph{all} $2^{20}$ ladders with broken rungs on $23$ elements; the minimum of $\delta$ over those that are not ordinal sums is exactly Peczarski's value, attained only by his ladder. The same scan reproduces Peczarski's minima for $n=17,20,21$. Since
\[
\delta(Q)=0.348873108\ldots<0.348906104\ldots=\min_{L\text{ ladder},\,|L|=23}\delta(L),
\]
$Q$ is not isomorphic to any ladder with broken rungs, and the worst-balanced $23$-element poset (whatever it is) is not a ladder with broken rungs. 
\end{proof}

\section{A new family of posets }
In this section we introduce a family of posets with the lowest balance constants known to us.

\subsection{The family $U_a$}\label{sec:family}

\begin{definition}\label{def:Ua}
For $a\ge0$ let $s=8a+17$, $n=2s=16a+34$, and
\[
A_a^{\mathrm{br}}=\{6\}\cup\{8+4k:\ 0\le k\le a\},\qquad M_a=A_a^{\mathrm{br}}\cup(s+2-A_a^{\mathrm{br}}).
\]
The poset $U_a$ is the ladder with broken rungs $L_{n,B}$, where $B$ consists of the labels $\equiv1\pmod 4$ up to $n-4$ together with $\{2j-4: j\in M_a\}$.
\end{definition}

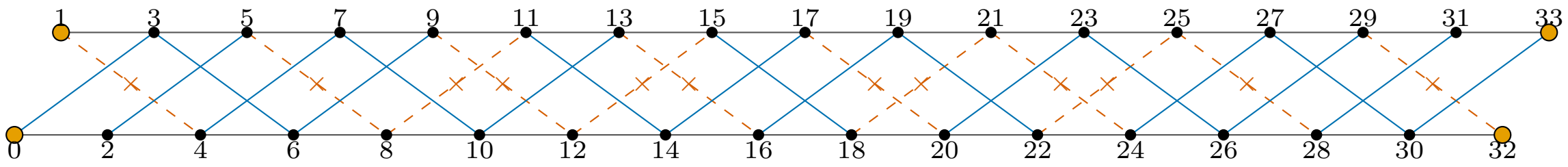
\begin{figure}[htb]
\centering
\begin{tikzpicture}[x=0.9cm,y=0.9900000000000001cm]
\draw[chaincol] (0.0,0)--(1.0,0);
\draw[chaincol] (0.5,1)--(1.5,1);
\draw[chaincol] (1.0,0)--(2.0,0);
\draw[chaincol] (1.5,1)--(2.5,1);
\draw[chaincol] (2.0,0)--(3.0,0);
\draw[chaincol] (2.5,1)--(3.5,1);
\draw[chaincol] (3.0,0)--(4.0,0);
\draw[chaincol] (3.5,1)--(4.5,1);
\draw[chaincol] (4.0,0)--(5.0,0);
\draw[chaincol] (4.5,1)--(5.5,1);
\draw[chaincol] (5.0,0)--(6.0,0);
\draw[chaincol] (5.5,1)--(6.5,1);
\draw[chaincol] (6.0,0)--(7.0,0);
\draw[chaincol] (6.5,1)--(7.5,1);
\draw[chaincol] (7.0,0)--(8.0,0);
\draw[chaincol] (7.5,1)--(8.5,1);
\draw[chaincol] (8.0,0)--(9.0,0);
\draw[chaincol] (8.5,1)--(9.5,1);
\draw[chaincol] (9.0,0)--(10.0,0);
\draw[chaincol] (9.5,1)--(10.5,1);
\draw[chaincol] (10.0,0)--(11.0,0);
\draw[chaincol] (10.5,1)--(11.5,1);
\draw[chaincol] (11.0,0)--(12.0,0);
\draw[chaincol] (11.5,1)--(12.5,1);
\draw[chaincol] (12.0,0)--(13.0,0);
\draw[chaincol] (12.5,1)--(13.5,1);
\draw[chaincol] (13.0,0)--(14.0,0);
\draw[chaincol] (13.5,1)--(14.5,1);
\draw[chaincol] (14.0,0)--(15.0,0);
\draw[chaincol] (14.5,1)--(15.5,1);
\draw[chaincol] (15.0,0)--(16.0,0);
\draw[chaincol] (15.5,1)--(16.5,1);
\draw[rungcol] (0.0,0)--(1.5,1);
\draw[brokencol,dashed] (0.5,1)--(2.0,0); \node[brokencol,font=\tiny] at (1.25,0.5) {$\times$};
\draw[rungcol] (1.0,0)--(2.5,1);
\draw[rungcol] (1.5,1)--(3.0,0);
\draw[rungcol] (2.0,0)--(3.5,1);
\draw[brokencol,dashed] (2.5,1)--(4.0,0); \node[brokencol,font=\tiny] at (3.25,0.5) {$\times$};
\draw[rungcol] (3.0,0)--(4.5,1);
\draw[rungcol] (3.5,1)--(5.0,0);
\draw[brokencol,dashed] (4.0,0)--(5.5,1); \node[brokencol,font=\tiny] at (4.75,0.5) {$\times$};
\draw[brokencol,dashed] (4.5,1)--(6.0,0); \node[brokencol,font=\tiny] at (5.25,0.5) {$\times$};
\draw[rungcol] (5.0,0)--(6.5,1);
\draw[rungcol] (5.5,1)--(7.0,0);
\draw[brokencol,dashed] (6.0,0)--(7.5,1); \node[brokencol,font=\tiny] at (6.75,0.5) {$\times$};
\draw[brokencol,dashed] (6.5,1)--(8.0,0); \node[brokencol,font=\tiny] at (7.25,0.5) {$\times$};
\draw[rungcol] (7.0,0)--(8.5,1);
\draw[rungcol] (7.5,1)--(9.0,0);
\draw[rungcol] (8.0,0)--(9.5,1);
\draw[brokencol,dashed] (8.5,1)--(10.0,0); \node[brokencol,font=\tiny] at (9.25,0.5) {$\times$};
\draw[brokencol,dashed] (9.0,0)--(10.5,1); \node[brokencol,font=\tiny] at (9.75,0.5) {$\times$};
\draw[rungcol] (9.5,1)--(11.0,0);
\draw[rungcol] (10.0,0)--(11.5,1);
\draw[brokencol,dashed] (10.5,1)--(12.0,0); \node[brokencol,font=\tiny] at (11.25,0.5) {$\times$};
\draw[brokencol,dashed] (11.0,0)--(12.5,1); \node[brokencol,font=\tiny] at (11.75,0.5) {$\times$};
\draw[rungcol] (11.5,1)--(13.0,0);
\draw[rungcol] (12.0,0)--(13.5,1);
\draw[brokencol,dashed] (12.5,1)--(14.0,0); \node[brokencol,font=\tiny] at (13.25,0.5) {$\times$};
\draw[rungcol] (13.0,0)--(14.5,1);
\draw[rungcol] (13.5,1)--(15.0,0);
\draw[rungcol] (14.0,0)--(15.5,1);
\draw[brokencol,dashed] (14.5,1)--(16.0,0); \node[brokencol,font=\tiny] at (15.25,0.5) {$\times$};
\draw[rungcol] (15.0,0)--(16.5,1);
\node[circle,fill=balcol,draw=black,line width=0.4pt,inner sep=1.6pt] at (0.0,0) {};
\node[below,font=\tiny,inner sep=1.5pt] at (0.0,0) {0};
\node[circle,fill=balcol,draw=black,line width=0.4pt,inner sep=1.6pt] at (0.5,1) {};
\node[above,font=\tiny,inner sep=1.5pt] at (0.5,1) {1};
\node[circle,fill=black,inner sep=1.1pt] at (1.0,0) {};
\node[below,font=\tiny,inner sep=1.5pt] at (1.0,0) {2};
\node[circle,fill=black,inner sep=1.1pt] at (1.5,1) {};
\node[above,font=\tiny,inner sep=1.5pt] at (1.5,1) {3};
\node[circle,fill=black,inner sep=1.1pt] at (2.0,0) {};
\node[below,font=\tiny,inner sep=1.5pt] at (2.0,0) {4};
\node[circle,fill=black,inner sep=1.1pt] at (2.5,1) {};
\node[above,font=\tiny,inner sep=1.5pt] at (2.5,1) {5};
\node[circle,fill=black,inner sep=1.1pt] at (3.0,0) {};
\node[below,font=\tiny,inner sep=1.5pt] at (3.0,0) {6};
\node[circle,fill=black,inner sep=1.1pt] at (3.5,1) {};
\node[above,font=\tiny,inner sep=1.5pt] at (3.5,1) {7};
\node[circle,fill=black,inner sep=1.1pt] at (4.0,0) {};
\node[below,font=\tiny,inner sep=1.5pt] at (4.0,0) {8};
\node[circle,fill=black,inner sep=1.1pt] at (4.5,1) {};
\node[above,font=\tiny,inner sep=1.5pt] at (4.5,1) {9};
\node[circle,fill=black,inner sep=1.1pt] at (5.0,0) {};
\node[below,font=\tiny,inner sep=1.5pt] at (5.0,0) {10};
\node[circle,fill=black,inner sep=1.1pt] at (5.5,1) {};
\node[above,font=\tiny,inner sep=1.5pt] at (5.5,1) {11};
\node[circle,fill=black,inner sep=1.1pt] at (6.0,0) {};
\node[below,font=\tiny,inner sep=1.5pt] at (6.0,0) {12};
\node[circle,fill=black,inner sep=1.1pt] at (6.5,1) {};
\node[above,font=\tiny,inner sep=1.5pt] at (6.5,1) {13};
\node[circle,fill=black,inner sep=1.1pt] at (7.0,0) {};
\node[below,font=\tiny,inner sep=1.5pt] at (7.0,0) {14};
\node[circle,fill=black,inner sep=1.1pt] at (7.5,1) {};
\node[above,font=\tiny,inner sep=1.5pt] at (7.5,1) {15};
\node[circle,fill=black,inner sep=1.1pt] at (8.0,0) {};
\node[below,font=\tiny,inner sep=1.5pt] at (8.0,0) {16};
\node[circle,fill=black,inner sep=1.1pt] at (8.5,1) {};
\node[above,font=\tiny,inner sep=1.5pt] at (8.5,1) {17};
\node[circle,fill=black,inner sep=1.1pt] at (9.0,0) {};
\node[below,font=\tiny,inner sep=1.5pt] at (9.0,0) {18};
\node[circle,fill=black,inner sep=1.1pt] at (9.5,1) {};
\node[above,font=\tiny,inner sep=1.5pt] at (9.5,1) {19};
\node[circle,fill=black,inner sep=1.1pt] at (10.0,0) {};
\node[below,font=\tiny,inner sep=1.5pt] at (10.0,0) {20};
\node[circle,fill=black,inner sep=1.1pt] at (10.5,1) {};
\node[above,font=\tiny,inner sep=1.5pt] at (10.5,1) {21};
\node[circle,fill=black,inner sep=1.1pt] at (11.0,0) {};
\node[below,font=\tiny,inner sep=1.5pt] at (11.0,0) {22};
\node[circle,fill=black,inner sep=1.1pt] at (11.5,1) {};
\node[above,font=\tiny,inner sep=1.5pt] at (11.5,1) {23};
\node[circle,fill=black,inner sep=1.1pt] at (12.0,0) {};
\node[below,font=\tiny,inner sep=1.5pt] at (12.0,0) {24};
\node[circle,fill=black,inner sep=1.1pt] at (12.5,1) {};
\node[above,font=\tiny,inner sep=1.5pt] at (12.5,1) {25};
\node[circle,fill=black,inner sep=1.1pt] at (13.0,0) {};
\node[below,font=\tiny,inner sep=1.5pt] at (13.0,0) {26};
\node[circle,fill=black,inner sep=1.1pt] at (13.5,1) {};
\node[above,font=\tiny,inner sep=1.5pt] at (13.5,1) {27};
\node[circle,fill=black,inner sep=1.1pt] at (14.0,0) {};
\node[below,font=\tiny,inner sep=1.5pt] at (14.0,0) {28};
\node[circle,fill=black,inner sep=1.1pt] at (14.5,1) {};
\node[above,font=\tiny,inner sep=1.5pt] at (14.5,1) {29};
\node[circle,fill=black,inner sep=1.1pt] at (15.0,0) {};
\node[below,font=\tiny,inner sep=1.5pt] at (15.0,0) {30};
\node[circle,fill=black,inner sep=1.1pt] at (15.5,1) {};
\node[above,font=\tiny,inner sep=1.5pt] at (15.5,1) {31};
\node[circle,fill=balcol,draw=black,line width=0.4pt,inner sep=1.6pt] at (16.0,0) {};
\node[below,font=\tiny,inner sep=1.5pt] at (16.0,0) {32};
\node[circle,fill=balcol,draw=black,line width=0.4pt,inner sep=1.6pt] at (16.5,1) {};
\node[above,font=\tiny,inner sep=1.5pt] at (16.5,1) {33};
\end{tikzpicture}
\caption{The poset $U_0$.  Grey: the chain relations $i<i+2$. Blue: rungs $i<i+3$. Red dashed with $\times$: broken rungs. The orange elements are the two most balanced pairs, $\{0,1\}$ and its dual $\{32,33\}$.}
\label{fig:ladder}
\end{figure}

For instance
\begin{align*}
U_0&=L_{34,\,1,5,8,9,12,13,17,18,21,22,25,29},\\
U_1&=L_{50,\,1,5,8,9,12,13,17,20,21,25,26,29,33,34,37,38,41,45}.
\end{align*}
Both appear in Peczarski's Table~2~\cite{table}. Figure~\ref{fig:ladder} draws $U_0$ as a ladder.

\begin{figure}[htb]
\centering
\begin{tikzpicture}[x=0.62cm,y=0.682cm]
\fill[greenfill,rounded corners=2pt] (6.4,-0.35) rectangle (11.6,1.35);
\node[greentext,font=\scriptsize] at (9.0,-0.75) {block: rungs $13$--$20$};
\fill[greenfill,rounded corners=2pt] (12.9,-0.35) rectangle (18.1,1.35);
\node[greentext,font=\scriptsize] at (15.5,-0.75) {mirror block: rungs $26$--$33$};
\draw[chaincol] (0.0,0)--(1.0,0);
\draw[chaincol] (0.5,1)--(1.5,1);
\draw[chaincol] (1.0,0)--(2.0,0);
\draw[chaincol] (1.5,1)--(2.5,1);
\draw[chaincol] (2.0,0)--(3.0,0);
\draw[chaincol] (2.5,1)--(3.5,1);
\draw[chaincol] (3.0,0)--(4.0,0);
\draw[chaincol] (3.5,1)--(4.5,1);
\draw[chaincol] (4.0,0)--(5.0,0);
\draw[chaincol] (4.5,1)--(5.5,1);
\draw[chaincol] (5.0,0)--(6.0,0);
\draw[chaincol] (5.5,1)--(6.5,1);
\draw[chaincol] (6.0,0)--(7.0,0);
\draw[chaincol] (6.5,1)--(7.5,1);
\draw[chaincol] (7.0,0)--(8.0,0);
\draw[chaincol] (7.5,1)--(8.5,1);
\draw[chaincol] (8.0,0)--(9.0,0);
\draw[chaincol] (8.5,1)--(9.5,1);
\draw[chaincol] (9.0,0)--(10.0,0);
\draw[chaincol] (9.5,1)--(10.5,1);
\draw[chaincol] (10.0,0)--(11.0,0);
\draw[chaincol] (10.5,1)--(11.5,1);
\draw[chaincol] (11.0,0)--(12.0,0);
\draw[chaincol] (11.5,1)--(12.5,1);
\draw[chaincol] (12.0,0)--(13.0,0);
\draw[chaincol] (12.5,1)--(13.5,1);
\draw[chaincol] (13.0,0)--(14.0,0);
\draw[chaincol] (13.5,1)--(14.5,1);
\draw[chaincol] (14.0,0)--(15.0,0);
\draw[chaincol] (14.5,1)--(15.5,1);
\draw[chaincol] (15.0,0)--(16.0,0);
\draw[chaincol] (15.5,1)--(16.5,1);
\draw[chaincol] (16.0,0)--(17.0,0);
\draw[chaincol] (16.5,1)--(17.5,1);
\draw[chaincol] (17.0,0)--(18.0,0);
\draw[chaincol] (17.5,1)--(18.5,1);
\draw[chaincol] (18.0,0)--(19.0,0);
\draw[chaincol] (18.5,1)--(19.5,1);
\draw[chaincol] (19.0,0)--(20.0,0);
\draw[chaincol] (19.5,1)--(20.5,1);
\draw[chaincol] (20.0,0)--(21.0,0);
\draw[chaincol] (20.5,1)--(21.5,1);
\draw[chaincol] (21.0,0)--(22.0,0);
\draw[chaincol] (21.5,1)--(22.5,1);
\draw[chaincol] (22.0,0)--(23.0,0);
\draw[chaincol] (22.5,1)--(23.5,1);
\draw[chaincol] (23.0,0)--(24.0,0);
\draw[chaincol] (23.5,1)--(24.5,1);
\draw[rungcol] (0.0,0)--(1.5,1);
\draw[brokencol,dashed] (0.5,1)--(2.0,0); \node[brokencol,font=\tiny] at (1.25,0.5) {$\times$};
\draw[rungcol] (1.0,0)--(2.5,1);
\draw[rungcol] (1.5,1)--(3.0,0);
\draw[rungcol] (2.0,0)--(3.5,1);
\draw[brokencol,dashed] (2.5,1)--(4.0,0); \node[brokencol,font=\tiny] at (3.25,0.5) {$\times$};
\draw[rungcol] (3.0,0)--(4.5,1);
\draw[rungcol] (3.5,1)--(5.0,0);
\draw[brokencol,dashed] (4.0,0)--(5.5,1); \node[brokencol,font=\tiny] at (4.75,0.5) {$\times$};
\draw[brokencol,dashed] (4.5,1)--(6.0,0); \node[brokencol,font=\tiny] at (5.25,0.5) {$\times$};
\draw[rungcol] (5.0,0)--(6.5,1);
\draw[rungcol] (5.5,1)--(7.0,0);
\draw[brokencol,dashed] (6.0,0)--(7.5,1); \node[brokencol,font=\tiny] at (6.75,0.5) {$\times$};
\draw[brokencol,dashed] (6.5,1)--(8.0,0); \node[brokencol,font=\tiny] at (7.25,0.5) {$\times$};
\draw[rungcol] (7.0,0)--(8.5,1);
\draw[rungcol] (7.5,1)--(9.0,0);
\draw[rungcol] (8.0,0)--(9.5,1);
\draw[brokencol,dashed] (8.5,1)--(10.0,0); \node[brokencol,font=\tiny] at (9.25,0.5) {$\times$};
\draw[rungcol] (9.0,0)--(10.5,1);
\draw[rungcol] (9.5,1)--(11.0,0);
\draw[brokencol,dashed] (10.0,0)--(11.5,1); \node[brokencol,font=\tiny] at (10.75,0.5) {$\times$};
\draw[brokencol,dashed] (10.5,1)--(12.0,0); \node[brokencol,font=\tiny] at (11.25,0.5) {$\times$};
\draw[rungcol] (11.0,0)--(12.5,1);
\draw[rungcol] (11.5,1)--(13.0,0);
\draw[rungcol] (12.0,0)--(13.5,1);
\draw[brokencol,dashed] (12.5,1)--(14.0,0); \node[brokencol,font=\tiny] at (13.25,0.5) {$\times$};
\draw[brokencol,dashed] (13.0,0)--(14.5,1); \node[brokencol,font=\tiny] at (13.75,0.5) {$\times$};
\draw[rungcol] (13.5,1)--(15.0,0);
\draw[rungcol] (14.0,0)--(15.5,1);
\draw[brokencol,dashed] (14.5,1)--(16.0,0); \node[brokencol,font=\tiny] at (15.25,0.5) {$\times$};
\draw[rungcol] (15.0,0)--(16.5,1);
\draw[rungcol] (15.5,1)--(17.0,0);
\draw[rungcol] (16.0,0)--(17.5,1);
\draw[brokencol,dashed] (16.5,1)--(18.0,0); \node[brokencol,font=\tiny] at (17.25,0.5) {$\times$};
\draw[brokencol,dashed] (17.0,0)--(18.5,1); \node[brokencol,font=\tiny] at (17.75,0.5) {$\times$};
\draw[rungcol] (17.5,1)--(19.0,0);
\draw[rungcol] (18.0,0)--(19.5,1);
\draw[brokencol,dashed] (18.5,1)--(20.0,0); \node[brokencol,font=\tiny] at (19.25,0.5) {$\times$};
\draw[brokencol,dashed] (19.0,0)--(20.5,1); \node[brokencol,font=\tiny] at (19.75,0.5) {$\times$};
\draw[rungcol] (19.5,1)--(21.0,0);
\draw[rungcol] (20.0,0)--(21.5,1);
\draw[brokencol,dashed] (20.5,1)--(22.0,0); \node[brokencol,font=\tiny] at (21.25,0.5) {$\times$};
\draw[rungcol] (21.0,0)--(22.5,1);
\draw[rungcol] (21.5,1)--(23.0,0);
\draw[rungcol] (22.0,0)--(23.5,1);
\draw[brokencol,dashed] (22.5,1)--(24.0,0); \node[brokencol,font=\tiny] at (23.25,0.5) {$\times$};
\draw[rungcol] (23.0,0)--(24.5,1);
\node[circle,fill=balcol,draw=black,line width=0.4pt,inner sep=1.6pt] at (0.0,0) {};
\node[below,font=\tiny,inner sep=1.5pt] at (0.0,0) {0};
\node[circle,fill=balcol,draw=black,line width=0.4pt,inner sep=1.6pt] at (0.5,1) {};
\node[above,font=\tiny,inner sep=1.5pt] at (0.5,1) {1};
\node[circle,fill=black,inner sep=1.1pt] at (1.0,0) {};
\node[below,font=\tiny,inner sep=1.5pt] at (1.0,0) {2};
\node[circle,fill=black,inner sep=1.1pt] at (1.5,1) {};
\node[above,font=\tiny,inner sep=1.5pt] at (1.5,1) {3};
\node[circle,fill=black,inner sep=1.1pt] at (2.0,0) {};
\node[below,font=\tiny,inner sep=1.5pt] at (2.0,0) {4};
\node[circle,fill=black,inner sep=1.1pt] at (2.5,1) {};
\node[above,font=\tiny,inner sep=1.5pt] at (2.5,1) {5};
\node[circle,fill=black,inner sep=1.1pt] at (3.0,0) {};
\node[below,font=\tiny,inner sep=1.5pt] at (3.0,0) {6};
\node[circle,fill=black,inner sep=1.1pt] at (3.5,1) {};
\node[above,font=\tiny,inner sep=1.5pt] at (3.5,1) {7};
\node[circle,fill=black,inner sep=1.1pt] at (4.0,0) {};
\node[below,font=\tiny,inner sep=1.5pt] at (4.0,0) {8};
\node[circle,fill=black,inner sep=1.1pt] at (4.5,1) {};
\node[above,font=\tiny,inner sep=1.5pt] at (4.5,1) {9};
\node[circle,fill=black,inner sep=1.1pt] at (5.0,0) {};
\node[below,font=\tiny,inner sep=1.5pt] at (5.0,0) {10};
\node[circle,fill=black,inner sep=1.1pt] at (5.5,1) {};
\node[above,font=\tiny,inner sep=1.5pt] at (5.5,1) {11};
\node[circle,fill=black,inner sep=1.1pt] at (6.0,0) {};
\node[below,font=\tiny,inner sep=1.5pt] at (6.0,0) {12};
\node[circle,fill=black,inner sep=1.1pt] at (6.5,1) {};
\node[above,font=\tiny,inner sep=1.5pt] at (6.5,1) {13};
\node[circle,fill=black,inner sep=1.1pt] at (7.0,0) {};
\node[below,font=\tiny,inner sep=1.5pt] at (7.0,0) {14};
\node[circle,fill=black,inner sep=1.1pt] at (7.5,1) {};
\node[above,font=\tiny,inner sep=1.5pt] at (7.5,1) {15};
\node[circle,fill=black,inner sep=1.1pt] at (8.0,0) {};
\node[below,font=\tiny,inner sep=1.5pt] at (8.0,0) {16};
\node[circle,fill=black,inner sep=1.1pt] at (8.5,1) {};
\node[above,font=\tiny,inner sep=1.5pt] at (8.5,1) {17};
\node[circle,fill=black,inner sep=1.1pt] at (9.0,0) {};
\node[below,font=\tiny,inner sep=1.5pt] at (9.0,0) {18};
\node[circle,fill=black,inner sep=1.1pt] at (9.5,1) {};
\node[above,font=\tiny,inner sep=1.5pt] at (9.5,1) {19};
\node[circle,fill=black,inner sep=1.1pt] at (10.0,0) {};
\node[below,font=\tiny,inner sep=1.5pt] at (10.0,0) {20};
\node[circle,fill=black,inner sep=1.1pt] at (10.5,1) {};
\node[above,font=\tiny,inner sep=1.5pt] at (10.5,1) {21};
\node[circle,fill=black,inner sep=1.1pt] at (11.0,0) {};
\node[below,font=\tiny,inner sep=1.5pt] at (11.0,0) {22};
\node[circle,fill=black,inner sep=1.1pt] at (11.5,1) {};
\node[above,font=\tiny,inner sep=1.5pt] at (11.5,1) {23};
\node[circle,fill=black,inner sep=1.1pt] at (12.0,0) {};
\node[below,font=\tiny,inner sep=1.5pt] at (12.0,0) {24};
\node[circle,fill=black,inner sep=1.1pt] at (12.5,1) {};
\node[above,font=\tiny,inner sep=1.5pt] at (12.5,1) {25};
\node[circle,fill=black,inner sep=1.1pt] at (13.0,0) {};
\node[below,font=\tiny,inner sep=1.5pt] at (13.0,0) {26};
\node[circle,fill=black,inner sep=1.1pt] at (13.5,1) {};
\node[above,font=\tiny,inner sep=1.5pt] at (13.5,1) {27};
\node[circle,fill=black,inner sep=1.1pt] at (14.0,0) {};
\node[below,font=\tiny,inner sep=1.5pt] at (14.0,0) {28};
\node[circle,fill=black,inner sep=1.1pt] at (14.5,1) {};
\node[above,font=\tiny,inner sep=1.5pt] at (14.5,1) {29};
\node[circle,fill=black,inner sep=1.1pt] at (15.0,0) {};
\node[below,font=\tiny,inner sep=1.5pt] at (15.0,0) {30};
\node[circle,fill=black,inner sep=1.1pt] at (15.5,1) {};
\node[above,font=\tiny,inner sep=1.5pt] at (15.5,1) {31};
\node[circle,fill=black,inner sep=1.1pt] at (16.0,0) {};
\node[below,font=\tiny,inner sep=1.5pt] at (16.0,0) {32};
\node[circle,fill=black,inner sep=1.1pt] at (16.5,1) {};
\node[above,font=\tiny,inner sep=1.5pt] at (16.5,1) {33};
\node[circle,fill=black,inner sep=1.1pt] at (17.0,0) {};
\node[below,font=\tiny,inner sep=1.5pt] at (17.0,0) {34};
\node[circle,fill=black,inner sep=1.1pt] at (17.5,1) {};
\node[above,font=\tiny,inner sep=1.5pt] at (17.5,1) {35};
\node[circle,fill=black,inner sep=1.1pt] at (18.0,0) {};
\node[below,font=\tiny,inner sep=1.5pt] at (18.0,0) {36};
\node[circle,fill=black,inner sep=1.1pt] at (18.5,1) {};
\node[above,font=\tiny,inner sep=1.5pt] at (18.5,1) {37};
\node[circle,fill=black,inner sep=1.1pt] at (19.0,0) {};
\node[below,font=\tiny,inner sep=1.5pt] at (19.0,0) {38};
\node[circle,fill=black,inner sep=1.1pt] at (19.5,1) {};
\node[above,font=\tiny,inner sep=1.5pt] at (19.5,1) {39};
\node[circle,fill=black,inner sep=1.1pt] at (20.0,0) {};
\node[below,font=\tiny,inner sep=1.5pt] at (20.0,0) {40};
\node[circle,fill=black,inner sep=1.1pt] at (20.5,1) {};
\node[above,font=\tiny,inner sep=1.5pt] at (20.5,1) {41};
\node[circle,fill=black,inner sep=1.1pt] at (21.0,0) {};
\node[below,font=\tiny,inner sep=1.5pt] at (21.0,0) {42};
\node[circle,fill=black,inner sep=1.1pt] at (21.5,1) {};
\node[above,font=\tiny,inner sep=1.5pt] at (21.5,1) {43};
\node[circle,fill=black,inner sep=1.1pt] at (22.0,0) {};
\node[below,font=\tiny,inner sep=1.5pt] at (22.0,0) {44};
\node[circle,fill=black,inner sep=1.1pt] at (22.5,1) {};
\node[above,font=\tiny,inner sep=1.5pt] at (22.5,1) {45};
\node[circle,fill=black,inner sep=1.1pt] at (23.0,0) {};
\node[below,font=\tiny,inner sep=1.5pt] at (23.0,0) {46};
\node[circle,fill=black,inner sep=1.1pt] at (23.5,1) {};
\node[above,font=\tiny,inner sep=1.5pt] at (23.5,1) {47};
\node[circle,fill=balcol,draw=black,line width=0.4pt,inner sep=1.6pt] at (24.0,0) {};
\node[below,font=\tiny,inner sep=1.5pt] at (24.0,0) {48};
\node[circle,fill=balcol,draw=black,line width=0.4pt,inner sep=1.6pt] at (24.5,1) {};
\node[above,font=\tiny,inner sep=1.5pt] at (24.5,1) {49};
\end{tikzpicture}
\caption{The poset $U_1$. Each step $U_a\to U_{a+1}$ inserts another copy of the rungs in the left green piece, and of the mirrored rungs in the right green piece.  Orange: the most balanced pairs $\{0,1\}$ and $\{48,49\}$.}
\label{fig:ladder U1}
\end{figure}
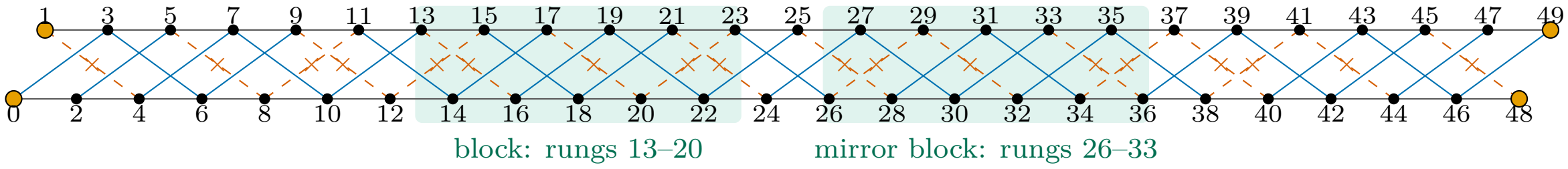

Here is the rule to construct the elements of the family. Write the rungs of a ladder as a word in two letters, rung or broken. The word of $U_{a+1}$ is obtained from the word of $U_a$ by inserting one fixed $8$-letter word after the first $13$ rungs, and its reverse at the mirror position. Figure~\ref{fig:ladder U1} shades the two inserted pieces in $U_1$. Inserting $8$ rungs adds $8$ labels, so each step adds $16$ elements.

\begin{table}[htb]
\centering\small
\renewcommand{\arraystretch}{1.25}
{\scriptsize\begin{tabular}{@{}rrllll@{}}
\toprule
$a$ & $n$ & $M_a$ & $e(U_a)$ & $\delta(U_a)$ & decimal\\
\midrule
0 & 34 & $6,8,11,13$ & $28536336$ & $69130/198169$ & $0.3488436637415539$ \\
1 & 50 & $6,8,12,15,19,21$ & $112223608848$ & $1087457557/3117322468$ & $0.3488434604257309$ \\
2 & 66 & $6,8,12,16,19,23,27,29$ & $441366082078032$ & $52800984575/151360110452$ & $0.3488434595966054$ \\
3 & 82 & $6,8,12,16,20,23,27,31,35,37$ & $1735856438100163920$ & $207661922230219/595286844341620$ & $0.3488434595928128$ \\
\bottomrule
\end{tabular}}
\caption{The first members of the family. Decimals are truncated.}
\label{tab:values}
\end{table}

\begin{figure}[tbp]
\centering
\begin{tikzpicture}
\node[font=\scriptsize,anchor=west,align=left] at (0,0.28) {$k=8m{+}8$\\2 ideals};
\draw[chaincol] (2.45,0.55)--(3.13,0.55);
\draw[chaincol] (2.79,0.00)--(3.47,0.00);
\draw[chaincol] (3.13,0.55)--(3.81,0.55);
\draw[chaincol] (3.47,0.00)--(4.15,0.00);
\draw[chaincol] (3.81,0.55)--(4.49,0.55);
\draw[chaincol] (4.15,0.00)--(4.83,0.00);
\draw[chaincol] (4.49,0.55)--(5.17,0.55);
\draw[rungcol] (2.45,0.55)--(3.47,0.00);
\draw[rungcol] (3.47,0.00)--(4.49,0.55);
\draw[rungcol] (3.81,0.55)--(4.83,0.00);
\draw[rungcol] (4.15,0.00)--(5.17,0.55);
\node[circle,draw=black,fill=black,inner sep=1.05pt] at (2.45,0.55) {};
\node[above,font=\tiny,inner sep=1pt] at (2.45,0.55) {$k{-}5$};
\node[circle,draw=black,fill=black,inner sep=1.05pt] at (2.79,0.00) {};
\node[below,font=\tiny,inner sep=1pt] at (2.79,0.00) {$k{-}4$};
\node[circle,draw=black,fill=black,inner sep=1.05pt] at (3.13,0.55) {};
\node[above,font=\tiny,inner sep=1pt] at (3.13,0.55) {$k{-}3$};
\node[circle,draw=black,fill=black,inner sep=1.05pt] at (3.47,0.00) {};
\node[below,font=\tiny,inner sep=1pt] at (3.47,0.00) {$k{-}2$};
\node[circle,draw=black,fill=black,inner sep=1.05pt] at (3.81,0.55) {};
\node[above,font=\tiny,inner sep=1pt] at (3.81,0.55) {$k{-}1$};
\node[circle,draw=black,fill=white,inner sep=1.05pt] at (4.15,0.00) {};
\node[below,font=\tiny,inner sep=1pt] at (4.15,0.00) {$k$};
\node[circle,draw=black,fill=white,inner sep=1.05pt] at (4.49,0.55) {};
\node[above,font=\tiny,inner sep=1pt] at (4.49,0.55) {$k{+}1$};
\node[circle,draw=black,fill=white,inner sep=1.05pt] at (4.83,0.00) {};
\node[below,font=\tiny,inner sep=1pt] at (4.83,0.00) {$k{+}2$};
\node[circle,draw=black,fill=white,inner sep=1.05pt] at (5.17,0.55) {};
\node[above,font=\tiny,inner sep=1pt] at (5.17,0.55) {$k{+}3$};
\node[font=\tiny,anchor=south] at (3.81,0.85) {$i-j=0$};
\draw[chaincol] (5.65,0.55)--(6.33,0.55);
\draw[chaincol] (5.99,0.00)--(6.67,0.00);
\draw[chaincol] (6.33,0.55)--(7.01,0.55);
\draw[chaincol] (6.67,0.00)--(7.35,0.00);
\draw[chaincol] (7.01,0.55)--(7.69,0.55);
\draw[chaincol] (7.35,0.00)--(8.03,0.00);
\draw[chaincol] (7.69,0.55)--(8.37,0.55);
\draw[rungcol] (5.65,0.55)--(6.67,0.00);
\draw[rungcol] (6.67,0.00)--(7.69,0.55);
\draw[rungcol] (7.01,0.55)--(8.03,0.00);
\draw[rungcol] (7.35,0.00)--(8.37,0.55);
\node[circle,draw=black,fill=black,inner sep=1.05pt] at (5.65,0.55) {};
\node[circle,draw=black,fill=black,inner sep=1.05pt] at (5.99,0.00) {};
\node[circle,draw=black,fill=black,inner sep=1.05pt] at (6.33,0.55) {};
\node[circle,draw=black,fill=black,inner sep=1.05pt] at (6.67,0.00) {};
\node[circle,draw=black,fill=white,inner sep=1.05pt] at (7.01,0.55) {};
\node[circle,draw=black,fill=black,inner sep=1.05pt] at (7.35,0.00) {};
\node[circle,draw=black,fill=white,inner sep=1.05pt] at (7.69,0.55) {};
\node[circle,draw=black,fill=white,inner sep=1.05pt] at (8.03,0.00) {};
\node[circle,draw=black,fill=white,inner sep=1.05pt] at (8.37,0.55) {};
\node[font=\tiny,anchor=south] at (7.01,0.85) {$i-j=2$};
\draw[gray,dashed] (8.55,-0.25)--(8.55,1.00);
\draw[chaincol] (8.85,0.55)--(9.53,0.55);
\draw[chaincol] (9.19,0.00)--(9.87,0.00);
\draw[chaincol] (9.53,0.55)--(10.21,0.55);
\draw[chaincol] (9.87,0.00)--(10.55,0.00);
\draw[chaincol] (10.21,0.55)--(10.89,0.55);
\draw[chaincol] (10.55,0.00)--(11.23,0.00);
\draw[chaincol] (10.89,0.55)--(11.57,0.55);
\draw[rungcol] (8.85,0.55)--(9.87,0.00);
\draw[brokencol,line width=1.3pt] (9.87,0.00)--(10.89,0.55);
\draw[rungcol] (10.21,0.55)--(11.23,0.00);
\draw[rungcol] (10.55,0.00)--(11.57,0.55);
\node[circle,draw=black,fill=black,inner sep=1.05pt] at (8.85,0.55) {};
\node[circle,draw=black,fill=black,inner sep=1.05pt] at (9.19,0.00) {};
\node[circle,draw=black,fill=black,inner sep=1.05pt] at (9.53,0.55) {};
\node[circle,draw=black,fill=white,inner sep=1.05pt] at (9.87,0.00) {};
\node[circle,draw=black,fill=black,inner sep=1.05pt] at (10.21,0.55) {};
\node[circle,draw=black,fill=white,inner sep=1.05pt] at (10.55,0.00) {};
\node[circle,draw=black,fill=black,inner sep=1.05pt] at (10.89,0.55) {};
\node[circle,draw=black,fill=white,inner sep=1.05pt] at (11.23,0.00) {};
\node[circle,draw=black,fill=white,inner sep=1.05pt] at (11.57,0.55) {};
\node[font=\tiny,anchor=south] at (10.21,0.85) {$i-j=-2$: not an ideal};
\draw[chaincol] (12.05,0.55)--(12.73,0.55);
\draw[chaincol] (12.39,0.00)--(13.07,0.00);
\draw[chaincol] (12.73,0.55)--(13.41,0.55);
\draw[chaincol] (13.07,0.00)--(13.75,0.00);
\draw[chaincol] (13.41,0.55)--(14.09,0.55);
\draw[chaincol] (13.75,0.00)--(14.43,0.00);
\draw[chaincol] (14.09,0.55)--(14.77,0.55);
\draw[rungcol] (12.05,0.55)--(13.07,0.00);
\draw[rungcol] (13.07,0.00)--(14.09,0.55);
\draw[brokencol,line width=1.3pt] (13.41,0.55)--(14.43,0.00);
\draw[rungcol] (13.75,0.00)--(14.77,0.55);
\node[circle,draw=black,fill=black,inner sep=1.05pt] at (12.05,0.55) {};
\node[circle,draw=black,fill=black,inner sep=1.05pt] at (12.39,0.00) {};
\node[circle,draw=black,fill=white,inner sep=1.05pt] at (12.73,0.55) {};
\node[circle,draw=black,fill=black,inner sep=1.05pt] at (13.07,0.00) {};
\node[circle,draw=black,fill=white,inner sep=1.05pt] at (13.41,0.55) {};
\node[circle,draw=black,fill=black,inner sep=1.05pt] at (13.75,0.00) {};
\node[circle,draw=black,fill=white,inner sep=1.05pt] at (14.09,0.55) {};
\node[circle,draw=black,fill=black,inner sep=1.05pt] at (14.43,0.00) {};
\node[circle,draw=black,fill=white,inner sep=1.05pt] at (14.77,0.55) {};
\node[font=\tiny,anchor=south] at (13.41,0.85) {$i-j=4$: not an ideal};
\node[font=\scriptsize,anchor=west,align=left] at (0,-1.44) {$k=8m{+}9$\\2 ideals};
\draw[chaincol] (2.45,-1.72)--(3.13,-1.72);
\draw[chaincol] (2.79,-1.17)--(3.47,-1.17);
\draw[chaincol] (3.13,-1.72)--(3.81,-1.72);
\draw[chaincol] (3.47,-1.17)--(4.15,-1.17);
\draw[chaincol] (3.81,-1.72)--(4.49,-1.72);
\draw[chaincol] (4.15,-1.17)--(4.83,-1.17);
\draw[chaincol] (4.49,-1.72)--(5.17,-1.72);
\draw[rungcol] (3.13,-1.72)--(4.15,-1.17);
\draw[rungcol] (3.47,-1.17)--(4.49,-1.72);
\draw[rungcol] (3.81,-1.72)--(4.83,-1.17);
\node[circle,draw=black,fill=black,inner sep=1.05pt] at (2.45,-1.72) {};
\node[below,font=\tiny,inner sep=1pt] at (2.45,-1.72) {$k{-}5$};
\node[circle,draw=black,fill=black,inner sep=1.05pt] at (2.79,-1.17) {};
\node[above,font=\tiny,inner sep=1pt] at (2.79,-1.17) {$k{-}4$};
\node[circle,draw=black,fill=black,inner sep=1.05pt] at (3.13,-1.72) {};
\node[below,font=\tiny,inner sep=1pt] at (3.13,-1.72) {$k{-}3$};
\node[circle,draw=black,fill=black,inner sep=1.05pt] at (3.47,-1.17) {};
\node[above,font=\tiny,inner sep=1pt] at (3.47,-1.17) {$k{-}2$};
\node[circle,draw=black,fill=white,inner sep=1.05pt] at (3.81,-1.72) {};
\node[below,font=\tiny,inner sep=1pt] at (3.81,-1.72) {$k{-}1$};
\node[circle,draw=black,fill=black,inner sep=1.05pt] at (4.15,-1.17) {};
\node[above,font=\tiny,inner sep=1pt] at (4.15,-1.17) {$k$};
\node[circle,draw=black,fill=white,inner sep=1.05pt] at (4.49,-1.72) {};
\node[below,font=\tiny,inner sep=1pt] at (4.49,-1.72) {$k{+}1$};
\node[circle,draw=black,fill=white,inner sep=1.05pt] at (4.83,-1.17) {};
\node[above,font=\tiny,inner sep=1pt] at (4.83,-1.17) {$k{+}2$};
\node[circle,draw=black,fill=white,inner sep=1.05pt] at (5.17,-1.72) {};
\node[below,font=\tiny,inner sep=1pt] at (5.17,-1.72) {$k{+}3$};
\node[font=\tiny,anchor=south] at (3.81,-0.87) {$i-j=-1$};
\draw[chaincol] (5.65,-1.72)--(6.33,-1.72);
\draw[chaincol] (5.99,-1.17)--(6.67,-1.17);
\draw[chaincol] (6.33,-1.72)--(7.01,-1.72);
\draw[chaincol] (6.67,-1.17)--(7.35,-1.17);
\draw[chaincol] (7.01,-1.72)--(7.69,-1.72);
\draw[chaincol] (7.35,-1.17)--(8.03,-1.17);
\draw[chaincol] (7.69,-1.72)--(8.37,-1.72);
\draw[rungcol] (6.33,-1.72)--(7.35,-1.17);
\draw[rungcol] (6.67,-1.17)--(7.69,-1.72);
\draw[rungcol] (7.01,-1.72)--(8.03,-1.17);
\node[circle,draw=black,fill=black,inner sep=1.05pt] at (5.65,-1.72) {};
\node[circle,draw=black,fill=black,inner sep=1.05pt] at (5.99,-1.17) {};
\node[circle,draw=black,fill=black,inner sep=1.05pt] at (6.33,-1.72) {};
\node[circle,draw=black,fill=black,inner sep=1.05pt] at (6.67,-1.17) {};
\node[circle,draw=black,fill=black,inner sep=1.05pt] at (7.01,-1.72) {};
\node[circle,draw=black,fill=white,inner sep=1.05pt] at (7.35,-1.17) {};
\node[circle,draw=black,fill=white,inner sep=1.05pt] at (7.69,-1.72) {};
\node[circle,draw=black,fill=white,inner sep=1.05pt] at (8.03,-1.17) {};
\node[circle,draw=black,fill=white,inner sep=1.05pt] at (8.37,-1.72) {};
\node[font=\tiny,anchor=south] at (7.01,-0.87) {$i-j=1$};
\node[font=\scriptsize,anchor=west,align=left] at (0,-3.17) {$k=8m{+}10$\\2 ideals};
\draw[chaincol] (2.45,-2.89)--(3.13,-2.89);
\draw[chaincol] (2.79,-3.44)--(3.47,-3.44);
\draw[chaincol] (3.13,-2.89)--(3.81,-2.89);
\draw[chaincol] (3.47,-3.44)--(4.15,-3.44);
\draw[chaincol] (3.81,-2.89)--(4.49,-2.89);
\draw[chaincol] (4.15,-3.44)--(4.83,-3.44);
\draw[chaincol] (4.49,-2.89)--(5.17,-2.89);
\draw[rungcol] (2.79,-3.44)--(3.81,-2.89);
\draw[rungcol] (3.13,-2.89)--(4.15,-3.44);
\draw[rungcol] (3.47,-3.44)--(4.49,-2.89);
\draw[rungcol] (4.15,-3.44)--(5.17,-2.89);
\node[circle,draw=black,fill=black,inner sep=1.05pt] at (2.45,-2.89) {};
\node[above,font=\tiny,inner sep=1pt] at (2.45,-2.89) {$k{-}5$};
\node[circle,draw=black,fill=black,inner sep=1.05pt] at (2.79,-3.44) {};
\node[below,font=\tiny,inner sep=1pt] at (2.79,-3.44) {$k{-}4$};
\node[circle,draw=black,fill=black,inner sep=1.05pt] at (3.13,-2.89) {};
\node[above,font=\tiny,inner sep=1pt] at (3.13,-2.89) {$k{-}3$};
\node[circle,draw=black,fill=black,inner sep=1.05pt] at (3.47,-3.44) {};
\node[below,font=\tiny,inner sep=1pt] at (3.47,-3.44) {$k{-}2$};
\node[circle,draw=black,fill=black,inner sep=1.05pt] at (3.81,-2.89) {};
\node[above,font=\tiny,inner sep=1pt] at (3.81,-2.89) {$k{-}1$};
\node[circle,draw=black,fill=white,inner sep=1.05pt] at (4.15,-3.44) {};
\node[below,font=\tiny,inner sep=1pt] at (4.15,-3.44) {$k$};
\node[circle,draw=black,fill=white,inner sep=1.05pt] at (4.49,-2.89) {};
\node[above,font=\tiny,inner sep=1pt] at (4.49,-2.89) {$k{+}1$};
\node[circle,draw=black,fill=white,inner sep=1.05pt] at (4.83,-3.44) {};
\node[below,font=\tiny,inner sep=1pt] at (4.83,-3.44) {$k{+}2$};
\node[circle,draw=black,fill=white,inner sep=1.05pt] at (5.17,-2.89) {};
\node[above,font=\tiny,inner sep=1pt] at (5.17,-2.89) {$k{+}3$};
\node[font=\tiny,anchor=south] at (3.81,-2.59) {$i-j=0$};
\draw[chaincol] (5.65,-2.89)--(6.33,-2.89);
\draw[chaincol] (5.99,-3.44)--(6.67,-3.44);
\draw[chaincol] (6.33,-2.89)--(7.01,-2.89);
\draw[chaincol] (6.67,-3.44)--(7.35,-3.44);
\draw[chaincol] (7.01,-2.89)--(7.69,-2.89);
\draw[chaincol] (7.35,-3.44)--(8.03,-3.44);
\draw[chaincol] (7.69,-2.89)--(8.37,-2.89);
\draw[rungcol] (5.99,-3.44)--(7.01,-2.89);
\draw[rungcol] (6.33,-2.89)--(7.35,-3.44);
\draw[rungcol] (6.67,-3.44)--(7.69,-2.89);
\draw[rungcol] (7.35,-3.44)--(8.37,-2.89);
\node[circle,draw=black,fill=black,inner sep=1.05pt] at (5.65,-2.89) {};
\node[circle,draw=black,fill=black,inner sep=1.05pt] at (5.99,-3.44) {};
\node[circle,draw=black,fill=black,inner sep=1.05pt] at (6.33,-2.89) {};
\node[circle,draw=black,fill=black,inner sep=1.05pt] at (6.67,-3.44) {};
\node[circle,draw=black,fill=white,inner sep=1.05pt] at (7.01,-2.89) {};
\node[circle,draw=black,fill=black,inner sep=1.05pt] at (7.35,-3.44) {};
\node[circle,draw=black,fill=white,inner sep=1.05pt] at (7.69,-2.89) {};
\node[circle,draw=black,fill=white,inner sep=1.05pt] at (8.03,-3.44) {};
\node[circle,draw=black,fill=white,inner sep=1.05pt] at (8.37,-2.89) {};
\node[font=\tiny,anchor=south] at (7.01,-2.59) {$i-j=2$};
\node[font=\scriptsize,anchor=west,align=left] at (0,-4.88) {$k=8m{+}11$\\3 ideals};
\draw[chaincol] (2.45,-5.16)--(3.13,-5.16);
\draw[chaincol] (2.79,-4.61)--(3.47,-4.61);
\draw[chaincol] (3.13,-5.16)--(3.81,-5.16);
\draw[chaincol] (3.47,-4.61)--(4.15,-4.61);
\draw[chaincol] (3.81,-5.16)--(4.49,-5.16);
\draw[chaincol] (4.15,-4.61)--(4.83,-4.61);
\draw[chaincol] (4.49,-5.16)--(5.17,-5.16);
\draw[rungcol] (2.45,-5.16)--(3.47,-4.61);
\draw[rungcol] (2.79,-4.61)--(3.81,-5.16);
\draw[rungcol] (3.13,-5.16)--(4.15,-4.61);
\draw[rungcol] (3.81,-5.16)--(4.83,-4.61);
\draw[rungcol] (4.15,-4.61)--(5.17,-5.16);
\node[circle,draw=black,fill=black,inner sep=1.05pt] at (2.45,-5.16) {};
\node[below,font=\tiny,inner sep=1pt] at (2.45,-5.16) {$k{-}5$};
\node[circle,draw=black,fill=black,inner sep=1.05pt] at (2.79,-4.61) {};
\node[above,font=\tiny,inner sep=1pt] at (2.79,-4.61) {$k{-}4$};
\node[circle,draw=black,fill=black,inner sep=1.05pt] at (3.13,-5.16) {};
\node[below,font=\tiny,inner sep=1pt] at (3.13,-5.16) {$k{-}3$};
\node[circle,draw=black,fill=black,inner sep=1.05pt] at (3.47,-4.61) {};
\node[above,font=\tiny,inner sep=1pt] at (3.47,-4.61) {$k{-}2$};
\node[circle,draw=black,fill=white,inner sep=1.05pt] at (3.81,-5.16) {};
\node[below,font=\tiny,inner sep=1pt] at (3.81,-5.16) {$k{-}1$};
\node[circle,draw=black,fill=black,inner sep=1.05pt] at (4.15,-4.61) {};
\node[above,font=\tiny,inner sep=1pt] at (4.15,-4.61) {$k$};
\node[circle,draw=black,fill=white,inner sep=1.05pt] at (4.49,-5.16) {};
\node[below,font=\tiny,inner sep=1pt] at (4.49,-5.16) {$k{+}1$};
\node[circle,draw=black,fill=white,inner sep=1.05pt] at (4.83,-4.61) {};
\node[above,font=\tiny,inner sep=1pt] at (4.83,-4.61) {$k{+}2$};
\node[circle,draw=black,fill=white,inner sep=1.05pt] at (5.17,-5.16) {};
\node[below,font=\tiny,inner sep=1pt] at (5.17,-5.16) {$k{+}3$};
\node[font=\tiny,anchor=south] at (3.81,-4.31) {$i-j=-1$};
\draw[chaincol] (5.65,-5.16)--(6.33,-5.16);
\draw[chaincol] (5.99,-4.61)--(6.67,-4.61);
\draw[chaincol] (6.33,-5.16)--(7.01,-5.16);
\draw[chaincol] (6.67,-4.61)--(7.35,-4.61);
\draw[chaincol] (7.01,-5.16)--(7.69,-5.16);
\draw[chaincol] (7.35,-4.61)--(8.03,-4.61);
\draw[chaincol] (7.69,-5.16)--(8.37,-5.16);
\draw[rungcol] (5.65,-5.16)--(6.67,-4.61);
\draw[rungcol] (5.99,-4.61)--(7.01,-5.16);
\draw[rungcol] (6.33,-5.16)--(7.35,-4.61);
\draw[rungcol] (7.01,-5.16)--(8.03,-4.61);
\draw[rungcol] (7.35,-4.61)--(8.37,-5.16);
\node[circle,draw=black,fill=black,inner sep=1.05pt] at (5.65,-5.16) {};
\node[circle,draw=black,fill=black,inner sep=1.05pt] at (5.99,-4.61) {};
\node[circle,draw=black,fill=black,inner sep=1.05pt] at (6.33,-5.16) {};
\node[circle,draw=black,fill=black,inner sep=1.05pt] at (6.67,-4.61) {};
\node[circle,draw=black,fill=black,inner sep=1.05pt] at (7.01,-5.16) {};
\node[circle,draw=black,fill=white,inner sep=1.05pt] at (7.35,-4.61) {};
\node[circle,draw=black,fill=white,inner sep=1.05pt] at (7.69,-5.16) {};
\node[circle,draw=black,fill=white,inner sep=1.05pt] at (8.03,-4.61) {};
\node[circle,draw=black,fill=white,inner sep=1.05pt] at (8.37,-5.16) {};
\node[font=\tiny,anchor=south] at (7.01,-4.31) {$i-j=1$};
\draw[chaincol] (8.85,-5.16)--(9.53,-5.16);
\draw[chaincol] (9.19,-4.61)--(9.87,-4.61);
\draw[chaincol] (9.53,-5.16)--(10.21,-5.16);
\draw[chaincol] (9.87,-4.61)--(10.55,-4.61);
\draw[chaincol] (10.21,-5.16)--(10.89,-5.16);
\draw[chaincol] (10.55,-4.61)--(11.23,-4.61);
\draw[chaincol] (10.89,-5.16)--(11.57,-5.16);
\draw[rungcol] (8.85,-5.16)--(9.87,-4.61);
\draw[rungcol] (9.19,-4.61)--(10.21,-5.16);
\draw[rungcol] (9.53,-5.16)--(10.55,-4.61);
\draw[rungcol] (10.21,-5.16)--(11.23,-4.61);
\draw[rungcol] (10.55,-4.61)--(11.57,-5.16);
\node[circle,draw=black,fill=black,inner sep=1.05pt] at (8.85,-5.16) {};
\node[circle,draw=black,fill=black,inner sep=1.05pt] at (9.19,-4.61) {};
\node[circle,draw=black,fill=black,inner sep=1.05pt] at (9.53,-5.16) {};
\node[circle,draw=black,fill=white,inner sep=1.05pt] at (9.87,-4.61) {};
\node[circle,draw=black,fill=black,inner sep=1.05pt] at (10.21,-5.16) {};
\node[circle,draw=black,fill=white,inner sep=1.05pt] at (10.55,-4.61) {};
\node[circle,draw=black,fill=black,inner sep=1.05pt] at (10.89,-5.16) {};
\node[circle,draw=black,fill=white,inner sep=1.05pt] at (11.23,-4.61) {};
\node[circle,draw=black,fill=white,inner sep=1.05pt] at (11.57,-5.16) {};
\node[font=\tiny,anchor=south] at (10.21,-4.31) {$i-j=3$};
\node[font=\scriptsize,anchor=west,align=left] at (0,-6.60) {$k=8m{+}12$\\2 ideals};
\draw[chaincol] (2.45,-6.33)--(3.13,-6.33);
\draw[chaincol] (2.79,-6.88)--(3.47,-6.88);
\draw[chaincol] (3.13,-6.33)--(3.81,-6.33);
\draw[chaincol] (3.47,-6.88)--(4.15,-6.88);
\draw[chaincol] (3.81,-6.33)--(4.49,-6.33);
\draw[chaincol] (4.15,-6.88)--(4.83,-6.88);
\draw[chaincol] (4.49,-6.33)--(5.17,-6.33);
\draw[rungcol] (2.45,-6.33)--(3.47,-6.88);
\draw[rungcol] (2.79,-6.88)--(3.81,-6.33);
\draw[rungcol] (3.47,-6.88)--(4.49,-6.33);
\draw[rungcol] (3.81,-6.33)--(4.83,-6.88);
\node[circle,draw=black,fill=black,inner sep=1.05pt] at (2.45,-6.33) {};
\node[above,font=\tiny,inner sep=1pt] at (2.45,-6.33) {$k{-}5$};
\node[circle,draw=black,fill=black,inner sep=1.05pt] at (2.79,-6.88) {};
\node[below,font=\tiny,inner sep=1pt] at (2.79,-6.88) {$k{-}4$};
\node[circle,draw=black,fill=black,inner sep=1.05pt] at (3.13,-6.33) {};
\node[above,font=\tiny,inner sep=1pt] at (3.13,-6.33) {$k{-}3$};
\node[circle,draw=black,fill=black,inner sep=1.05pt] at (3.47,-6.88) {};
\node[below,font=\tiny,inner sep=1pt] at (3.47,-6.88) {$k{-}2$};
\node[circle,draw=black,fill=black,inner sep=1.05pt] at (3.81,-6.33) {};
\node[above,font=\tiny,inner sep=1pt] at (3.81,-6.33) {$k{-}1$};
\node[circle,draw=black,fill=white,inner sep=1.05pt] at (4.15,-6.88) {};
\node[below,font=\tiny,inner sep=1pt] at (4.15,-6.88) {$k$};
\node[circle,draw=black,fill=white,inner sep=1.05pt] at (4.49,-6.33) {};
\node[above,font=\tiny,inner sep=1pt] at (4.49,-6.33) {$k{+}1$};
\node[circle,draw=black,fill=white,inner sep=1.05pt] at (4.83,-6.88) {};
\node[below,font=\tiny,inner sep=1pt] at (4.83,-6.88) {$k{+}2$};
\node[circle,draw=black,fill=white,inner sep=1.05pt] at (5.17,-6.33) {};
\node[above,font=\tiny,inner sep=1pt] at (5.17,-6.33) {$k{+}3$};
\node[font=\tiny,anchor=south] at (3.81,-6.03) {$i-j=0$};
\draw[chaincol] (5.65,-6.33)--(6.33,-6.33);
\draw[chaincol] (5.99,-6.88)--(6.67,-6.88);
\draw[chaincol] (6.33,-6.33)--(7.01,-6.33);
\draw[chaincol] (6.67,-6.88)--(7.35,-6.88);
\draw[chaincol] (7.01,-6.33)--(7.69,-6.33);
\draw[chaincol] (7.35,-6.88)--(8.03,-6.88);
\draw[chaincol] (7.69,-6.33)--(8.37,-6.33);
\draw[rungcol] (5.65,-6.33)--(6.67,-6.88);
\draw[rungcol] (5.99,-6.88)--(7.01,-6.33);
\draw[rungcol] (6.67,-6.88)--(7.69,-6.33);
\draw[rungcol] (7.01,-6.33)--(8.03,-6.88);
\node[circle,draw=black,fill=black,inner sep=1.05pt] at (5.65,-6.33) {};
\node[circle,draw=black,fill=black,inner sep=1.05pt] at (5.99,-6.88) {};
\node[circle,draw=black,fill=black,inner sep=1.05pt] at (6.33,-6.33) {};
\node[circle,draw=black,fill=black,inner sep=1.05pt] at (6.67,-6.88) {};
\node[circle,draw=black,fill=white,inner sep=1.05pt] at (7.01,-6.33) {};
\node[circle,draw=black,fill=black,inner sep=1.05pt] at (7.35,-6.88) {};
\node[circle,draw=black,fill=white,inner sep=1.05pt] at (7.69,-6.33) {};
\node[circle,draw=black,fill=white,inner sep=1.05pt] at (8.03,-6.88) {};
\node[circle,draw=black,fill=white,inner sep=1.05pt] at (8.37,-6.33) {};
\node[font=\tiny,anchor=south] at (7.01,-6.03) {$i-j=2$};
\node[font=\scriptsize,anchor=west,align=left] at (0,-8.32) {$k=8m{+}13$\\2 ideals};
\draw[chaincol] (2.45,-8.60)--(3.13,-8.60);
\draw[chaincol] (2.79,-8.05)--(3.47,-8.05);
\draw[chaincol] (3.13,-8.60)--(3.81,-8.60);
\draw[chaincol] (3.47,-8.05)--(4.15,-8.05);
\draw[chaincol] (3.81,-8.60)--(4.49,-8.60);
\draw[chaincol] (4.15,-8.05)--(4.83,-8.05);
\draw[chaincol] (4.49,-8.60)--(5.17,-8.60);
\draw[rungcol] (2.45,-8.60)--(3.47,-8.05);
\draw[rungcol] (3.13,-8.60)--(4.15,-8.05);
\draw[rungcol] (3.47,-8.05)--(4.49,-8.60);
\node[circle,draw=black,fill=black,inner sep=1.05pt] at (2.45,-8.60) {};
\node[below,font=\tiny,inner sep=1pt] at (2.45,-8.60) {$k{-}5$};
\node[circle,draw=black,fill=black,inner sep=1.05pt] at (2.79,-8.05) {};
\node[above,font=\tiny,inner sep=1pt] at (2.79,-8.05) {$k{-}4$};
\node[circle,draw=black,fill=black,inner sep=1.05pt] at (3.13,-8.60) {};
\node[below,font=\tiny,inner sep=1pt] at (3.13,-8.60) {$k{-}3$};
\node[circle,draw=black,fill=black,inner sep=1.05pt] at (3.47,-8.05) {};
\node[above,font=\tiny,inner sep=1pt] at (3.47,-8.05) {$k{-}2$};
\node[circle,draw=black,fill=white,inner sep=1.05pt] at (3.81,-8.60) {};
\node[below,font=\tiny,inner sep=1pt] at (3.81,-8.60) {$k{-}1$};
\node[circle,draw=black,fill=black,inner sep=1.05pt] at (4.15,-8.05) {};
\node[above,font=\tiny,inner sep=1pt] at (4.15,-8.05) {$k$};
\node[circle,draw=black,fill=white,inner sep=1.05pt] at (4.49,-8.60) {};
\node[below,font=\tiny,inner sep=1pt] at (4.49,-8.60) {$k{+}1$};
\node[circle,draw=black,fill=white,inner sep=1.05pt] at (4.83,-8.05) {};
\node[above,font=\tiny,inner sep=1pt] at (4.83,-8.05) {$k{+}2$};
\node[circle,draw=black,fill=white,inner sep=1.05pt] at (5.17,-8.60) {};
\node[below,font=\tiny,inner sep=1pt] at (5.17,-8.60) {$k{+}3$};
\node[font=\tiny,anchor=south] at (3.81,-7.75) {$i-j=-1$};
\draw[chaincol] (5.65,-8.60)--(6.33,-8.60);
\draw[chaincol] (5.99,-8.05)--(6.67,-8.05);
\draw[chaincol] (6.33,-8.60)--(7.01,-8.60);
\draw[chaincol] (6.67,-8.05)--(7.35,-8.05);
\draw[chaincol] (7.01,-8.60)--(7.69,-8.60);
\draw[chaincol] (7.35,-8.05)--(8.03,-8.05);
\draw[chaincol] (7.69,-8.60)--(8.37,-8.60);
\draw[rungcol] (5.65,-8.60)--(6.67,-8.05);
\draw[rungcol] (6.33,-8.60)--(7.35,-8.05);
\draw[rungcol] (6.67,-8.05)--(7.69,-8.60);
\node[circle,draw=black,fill=black,inner sep=1.05pt] at (5.65,-8.60) {};
\node[circle,draw=black,fill=black,inner sep=1.05pt] at (5.99,-8.05) {};
\node[circle,draw=black,fill=black,inner sep=1.05pt] at (6.33,-8.60) {};
\node[circle,draw=black,fill=black,inner sep=1.05pt] at (6.67,-8.05) {};
\node[circle,draw=black,fill=black,inner sep=1.05pt] at (7.01,-8.60) {};
\node[circle,draw=black,fill=white,inner sep=1.05pt] at (7.35,-8.05) {};
\node[circle,draw=black,fill=white,inner sep=1.05pt] at (7.69,-8.60) {};
\node[circle,draw=black,fill=white,inner sep=1.05pt] at (8.03,-8.05) {};
\node[circle,draw=black,fill=white,inner sep=1.05pt] at (8.37,-8.60) {};
\node[font=\tiny,anchor=south] at (7.01,-7.75) {$i-j=1$};
\node[font=\scriptsize,anchor=west,align=left] at (0,-10.04) {$k=8m{+}14$\\3 ideals};
\draw[chaincol] (2.45,-9.77)--(3.13,-9.77);
\draw[chaincol] (2.79,-10.32)--(3.47,-10.32);
\draw[chaincol] (3.13,-9.77)--(3.81,-9.77);
\draw[chaincol] (3.47,-10.32)--(4.15,-10.32);
\draw[chaincol] (3.81,-9.77)--(4.49,-9.77);
\draw[chaincol] (4.15,-10.32)--(4.83,-10.32);
\draw[chaincol] (4.49,-9.77)--(5.17,-9.77);
\draw[rungcol] (2.79,-10.32)--(3.81,-9.77);
\draw[rungcol] (3.13,-9.77)--(4.15,-10.32);
\draw[rungcol] (4.15,-10.32)--(5.17,-9.77);
\node[circle,draw=black,fill=black,inner sep=1.05pt] at (2.45,-9.77) {};
\node[above,font=\tiny,inner sep=1pt] at (2.45,-9.77) {$k{-}5$};
\node[circle,draw=black,fill=black,inner sep=1.05pt] at (2.79,-10.32) {};
\node[below,font=\tiny,inner sep=1pt] at (2.79,-10.32) {$k{-}4$};
\node[circle,draw=black,fill=black,inner sep=1.05pt] at (3.13,-9.77) {};
\node[above,font=\tiny,inner sep=1pt] at (3.13,-9.77) {$k{-}3$};
\node[circle,draw=black,fill=white,inner sep=1.05pt] at (3.47,-10.32) {};
\node[below,font=\tiny,inner sep=1pt] at (3.47,-10.32) {$k{-}2$};
\node[circle,draw=black,fill=black,inner sep=1.05pt] at (3.81,-9.77) {};
\node[above,font=\tiny,inner sep=1pt] at (3.81,-9.77) {$k{-}1$};
\node[circle,draw=black,fill=white,inner sep=1.05pt] at (4.15,-10.32) {};
\node[below,font=\tiny,inner sep=1pt] at (4.15,-10.32) {$k$};
\node[circle,draw=black,fill=black,inner sep=1.05pt] at (4.49,-9.77) {};
\node[above,font=\tiny,inner sep=1pt] at (4.49,-9.77) {$k{+}1$};
\node[circle,draw=black,fill=white,inner sep=1.05pt] at (4.83,-10.32) {};
\node[below,font=\tiny,inner sep=1pt] at (4.83,-10.32) {$k{+}2$};
\node[circle,draw=black,fill=white,inner sep=1.05pt] at (5.17,-9.77) {};
\node[above,font=\tiny,inner sep=1pt] at (5.17,-9.77) {$k{+}3$};
\node[font=\tiny,anchor=south] at (3.81,-9.47) {$i-j=-2$};
\draw[chaincol] (5.65,-9.77)--(6.33,-9.77);
\draw[chaincol] (5.99,-10.32)--(6.67,-10.32);
\draw[chaincol] (6.33,-9.77)--(7.01,-9.77);
\draw[chaincol] (6.67,-10.32)--(7.35,-10.32);
\draw[chaincol] (7.01,-9.77)--(7.69,-9.77);
\draw[chaincol] (7.35,-10.32)--(8.03,-10.32);
\draw[chaincol] (7.69,-9.77)--(8.37,-9.77);
\draw[rungcol] (5.99,-10.32)--(7.01,-9.77);
\draw[rungcol] (6.33,-9.77)--(7.35,-10.32);
\draw[rungcol] (7.35,-10.32)--(8.37,-9.77);
\node[circle,draw=black,fill=black,inner sep=1.05pt] at (5.65,-9.77) {};
\node[circle,draw=black,fill=black,inner sep=1.05pt] at (5.99,-10.32) {};
\node[circle,draw=black,fill=black,inner sep=1.05pt] at (6.33,-9.77) {};
\node[circle,draw=black,fill=black,inner sep=1.05pt] at (6.67,-10.32) {};
\node[circle,draw=black,fill=black,inner sep=1.05pt] at (7.01,-9.77) {};
\node[circle,draw=black,fill=white,inner sep=1.05pt] at (7.35,-10.32) {};
\node[circle,draw=black,fill=white,inner sep=1.05pt] at (7.69,-9.77) {};
\node[circle,draw=black,fill=white,inner sep=1.05pt] at (8.03,-10.32) {};
\node[circle,draw=black,fill=white,inner sep=1.05pt] at (8.37,-9.77) {};
\node[font=\tiny,anchor=south] at (7.01,-9.47) {$i-j=0$};
\draw[chaincol] (8.85,-9.77)--(9.53,-9.77);
\draw[chaincol] (9.19,-10.32)--(9.87,-10.32);
\draw[chaincol] (9.53,-9.77)--(10.21,-9.77);
\draw[chaincol] (9.87,-10.32)--(10.55,-10.32);
\draw[chaincol] (10.21,-9.77)--(10.89,-9.77);
\draw[chaincol] (10.55,-10.32)--(11.23,-10.32);
\draw[chaincol] (10.89,-9.77)--(11.57,-9.77);
\draw[rungcol] (9.19,-10.32)--(10.21,-9.77);
\draw[rungcol] (9.53,-9.77)--(10.55,-10.32);
\draw[rungcol] (10.55,-10.32)--(11.57,-9.77);
\node[circle,draw=black,fill=black,inner sep=1.05pt] at (8.85,-9.77) {};
\node[circle,draw=black,fill=black,inner sep=1.05pt] at (9.19,-10.32) {};
\node[circle,draw=black,fill=black,inner sep=1.05pt] at (9.53,-9.77) {};
\node[circle,draw=black,fill=black,inner sep=1.05pt] at (9.87,-10.32) {};
\node[circle,draw=black,fill=white,inner sep=1.05pt] at (10.21,-9.77) {};
\node[circle,draw=black,fill=black,inner sep=1.05pt] at (10.55,-10.32) {};
\node[circle,draw=black,fill=white,inner sep=1.05pt] at (10.89,-9.77) {};
\node[circle,draw=black,fill=white,inner sep=1.05pt] at (11.23,-10.32) {};
\node[circle,draw=black,fill=white,inner sep=1.05pt] at (11.57,-9.77) {};
\node[font=\tiny,anchor=south] at (10.21,-9.47) {$i-j=2$};
\node[font=\scriptsize,anchor=west,align=left] at (0,-11.76) {$k=8m{+}15$\\3 ideals};
\draw[chaincol] (2.45,-12.04)--(3.13,-12.04);
\draw[chaincol] (2.79,-11.49)--(3.47,-11.49);
\draw[chaincol] (3.13,-12.04)--(3.81,-12.04);
\draw[chaincol] (3.47,-11.49)--(4.15,-11.49);
\draw[chaincol] (3.81,-12.04)--(4.49,-12.04);
\draw[chaincol] (4.15,-11.49)--(4.83,-11.49);
\draw[chaincol] (4.49,-12.04)--(5.17,-12.04);
\draw[rungcol] (2.45,-12.04)--(3.47,-11.49);
\draw[rungcol] (2.79,-11.49)--(3.81,-12.04);
\draw[rungcol] (3.81,-12.04)--(4.83,-11.49);
\draw[rungcol] (4.15,-11.49)--(5.17,-12.04);
\node[circle,draw=black,fill=black,inner sep=1.05pt] at (2.45,-12.04) {};
\node[below,font=\tiny,inner sep=1pt] at (2.45,-12.04) {$k{-}5$};
\node[circle,draw=black,fill=black,inner sep=1.05pt] at (2.79,-11.49) {};
\node[above,font=\tiny,inner sep=1pt] at (2.79,-11.49) {$k{-}4$};
\node[circle,draw=black,fill=black,inner sep=1.05pt] at (3.13,-12.04) {};
\node[below,font=\tiny,inner sep=1pt] at (3.13,-12.04) {$k{-}3$};
\node[circle,draw=black,fill=black,inner sep=1.05pt] at (3.47,-11.49) {};
\node[above,font=\tiny,inner sep=1pt] at (3.47,-11.49) {$k{-}2$};
\node[circle,draw=black,fill=white,inner sep=1.05pt] at (3.81,-12.04) {};
\node[below,font=\tiny,inner sep=1pt] at (3.81,-12.04) {$k{-}1$};
\node[circle,draw=black,fill=black,inner sep=1.05pt] at (4.15,-11.49) {};
\node[above,font=\tiny,inner sep=1pt] at (4.15,-11.49) {$k$};
\node[circle,draw=black,fill=white,inner sep=1.05pt] at (4.49,-12.04) {};
\node[below,font=\tiny,inner sep=1pt] at (4.49,-12.04) {$k{+}1$};
\node[circle,draw=black,fill=white,inner sep=1.05pt] at (4.83,-11.49) {};
\node[above,font=\tiny,inner sep=1pt] at (4.83,-11.49) {$k{+}2$};
\node[circle,draw=black,fill=white,inner sep=1.05pt] at (5.17,-12.04) {};
\node[below,font=\tiny,inner sep=1pt] at (5.17,-12.04) {$k{+}3$};
\node[font=\tiny,anchor=south] at (3.81,-11.19) {$i-j=-1$};
\draw[chaincol] (5.65,-12.04)--(6.33,-12.04);
\draw[chaincol] (5.99,-11.49)--(6.67,-11.49);
\draw[chaincol] (6.33,-12.04)--(7.01,-12.04);
\draw[chaincol] (6.67,-11.49)--(7.35,-11.49);
\draw[chaincol] (7.01,-12.04)--(7.69,-12.04);
\draw[chaincol] (7.35,-11.49)--(8.03,-11.49);
\draw[chaincol] (7.69,-12.04)--(8.37,-12.04);
\draw[rungcol] (5.65,-12.04)--(6.67,-11.49);
\draw[rungcol] (5.99,-11.49)--(7.01,-12.04);
\draw[rungcol] (7.01,-12.04)--(8.03,-11.49);
\draw[rungcol] (7.35,-11.49)--(8.37,-12.04);
\node[circle,draw=black,fill=black,inner sep=1.05pt] at (5.65,-12.04) {};
\node[circle,draw=black,fill=black,inner sep=1.05pt] at (5.99,-11.49) {};
\node[circle,draw=black,fill=black,inner sep=1.05pt] at (6.33,-12.04) {};
\node[circle,draw=black,fill=black,inner sep=1.05pt] at (6.67,-11.49) {};
\node[circle,draw=black,fill=black,inner sep=1.05pt] at (7.01,-12.04) {};
\node[circle,draw=black,fill=white,inner sep=1.05pt] at (7.35,-11.49) {};
\node[circle,draw=black,fill=white,inner sep=1.05pt] at (7.69,-12.04) {};
\node[circle,draw=black,fill=white,inner sep=1.05pt] at (8.03,-11.49) {};
\node[circle,draw=black,fill=white,inner sep=1.05pt] at (8.37,-12.04) {};
\node[font=\tiny,anchor=south] at (7.01,-11.19) {$i-j=1$};
\draw[chaincol] (8.85,-12.04)--(9.53,-12.04);
\draw[chaincol] (9.19,-11.49)--(9.87,-11.49);
\draw[chaincol] (9.53,-12.04)--(10.21,-12.04);
\draw[chaincol] (9.87,-11.49)--(10.55,-11.49);
\draw[chaincol] (10.21,-12.04)--(10.89,-12.04);
\draw[chaincol] (10.55,-11.49)--(11.23,-11.49);
\draw[chaincol] (10.89,-12.04)--(11.57,-12.04);
\draw[rungcol] (8.85,-12.04)--(9.87,-11.49);
\draw[rungcol] (9.19,-11.49)--(10.21,-12.04);
\draw[rungcol] (10.21,-12.04)--(11.23,-11.49);
\draw[rungcol] (10.55,-11.49)--(11.57,-12.04);
\node[circle,draw=black,fill=black,inner sep=1.05pt] at (8.85,-12.04) {};
\node[circle,draw=black,fill=black,inner sep=1.05pt] at (9.19,-11.49) {};
\node[circle,draw=black,fill=black,inner sep=1.05pt] at (9.53,-12.04) {};
\node[circle,draw=black,fill=white,inner sep=1.05pt] at (9.87,-11.49) {};
\node[circle,draw=black,fill=black,inner sep=1.05pt] at (10.21,-12.04) {};
\node[circle,draw=black,fill=white,inner sep=1.05pt] at (10.55,-11.49) {};
\node[circle,draw=black,fill=black,inner sep=1.05pt] at (10.89,-12.04) {};
\node[circle,draw=black,fill=white,inner sep=1.05pt] at (11.23,-11.49) {};
\node[circle,draw=black,fill=white,inner sep=1.05pt] at (11.57,-12.04) {};
\node[font=\tiny,anchor=south] at (10.21,-11.19) {$i-j=3$};
\node[font=\scriptsize,anchor=west,align=left] at (0,-13.48) {$k=s=8a{+}17$\\2 ideals};
\draw[chaincol] (2.45,-13.76)--(3.13,-13.76);
\draw[chaincol] (2.79,-13.21)--(3.47,-13.21);
\draw[chaincol] (3.13,-13.76)--(3.81,-13.76);
\draw[chaincol] (3.47,-13.21)--(4.15,-13.21);
\draw[chaincol] (3.81,-13.76)--(4.49,-13.76);
\draw[chaincol] (4.15,-13.21)--(4.83,-13.21);
\draw[chaincol] (4.49,-13.76)--(5.17,-13.76);
\draw[rungcol] (3.13,-13.76)--(4.15,-13.21);
\draw[rungcol] (3.47,-13.21)--(4.49,-13.76);
\draw[rungcol] (3.81,-13.76)--(4.83,-13.21);
\node[circle,draw=black,fill=black,inner sep=1.05pt] at (2.45,-13.76) {};
\node[below,font=\tiny,inner sep=1pt] at (2.45,-13.76) {$k{-}5$};
\node[circle,draw=black,fill=black,inner sep=1.05pt] at (2.79,-13.21) {};
\node[above,font=\tiny,inner sep=1pt] at (2.79,-13.21) {$k{-}4$};
\node[circle,draw=black,fill=black,inner sep=1.05pt] at (3.13,-13.76) {};
\node[below,font=\tiny,inner sep=1pt] at (3.13,-13.76) {$k{-}3$};
\node[circle,draw=black,fill=black,inner sep=1.05pt] at (3.47,-13.21) {};
\node[above,font=\tiny,inner sep=1pt] at (3.47,-13.21) {$k{-}2$};
\node[circle,draw=black,fill=white,inner sep=1.05pt] at (3.81,-13.76) {};
\node[below,font=\tiny,inner sep=1pt] at (3.81,-13.76) {$k{-}1$};
\node[circle,draw=black,fill=black,inner sep=1.05pt] at (4.15,-13.21) {};
\node[above,font=\tiny,inner sep=1pt] at (4.15,-13.21) {$k$};
\node[circle,draw=black,fill=white,inner sep=1.05pt] at (4.49,-13.76) {};
\node[below,font=\tiny,inner sep=1pt] at (4.49,-13.76) {$k{+}1$};
\node[circle,draw=black,fill=white,inner sep=1.05pt] at (4.83,-13.21) {};
\node[above,font=\tiny,inner sep=1pt] at (4.83,-13.21) {$k{+}2$};
\node[circle,draw=black,fill=white,inner sep=1.05pt] at (5.17,-13.76) {};
\node[below,font=\tiny,inner sep=1pt] at (5.17,-13.76) {$k{+}3$};
\node[font=\tiny,anchor=south] at (3.81,-12.91) {$i-j=-1$};
\draw[chaincol] (5.65,-13.76)--(6.33,-13.76);
\draw[chaincol] (5.99,-13.21)--(6.67,-13.21);
\draw[chaincol] (6.33,-13.76)--(7.01,-13.76);
\draw[chaincol] (6.67,-13.21)--(7.35,-13.21);
\draw[chaincol] (7.01,-13.76)--(7.69,-13.76);
\draw[chaincol] (7.35,-13.21)--(8.03,-13.21);
\draw[chaincol] (7.69,-13.76)--(8.37,-13.76);
\draw[rungcol] (6.33,-13.76)--(7.35,-13.21);
\draw[rungcol] (6.67,-13.21)--(7.69,-13.76);
\draw[rungcol] (7.01,-13.76)--(8.03,-13.21);
\node[circle,draw=black,fill=black,inner sep=1.05pt] at (5.65,-13.76) {};
\node[circle,draw=black,fill=black,inner sep=1.05pt] at (5.99,-13.21) {};
\node[circle,draw=black,fill=black,inner sep=1.05pt] at (6.33,-13.76) {};
\node[circle,draw=black,fill=black,inner sep=1.05pt] at (6.67,-13.21) {};
\node[circle,draw=black,fill=black,inner sep=1.05pt] at (7.01,-13.76) {};
\node[circle,draw=black,fill=white,inner sep=1.05pt] at (7.35,-13.21) {};
\node[circle,draw=black,fill=white,inner sep=1.05pt] at (7.69,-13.76) {};
\node[circle,draw=black,fill=white,inner sep=1.05pt] at (8.03,-13.21) {};
\node[circle,draw=black,fill=white,inner sep=1.05pt] at (8.37,-13.76) {};
 \node[font=\tiny,anchor=south] at (7.01,-12.91) {$i-j=1$};

\end{tikzpicture}
\caption{All ideals of $U_a$ with $k$ elements, for the eight sizes $k=8m+8,\dots,8m+15$ with $1\le m\le a$, and for the middle size $k=s$; the pattern repeats with period $8$. Labels are relative to $k$. Black: an ideal, made of the first $i$ even labels and the first $j$ odd labels ($i+j=k$); white: the rest. Grey: $i<i+2$. Blue: the rungs that are present (broken rungs are not drawn). Each size has two or three ideals. After the dashed bar in the first row: the two nearest sets of size $k$ of this form that are not ideals; the red rung joins an element of the set to a smaller element that is missing from it.}
\label{fig:ideals}
\end{figure}
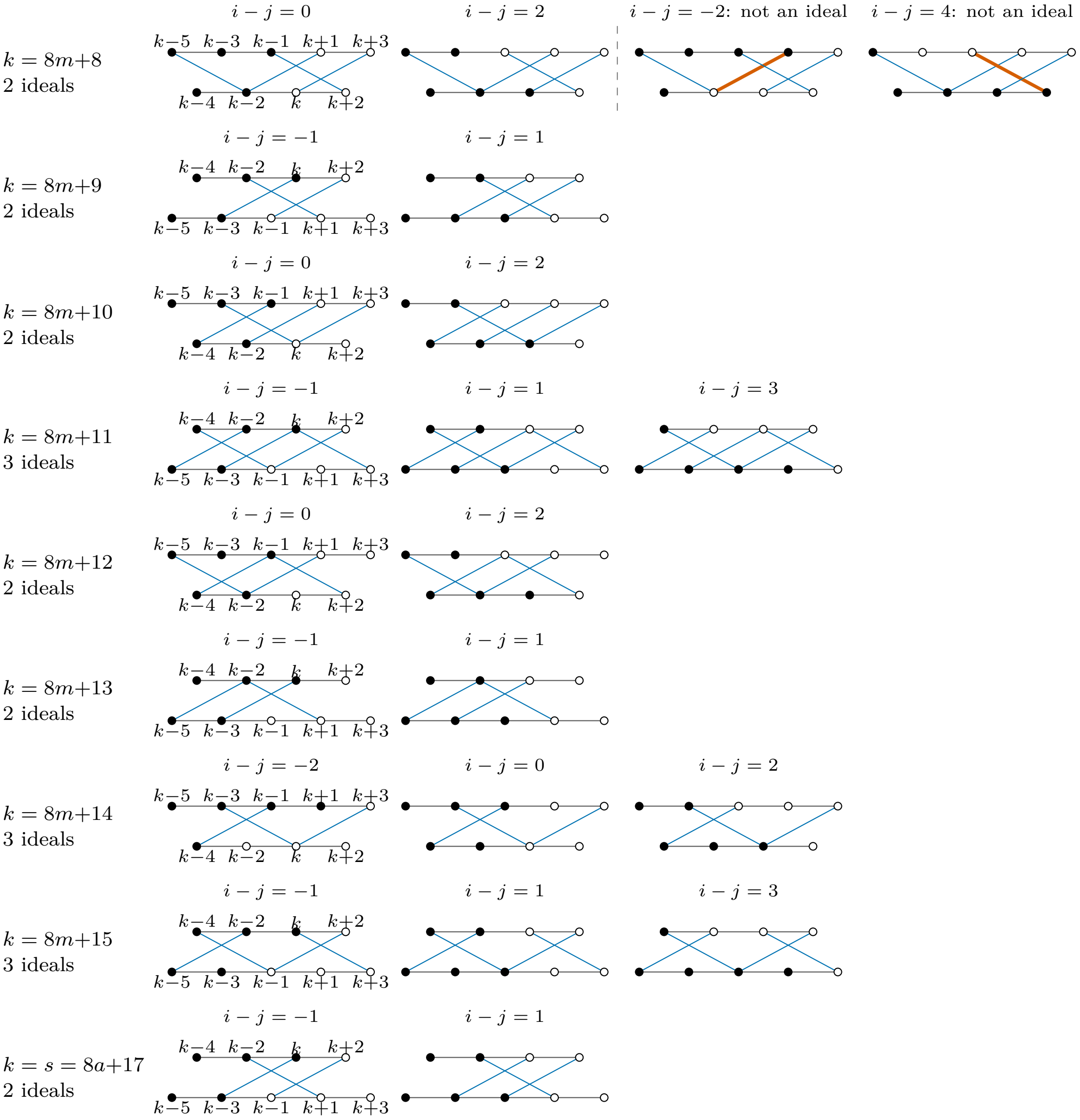

Figure~\ref{fig:ideals} describes every ideal (down-set) of $U_a$.

\subsection{Grid diagrams}\label{sec:grid}

In this section we aim to describe the behaviour of a family of posets, so we can no longer rely on brute force to count linear extensions. Instead, we adapt Sah's techniques~\cite{wi2} to our families of posets. 

Let $P$ have width two and fix a Dilworth decomposition into two chains
\[
X:\ x_1<x_2<\dots<x_s,\qquad Y:\ y_1<y_2<\dots<y_t .
\]
An order ideal $I$ of $P$ meets each chain in an initial segment, so $I=\{x_1,\dots,x_i\}\cup\{y_1,\dots,y_j\}$ is determined by the point $(i,j)$. 
\begin{definition}
 The \emph{staircases} of $P$ are the $(\alpha_j)$ and $(\beta_i)$ defined as
\[
\alpha_j=\#\{x\in X: x<y_j\},\qquad \beta_i=\#\{y\in Y: y<x_i\},
\]
with $\alpha_0=\beta_0=0$. 
\end{definition}

Following Sah~\cite[Definition~2.1]{wi2}, the \emph{grid diagram} of $P$ is the $s\times t$ grid whose bottom unit segments are labelled $x_1,\dots,x_s$ from left to right and whose left unit segments are labelled $y_1,\dots,y_t$ from bottom to top. Its grid points are the $(i,j)$ with $0\le i\le s$ and $0\le j\le t$, and the cell $C_{i,j}$ has top-right corner $(i,j)$. The cell is \emph{red} if $x_i<y_j$ (equivalently $\alpha_j\ge i$) and \emph{blue} if $y_j<x_i$ (equivalently $\beta_i\ge j$). Red cells form a Young diagram in the top-left corner and blue cells one in the bottom-right corner~\cite[Prop.~2.2]{wi2}. The uncoloured cells are exactly the incomparable pairs $\{x_i,y_j\}$.

A linear extension carries the same information as an up-right lattice path from $(0,0)$ to $(s,t)$: a right step places the next $x$, an up step the next $y$. The valid paths are those that stay between the blue and the red cells.
\begin{definition}
    By $\Reg(P)$ (the \emph{region}) we denote the set of grid points that lie on valid paths.
\end{definition}
 A point $(i,j)$ is in $\Reg(P)$ exactly when $\{x_1,\dots,x_i\}\cup\{y_1,\dots,y_j\}$ is an ideal, that is, when $\alpha_j\le i$ and $\beta_i\le j$.

\begin{example}
     Let $P$ be the ``N'' poset $
\{x_1,x_2,y_1,y_2 |x_1<x_2, y_1<y_2, x_1<y_2\}.$

 Its five linear extensions are
\[
x_1x_2y_1y_2,\quad x_1y_1x_2y_2,\quad x_1y_1y_2x_2,\quad y_1x_1x_2y_2,\quad y_1x_1y_2x_2 .
\]
In the grid diagram (Figure~\ref{fig:toy}) the cell $C_{1,2}$ is red because $x_1<y_2$, so the point $(0,2)$ is missing: the set $\{y_1,y_2\}$ is not a down-set. The highlighted path is the extension $x_1y_1x_2y_2$: right, up, right, up.

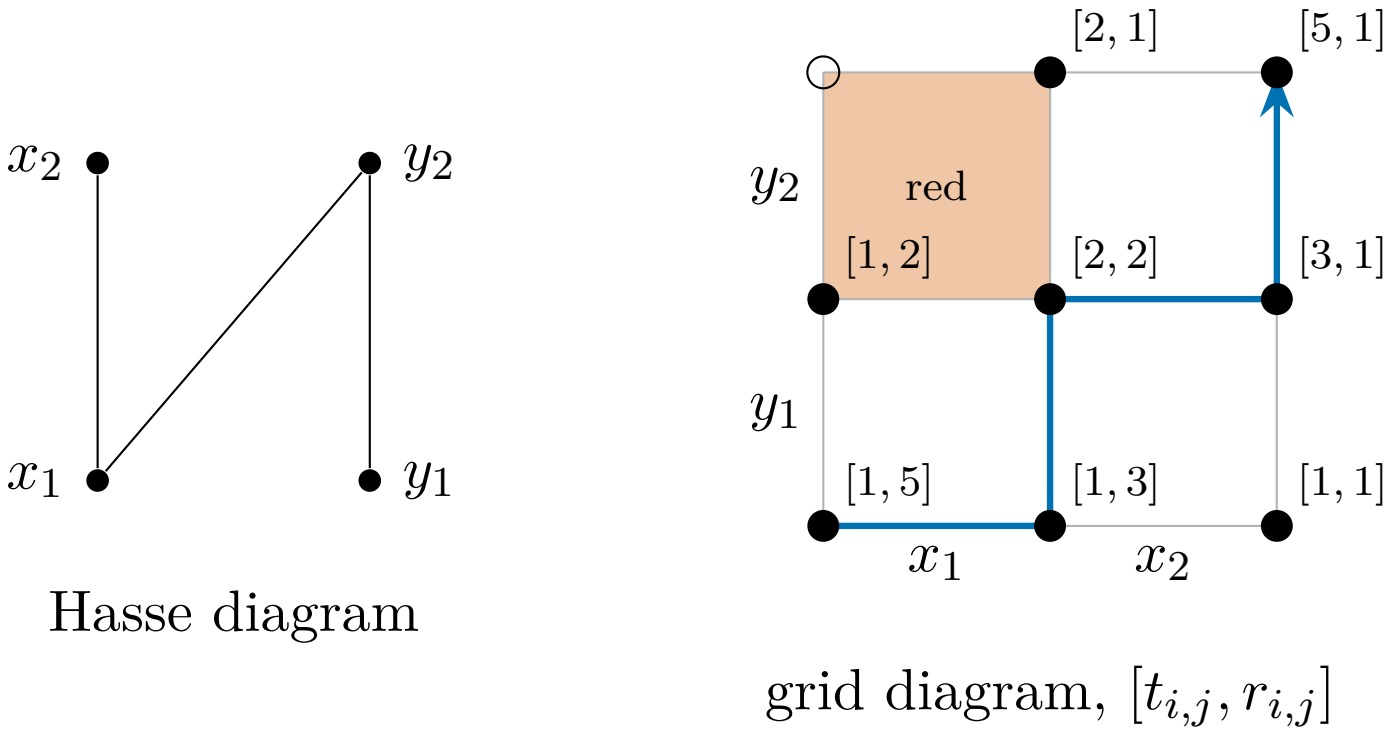
\begin{figure}[htb]
\centering
\begin{tikzpicture}[scale=1.5]
\begin{scope}[shift={(-3.2,0.2)}]
\node[circle,fill,inner sep=1.5pt,label=left:$x_1$] (x1) at (0,0) {};
\node[circle,fill,inner sep=1.5pt,label=left:$x_2$] (x2) at (0,1.4) {};
\node[circle,fill,inner sep=1.5pt,label=right:$y_1$] (y1) at (1.2,0) {};
\node[circle,fill,inner sep=1.5pt,label=right:$y_2$] (y2) at (1.2,1.4) {};
\draw (x1)--(x2); \draw (y1)--(y2); \draw (x1)--(y2);
\node at (0.6,-0.6) {Hasse diagram};
\end{scope}
\fill[redcell] (0,1) rectangle (1,2);
\draw[gray!60] (0,0) grid (2,2);
\draw[very thick,pathcol,-{Stealth}] (0,0)--(1,0)--(1,1)--(2,1)--(2,2);
\fill (0,0) circle (2pt); \node[font=\scriptsize,above right] at (0,0) {$[1,5]$};
\fill (0,1) circle (2pt); \node[font=\scriptsize,above right] at (0,1) {$[1,2]$};
\draw (0,2) circle (2pt);
\fill (1,0) circle (2pt); \node[font=\scriptsize,above right] at (1,0) {$[1,3]$};
\fill (1,1) circle (2pt); \node[font=\scriptsize,above right] at (1,1) {$[2,2]$};
\fill (1,2) circle (2pt); \node[font=\scriptsize,above right] at (1,2) {$[2,1]$};
\fill (2,0) circle (2pt); \node[font=\scriptsize,above right] at (2,0) {$[1,1]$};
\fill (2,1) circle (2pt); \node[font=\scriptsize,above right] at (2,1) {$[3,1]$};
\fill (2,2) circle (2pt); \node[font=\scriptsize,above right] at (2,2) {$[5,1]$};
\node[below] at (0.5,0) {$x_1$};
\node[below] at (1.5,0) {$x_2$};
\node[left] at (0,0.5) {$y_1$};
\node[left] at (0,1.5) {$y_2$};
\node[font=\scriptsize] at (0.5,1.5) {red};
\node at (1,-0.75) {grid diagram, $[t_{i,j},r_{i,j}]$};
\end{tikzpicture}
\caption{The N poset and its grid diagram. Each point $(i,j)$ of the region is labelled $[t_{i,j},r_{i,j}]$; the hollow point $(0,2)$ is not an ideal. The blue path is the linear extension $x_1y_1x_2y_2$.}
\label{fig:toy}
\end{figure}

\end{example}

\begin{definition}
For $(i,j)\in\Reg(P)$ let $t_{i,j}$ be the number of up-right paths from $(0,0)$ to $(i,j)$ in $\Reg(P)$, and $r_{i,j}$ the number of up-right paths from $(i,j)$ to $(s,t)$ in $\Reg(P)$. Set $t_{i,j}=r_{i,j}=0$ outside $\Reg(P)$.
\end{definition}

\begin{figure}[htb]
\centering
\begin{tikzpicture}[x=1.5cm,y=1.5cm]
  \draw[gray!60] (0,0) rectangle (1,1);
  \fill (0,1) circle (2pt) node[above left,font=\small]{$(i-1,j)$};
  \fill (1,0) circle (2pt) node[below right,font=\small]{$(i,j-1)$};
  \fill[pathcol] (1,1) circle (2.5pt) node[above right,font=\small]{$(i,j)$};
  \draw[-{Stealth},very thick,pathcol] (0,1)--(0.94,1);
  \draw[-{Stealth},very thick,pathcol] (1,0)--(1,0.94);
  \node[font=\small,align=center] at (0.5,-0.6) {$t$: last step comes\\from the left or from below};
  \begin{scope}[xshift=5.5cm]
  \draw[gray!60] (0,0) rectangle (1,1);
  \fill[greencol] (0,0) circle (2.5pt) node[below left,font=\small]{$(i,j)$};
  \fill (1,0) circle (2pt) node[below right,font=\small]{$(i+1,j)$};
  \fill (0,1) circle (2pt) node[above left,font=\small]{$(i,j+1)$};
  \draw[-{Stealth},very thick,greencol] (0,0)--(0.94,0);
  \draw[-{Stealth},very thick,greencol] (0,0)--(0,0.94);
  \node[font=\small,align=center] at (0.5,-0.6) {$r$: first step goes\\to the right or up};
  \end{scope}
\end{tikzpicture}
\caption{The recurrence \eqref{eq:pascal}. Left: $t_{i,j}=t_{i-1,j}+t_{i,j-1}$. Right: $r_{i,j}=r_{i+1,j}+r_{i,j+1}$.}
\label{fig:pascal}
\end{figure}
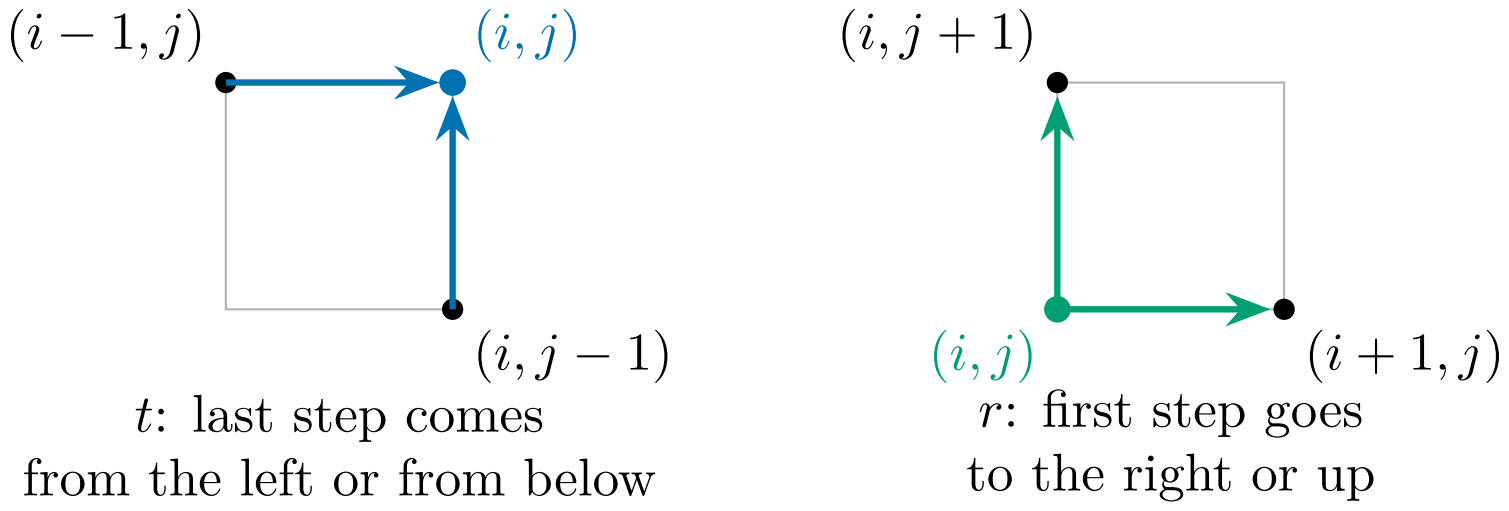

Then $t_{0,0}=r_{s,t}=1$ and, inside the region, the  recurrence holds:
\begin{equation}\label{eq:pascal}
t_{i,j}=t_{i-1,j}+t_{i,j-1},\qquad r_{i,j}=r_{i+1,j}+r_{i,j+1}.
\end{equation}
See Figure~\ref{fig:pascal}.

The number of linear extensions whose path passes through $(i,j)$ is $t_{i,j}r_{i,j}$.
\begin{definition}
    By the \emph{level}~$k$ we mean the anti-diagonal $i+j=k$, since its points correspond to the ideals with $k$ elements, that is, to the $k$-th rank level of the lattice of ideals of $P$.
\end{definition}

Every path meets each level~$k$ exactly once, so
\begin{equation}\label{eq:cut}
e(P)=\sum_{i+j=k}t_{i,j}\,r_{i,j}\qquad\text{for every }0\le k\le s+t .
\end{equation}
 In our posets an anti-diagonal meets the region in at most three points.

\begin{lemma}\label{lem:pair}
The number of linear extensions in which $x_i$ precedes $y_j$ is
\[
e(P;x_i\prec y_j)=\sum_{y<j}t_{i-1,y}\,r_{i,y}.
\]
\end{lemma}
\begin{proof}
The path places $x_i$ by the unique right step from column $i-1$ to column $i$, say at height $y$. At that moment exactly $y$ elements of $Y$ have been placed, so $x_i$ precedes $y_j$ if and only if $y<j$. The paths using the step $(i-1,y)\to(i,y)$ number $t_{i-1,y}r_{i,y}$.
\end{proof}

Geometrically, $x_i\prec y_j$ means that the path passes \emph{below} the cell $C_{i,j}$. So $\delta(P;x_i,y_j)=\min\{e(P;x_i\prec y_j),\,e(P;y_j\prec x_i)\}/e(P)$, where $e(P;y_j\prec x_i)=e(P)-e(P;x_i\prec y_j)$.

\begin{example}
    
Figure~\ref{fig:toy5} shows all five paths: the three extensions with $x_1\prec y_1$ are the paths that pass through $(1,0)$.

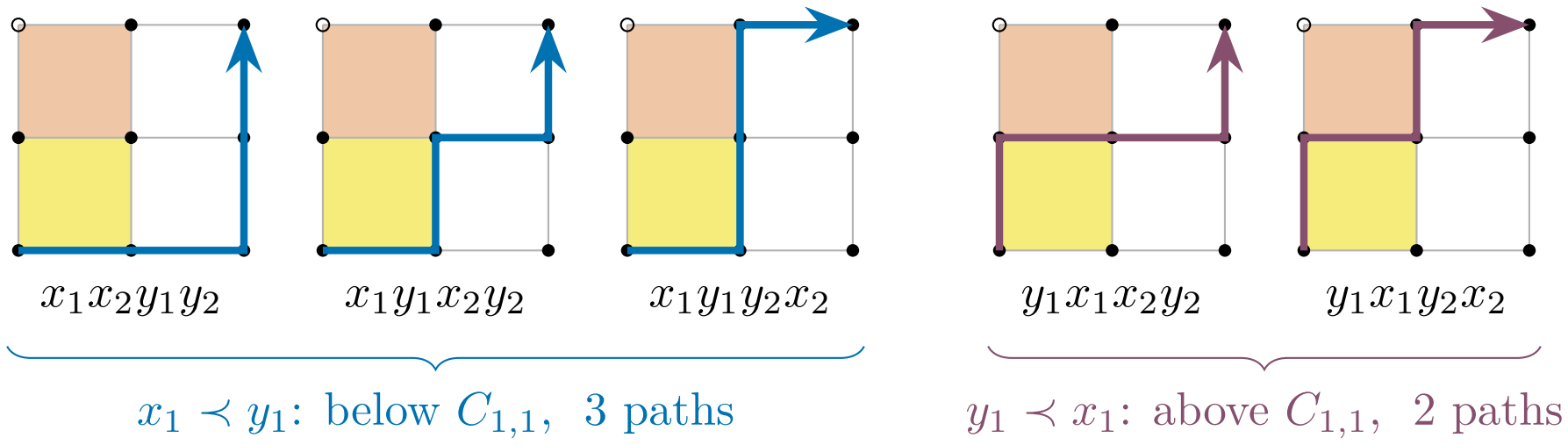
\begin{figure}[htb]
\centering
\begin{tikzpicture}[scale=0.85]
  \begin{scope}[xshift=0.00cm]
    \fill[redcell] (0,1) rectangle (1,2);
    \fill[yellowcell] (0,0) rectangle (1,1);
    \draw[gray!60] (0,0) grid (2,2);
    \foreach \p in {(0,0),(1,0),(2,0),(0,1),(1,1),(2,1),(1,2),(2,2)} \fill \p circle (1.6pt);
    \draw (0,2) circle (1.6pt);
    \draw[line width=1.6pt,pathcol,-{Stealth}] (0,0)--(1,0)--(2,0)--(2,1)--(2,2);
    \node[font=\small] at (1,-0.45) {$x_1x_2y_1y_2$};
  \end{scope}
  \begin{scope}[xshift=2.70cm]
    \fill[redcell] (0,1) rectangle (1,2);
    \fill[yellowcell] (0,0) rectangle (1,1);
    \draw[gray!60] (0,0) grid (2,2);
    \foreach \p in {(0,0),(1,0),(2,0),(0,1),(1,1),(2,1),(1,2),(2,2)} \fill \p circle (1.6pt);
    \draw (0,2) circle (1.6pt);
    \draw[line width=1.6pt,pathcol,-{Stealth}] (0,0)--(1,0)--(1,1)--(2,1)--(2,2);
    \node[font=\small] at (1,-0.45) {$x_1y_1x_2y_2$};
  \end{scope}
  \begin{scope}[xshift=5.40cm]
    \fill[redcell] (0,1) rectangle (1,2);
    \fill[yellowcell] (0,0) rectangle (1,1);
    \draw[gray!60] (0,0) grid (2,2);
    \foreach \p in {(0,0),(1,0),(2,0),(0,1),(1,1),(2,1),(1,2),(2,2)} \fill \p circle (1.6pt);
    \draw (0,2) circle (1.6pt);
    \draw[line width=1.6pt,pathcol,-{Stealth}] (0,0)--(1,0)--(1,1)--(1,2)--(2,2);
    \node[font=\small] at (1,-0.45) {$x_1y_1y_2x_2$};
  \end{scope}
  \begin{scope}[xshift=8.70cm]
    \fill[redcell] (0,1) rectangle (1,2);
    \fill[yellowcell] (0,0) rectangle (1,1);
    \draw[gray!60] (0,0) grid (2,2);
    \foreach \p in {(0,0),(1,0),(2,0),(0,1),(1,1),(2,1),(1,2),(2,2)} \fill \p circle (1.6pt);
    \draw (0,2) circle (1.6pt);
    \draw[line width=1.6pt,purplecol,-{Stealth}] (0,0)--(0,1)--(1,1)--(2,1)--(2,2);
    \node[font=\small] at (1,-0.45) {$y_1x_1x_2y_2$};
  \end{scope}
  \begin{scope}[xshift=11.40cm]
    \fill[redcell] (0,1) rectangle (1,2);
    \fill[yellowcell] (0,0) rectangle (1,1);
    \draw[gray!60] (0,0) grid (2,2);
    \foreach \p in {(0,0),(1,0),(2,0),(0,1),(1,1),(2,1),(1,2),(2,2)} \fill \p circle (1.6pt);
    \draw (0,2) circle (1.6pt);
    \draw[line width=1.6pt,purplecol,-{Stealth}] (0,0)--(0,1)--(1,1)--(1,2)--(2,2);
    \node[font=\small] at (1,-0.45) {$y_1x_1y_2x_2$};
  \end{scope}
  \draw[decorate,decoration={brace,amplitude=5pt,mirror},pathcol] (-0.1,-0.85) -- (7.5,-0.85) node[midway,below=6pt,font=\small]{$x_1\prec y_1$: below $C_{1,1}$, \ $3$ paths};
  \draw[decorate,decoration={brace,amplitude=5pt,mirror},purplecol] (8.6,-0.85) -- (13.5,-0.85) node[midway,below=6pt,font=\small]{$y_1\prec x_1$: above $C_{1,1}$, \ $2$ paths};
\end{tikzpicture}
\caption{The five linear extensions of the N poset as lattice paths. The red cell is the relation $x_1<y_2$, which removes the point $(0,2)$. The question ``is $x_1$ before $y_1$?'' splits the paths $3:2$ according to the side of the yellow cell $C_{1,1}$ on which they pass.}
\label{fig:toy5}
\end{figure}

\end{example} 
\medskip\noindent\emph{Duality.} If $P$ has an order-reversing bijection to itself that exchanges the two chains, $x_i\mapsto y_{s+1-i}$ and $y_j\mapsto x_{s+1-j}$ (so $s=t$), then the region is symmetric under the reflection $(i,j)\mapsto(s-j,s-i)$ in the anti-diagonal, and
\begin{equation}\label{eq:dual}
r_{i,j}=t_{s-j,\,s-i}.
\end{equation}
Consequently $\delta(P;x_i,y_j)=\delta(P;x_{s+1-j},y_{s+1-i})$, the value of the dual cell $C_{s+1-j,\,s+1-i}$, so it suffices to examine the cells with $i+j\le s+1$.

\subsection{The family as grid diagrams}\label{sec:transfer}

We use two conflicting indexings for posets. Following Peczarski, we label the elements so that one chain consists of the even labels and the other of the odd labels. When we work with lattice paths, however, it is more convenient to index one chain by $x$'s and the other by $y$'s. We will always state which labelling we use.

The two indexings are related by $x_r\leftrightarrow 2r-2$, $y_r\leftrightarrow 2r-1$. 
In these labels $U_a$ has the two chains $x_1<\dots<x_s$ and $y_1<\dots<y_s$, and the additional cover relations
\begin{itemize}
\item $y_{i-2}<x_i$ for every even $i$ with $4\le i\le s-1$;
\item $x_{j-1}<y_j$ for every $2\le j\le s$ with $j\notin M_a$.
\end{itemize}

So the ``upward'' rungs $x_{j-1}<y_j$ are broken at the positions of $M_a$, and the set $M_a$ is symmetric under $j\mapsto s+2-j$.

\begin{figure}[htb]
\centering
\begin{tikzpicture}[scale=0.78]
\fill[redcell] (0,1) rectangle (1,2);
\fill[redcell] (0,2) rectangle (1,3);
\fill[redcell] (0,3) rectangle (1,4);
\fill[redcell] (0,4) rectangle (1,5);
\fill[redcell] (0,5) rectangle (1,6);
\fill[redcell] (0,6) rectangle (1,7);
\fill[redcell] (0,7) rectangle (1,8);
\fill[redcell] (0,8) rectangle (1,9);
\fill[redcell] (0,9) rectangle (1,10);
\fill[redcell] (0,10) rectangle (1,11);
\fill[redcell] (0,11) rectangle (1,12);
\fill[redcell] (0,12) rectangle (1,13);
\fill[redcell] (0,13) rectangle (1,14);
\fill[redcell] (0,14) rectangle (1,15);
\fill[redcell] (0,15) rectangle (1,16);
\fill[redcell] (0,16) rectangle (1,17);
\fill[redcell] (1,2) rectangle (2,3);
\fill[redcell] (1,3) rectangle (2,4);
\fill[redcell] (1,4) rectangle (2,5);
\fill[redcell] (1,5) rectangle (2,6);
\fill[redcell] (1,6) rectangle (2,7);
\fill[redcell] (1,7) rectangle (2,8);
\fill[redcell] (1,8) rectangle (2,9);
\fill[redcell] (1,9) rectangle (2,10);
\fill[redcell] (1,10) rectangle (2,11);
\fill[redcell] (1,11) rectangle (2,12);
\fill[redcell] (1,12) rectangle (2,13);
\fill[redcell] (1,13) rectangle (2,14);
\fill[redcell] (1,14) rectangle (2,15);
\fill[redcell] (1,15) rectangle (2,16);
\fill[redcell] (1,16) rectangle (2,17);
\fill[redcell] (2,3) rectangle (3,4);
\fill[redcell] (2,4) rectangle (3,5);
\fill[redcell] (2,5) rectangle (3,6);
\fill[redcell] (2,6) rectangle (3,7);
\fill[redcell] (2,7) rectangle (3,8);
\fill[redcell] (2,8) rectangle (3,9);
\fill[redcell] (2,9) rectangle (3,10);
\fill[redcell] (2,10) rectangle (3,11);
\fill[redcell] (2,11) rectangle (3,12);
\fill[redcell] (2,12) rectangle (3,13);
\fill[redcell] (2,13) rectangle (3,14);
\fill[redcell] (2,14) rectangle (3,15);
\fill[redcell] (2,15) rectangle (3,16);
\fill[redcell] (2,16) rectangle (3,17);
\fill[bluecell] (3,0) rectangle (4,1);
\fill[bluecell] (3,1) rectangle (4,2);
\fill[redcell] (3,4) rectangle (4,5);
\fill[redcell] (3,5) rectangle (4,6);
\fill[redcell] (3,6) rectangle (4,7);
\fill[redcell] (3,7) rectangle (4,8);
\fill[redcell] (3,8) rectangle (4,9);
\fill[redcell] (3,9) rectangle (4,10);
\fill[redcell] (3,10) rectangle (4,11);
\fill[redcell] (3,11) rectangle (4,12);
\fill[redcell] (3,12) rectangle (4,13);
\fill[redcell] (3,13) rectangle (4,14);
\fill[redcell] (3,14) rectangle (4,15);
\fill[redcell] (3,15) rectangle (4,16);
\fill[redcell] (3,16) rectangle (4,17);
\fill[bluecell] (4,0) rectangle (5,1);
\fill[bluecell] (4,1) rectangle (5,2);
\fill[redcell] (4,6) rectangle (5,7);
\fill[redcell] (4,7) rectangle (5,8);
\fill[redcell] (4,8) rectangle (5,9);
\fill[redcell] (4,9) rectangle (5,10);
\fill[redcell] (4,10) rectangle (5,11);
\fill[redcell] (4,11) rectangle (5,12);
\fill[redcell] (4,12) rectangle (5,13);
\fill[redcell] (4,13) rectangle (5,14);
\fill[redcell] (4,14) rectangle (5,15);
\fill[redcell] (4,15) rectangle (5,16);
\fill[redcell] (4,16) rectangle (5,17);
\fill[bluecell] (5,0) rectangle (6,1);
\fill[bluecell] (5,1) rectangle (6,2);
\fill[bluecell] (5,2) rectangle (6,3);
\fill[bluecell] (5,3) rectangle (6,4);
\fill[redcell] (5,6) rectangle (6,7);
\fill[redcell] (5,7) rectangle (6,8);
\fill[redcell] (5,8) rectangle (6,9);
\fill[redcell] (5,9) rectangle (6,10);
\fill[redcell] (5,10) rectangle (6,11);
\fill[redcell] (5,11) rectangle (6,12);
\fill[redcell] (5,12) rectangle (6,13);
\fill[redcell] (5,13) rectangle (6,14);
\fill[redcell] (5,14) rectangle (6,15);
\fill[redcell] (5,15) rectangle (6,16);
\fill[redcell] (5,16) rectangle (6,17);
\fill[bluecell] (6,0) rectangle (7,1);
\fill[bluecell] (6,1) rectangle (7,2);
\fill[bluecell] (6,2) rectangle (7,3);
\fill[bluecell] (6,3) rectangle (7,4);
\fill[redcell] (6,8) rectangle (7,9);
\fill[redcell] (6,9) rectangle (7,10);
\fill[redcell] (6,10) rectangle (7,11);
\fill[redcell] (6,11) rectangle (7,12);
\fill[redcell] (6,12) rectangle (7,13);
\fill[redcell] (6,13) rectangle (7,14);
\fill[redcell] (6,14) rectangle (7,15);
\fill[redcell] (6,15) rectangle (7,16);
\fill[redcell] (6,16) rectangle (7,17);
\fill[bluecell] (7,0) rectangle (8,1);
\fill[bluecell] (7,1) rectangle (8,2);
\fill[bluecell] (7,2) rectangle (8,3);
\fill[bluecell] (7,3) rectangle (8,4);
\fill[bluecell] (7,4) rectangle (8,5);
\fill[bluecell] (7,5) rectangle (8,6);
\fill[redcell] (7,8) rectangle (8,9);
\fill[redcell] (7,9) rectangle (8,10);
\fill[redcell] (7,10) rectangle (8,11);
\fill[redcell] (7,11) rectangle (8,12);
\fill[redcell] (7,12) rectangle (8,13);
\fill[redcell] (7,13) rectangle (8,14);
\fill[redcell] (7,14) rectangle (8,15);
\fill[redcell] (7,15) rectangle (8,16);
\fill[redcell] (7,16) rectangle (8,17);
\fill[bluecell] (8,0) rectangle (9,1);
\fill[bluecell] (8,1) rectangle (9,2);
\fill[bluecell] (8,2) rectangle (9,3);
\fill[bluecell] (8,3) rectangle (9,4);
\fill[bluecell] (8,4) rectangle (9,5);
\fill[bluecell] (8,5) rectangle (9,6);
\fill[redcell] (8,9) rectangle (9,10);
\fill[redcell] (8,10) rectangle (9,11);
\fill[redcell] (8,11) rectangle (9,12);
\fill[redcell] (8,12) rectangle (9,13);
\fill[redcell] (8,13) rectangle (9,14);
\fill[redcell] (8,14) rectangle (9,15);
\fill[redcell] (8,15) rectangle (9,16);
\fill[redcell] (8,16) rectangle (9,17);
\fill[bluecell] (9,0) rectangle (10,1);
\fill[bluecell] (9,1) rectangle (10,2);
\fill[bluecell] (9,2) rectangle (10,3);
\fill[bluecell] (9,3) rectangle (10,4);
\fill[bluecell] (9,4) rectangle (10,5);
\fill[bluecell] (9,5) rectangle (10,6);
\fill[bluecell] (9,6) rectangle (10,7);
\fill[bluecell] (9,7) rectangle (10,8);
\fill[redcell] (9,11) rectangle (10,12);
\fill[redcell] (9,12) rectangle (10,13);
\fill[redcell] (9,13) rectangle (10,14);
\fill[redcell] (9,14) rectangle (10,15);
\fill[redcell] (9,15) rectangle (10,16);
\fill[redcell] (9,16) rectangle (10,17);
\fill[bluecell] (10,0) rectangle (11,1);
\fill[bluecell] (10,1) rectangle (11,2);
\fill[bluecell] (10,2) rectangle (11,3);
\fill[bluecell] (10,3) rectangle (11,4);
\fill[bluecell] (10,4) rectangle (11,5);
\fill[bluecell] (10,5) rectangle (11,6);
\fill[bluecell] (10,6) rectangle (11,7);
\fill[bluecell] (10,7) rectangle (11,8);
\fill[redcell] (10,11) rectangle (11,12);
\fill[redcell] (10,12) rectangle (11,13);
\fill[redcell] (10,13) rectangle (11,14);
\fill[redcell] (10,14) rectangle (11,15);
\fill[redcell] (10,15) rectangle (11,16);
\fill[redcell] (10,16) rectangle (11,17);
\fill[bluecell] (11,0) rectangle (12,1);
\fill[bluecell] (11,1) rectangle (12,2);
\fill[bluecell] (11,2) rectangle (12,3);
\fill[bluecell] (11,3) rectangle (12,4);
\fill[bluecell] (11,4) rectangle (12,5);
\fill[bluecell] (11,5) rectangle (12,6);
\fill[bluecell] (11,6) rectangle (12,7);
\fill[bluecell] (11,7) rectangle (12,8);
\fill[bluecell] (11,8) rectangle (12,9);
\fill[bluecell] (11,9) rectangle (12,10);
\fill[redcell] (11,13) rectangle (12,14);
\fill[redcell] (11,14) rectangle (12,15);
\fill[redcell] (11,15) rectangle (12,16);
\fill[redcell] (11,16) rectangle (12,17);
\fill[bluecell] (12,0) rectangle (13,1);
\fill[bluecell] (12,1) rectangle (13,2);
\fill[bluecell] (12,2) rectangle (13,3);
\fill[bluecell] (12,3) rectangle (13,4);
\fill[bluecell] (12,4) rectangle (13,5);
\fill[bluecell] (12,5) rectangle (13,6);
\fill[bluecell] (12,6) rectangle (13,7);
\fill[bluecell] (12,7) rectangle (13,8);
\fill[bluecell] (12,8) rectangle (13,9);
\fill[bluecell] (12,9) rectangle (13,10);
\fill[redcell] (12,13) rectangle (13,14);
\fill[redcell] (12,14) rectangle (13,15);
\fill[redcell] (12,15) rectangle (13,16);
\fill[redcell] (12,16) rectangle (13,17);
\fill[bluecell] (13,0) rectangle (14,1);
\fill[bluecell] (13,1) rectangle (14,2);
\fill[bluecell] (13,2) rectangle (14,3);
\fill[bluecell] (13,3) rectangle (14,4);
\fill[bluecell] (13,4) rectangle (14,5);
\fill[bluecell] (13,5) rectangle (14,6);
\fill[bluecell] (13,6) rectangle (14,7);
\fill[bluecell] (13,7) rectangle (14,8);
\fill[bluecell] (13,8) rectangle (14,9);
\fill[bluecell] (13,9) rectangle (14,10);
\fill[bluecell] (13,10) rectangle (14,11);
\fill[bluecell] (13,11) rectangle (14,12);
\fill[redcell] (13,14) rectangle (14,15);
\fill[redcell] (13,15) rectangle (14,16);
\fill[redcell] (13,16) rectangle (14,17);
\fill[bluecell] (14,0) rectangle (15,1);
\fill[bluecell] (14,1) rectangle (15,2);
\fill[bluecell] (14,2) rectangle (15,3);
\fill[bluecell] (14,3) rectangle (15,4);
\fill[bluecell] (14,4) rectangle (15,5);
\fill[bluecell] (14,5) rectangle (15,6);
\fill[bluecell] (14,6) rectangle (15,7);
\fill[bluecell] (14,7) rectangle (15,8);
\fill[bluecell] (14,8) rectangle (15,9);
\fill[bluecell] (14,9) rectangle (15,10);
\fill[bluecell] (14,10) rectangle (15,11);
\fill[bluecell] (14,11) rectangle (15,12);
\fill[redcell] (14,15) rectangle (15,16);
\fill[redcell] (14,16) rectangle (15,17);
\fill[bluecell] (15,0) rectangle (16,1);
\fill[bluecell] (15,1) rectangle (16,2);
\fill[bluecell] (15,2) rectangle (16,3);
\fill[bluecell] (15,3) rectangle (16,4);
\fill[bluecell] (15,4) rectangle (16,5);
\fill[bluecell] (15,5) rectangle (16,6);
\fill[bluecell] (15,6) rectangle (16,7);
\fill[bluecell] (15,7) rectangle (16,8);
\fill[bluecell] (15,8) rectangle (16,9);
\fill[bluecell] (15,9) rectangle (16,10);
\fill[bluecell] (15,10) rectangle (16,11);
\fill[bluecell] (15,11) rectangle (16,12);
\fill[bluecell] (15,12) rectangle (16,13);
\fill[bluecell] (15,13) rectangle (16,14);
\fill[redcell] (15,16) rectangle (16,17);
\fill[bluecell] (16,0) rectangle (17,1);
\fill[bluecell] (16,1) rectangle (17,2);
\fill[bluecell] (16,2) rectangle (17,3);
\fill[bluecell] (16,3) rectangle (17,4);
\fill[bluecell] (16,4) rectangle (17,5);
\fill[bluecell] (16,5) rectangle (17,6);
\fill[bluecell] (16,6) rectangle (17,7);
\fill[bluecell] (16,7) rectangle (17,8);
\fill[bluecell] (16,8) rectangle (17,9);
\fill[bluecell] (16,9) rectangle (17,10);
\fill[bluecell] (16,10) rectangle (17,11);
\fill[bluecell] (16,11) rectangle (17,12);
\fill[bluecell] (16,12) rectangle (17,13);
\fill[bluecell] (16,13) rectangle (17,14);
\fill[yellowcell] (0,0) rectangle (1,1);
\fill[pattern=north east lines,pattern color=purplecol] (3,2) rectangle (4,3);
\draw[gray!35,very thin] (0,0) grid (17,17);
\draw[seamcol,thick,dashed] (0,16)--(16,0);
\draw[greencol,thick] (0,17)--(17,0);
\draw[very thick,pathcol,opacity=0.75] (0,0)--(1,0)--(1,1)--(2,1)--(2,2)--(3,2)--(3,3)--(4,3)--(4,4)--(5,4)--(5,5)--(6,5)--(6,6)--(7,6)--(7,7)--(8,7)--(8,8)--(9,8)--(9,9)--(10,9)--(10,10)--(11,10)--(11,11)--(12,11)--(12,12)--(13,12)--(13,13)--(14,13)--(14,14)--(15,14)--(15,15)--(16,15)--(16,16)--(17,16)--(17,17);
\draw[purplecol,line width=2.2pt,-{Stealth}] (3,2)--(4,2);
\fill (0,0) circle (1.5pt);
\node[font=\fontsize{6.5}{7}\selectfont,above left,inner sep=1pt] at (0,0) {1};
\fill (0,1) circle (1.5pt);
\node[font=\fontsize{6.5}{7}\selectfont,above left,inner sep=1pt] at (0,1) {1};
\fill (1,0) circle (1.5pt);
\node[font=\fontsize{6.5}{7}\selectfont,above left,inner sep=1pt] at (1,0) {1};
\fill (1,1) circle (1.5pt);
\node[font=\fontsize{6.5}{7}\selectfont,above left,inner sep=1pt] at (1,1) {2};
\fill (1,2) circle (1.5pt);
\node[font=\fontsize{6.5}{7}\selectfont,above left,inner sep=1pt] at (1,2) {2};
\fill (2,0) circle (1.5pt);
\node[font=\fontsize{6.5}{7}\selectfont,above left,inner sep=1pt] at (2,0) {1};
\fill (2,1) circle (1.5pt);
\node[font=\fontsize{6.5}{7}\selectfont,above left,inner sep=1pt] at (2,1) {3};
\fill (2,2) circle (1.5pt);
\node[font=\fontsize{6.5}{7}\selectfont,above left,inner sep=1pt] at (2,2) {5};
\fill (2,3) circle (1.5pt);
\node[font=\fontsize{6.5}{7}\selectfont,above left,inner sep=1pt] at (2,3) {5};
\fill (3,0) circle (1.5pt);
\node[font=\fontsize{6.5}{7}\selectfont,above left,inner sep=1pt] at (3,0) {1};
\fill (3,1) circle (1.5pt);
\node[font=\fontsize{6.5}{7}\selectfont,above left,inner sep=1pt] at (3,1) {4};
\fill (3,2) circle (1.5pt);
\node[font=\fontsize{6.5}{7}\selectfont,above left,inner sep=1pt] at (3,2) {9};
\fill (3,3) circle (1.5pt);
\node[font=\fontsize{6.5}{7}\selectfont,above left,inner sep=1pt] at (3,3) {14};
\fill (3,4) circle (1.5pt);
\node[font=\fontsize{6.5}{7}\selectfont,above left,inner sep=1pt] at (3,4) {14};
\fill (4,2) circle (1.5pt);
\node[font=\fontsize{6.5}{7}\selectfont,above left,inner sep=1pt] at (4,2) {9};
\fill (4,3) circle (1.5pt);
\node[font=\fontsize{6.5}{7}\selectfont,above left,inner sep=1pt] at (4,3) {23};
\fill (4,4) circle (1.5pt);
\node[font=\fontsize{6.5}{7}\selectfont,above left,inner sep=1pt] at (4,4) {37};
\fill (4,5) circle (1.5pt);
\node[font=\fontsize{6.5}{7}\selectfont,above left,inner sep=1pt] at (4,5) {37};
\fill (4,6) circle (1.5pt);
\node[font=\fontsize{6.5}{7}\selectfont,above left,inner sep=1pt] at (4,6) {37};
\fill (5,2) circle (1.5pt);
\node[font=\fontsize{6.5}{7}\selectfont,above left,inner sep=1pt] at (5,2) {9};
\fill (5,3) circle (1.5pt);
\node[font=\fontsize{6.5}{7}\selectfont,above left,inner sep=1pt] at (5,3) {32};
\fill (5,4) circle (1.5pt);
\node[font=\fontsize{6.5}{7}\selectfont,above left,inner sep=1pt] at (5,4) {69};
\fill (5,5) circle (1.5pt);
\node[font=\fontsize{6.5}{7}\selectfont,above left,inner sep=1pt] at (5,5) {106};
\fill (5,6) circle (1.5pt);
\node[font=\fontsize{6.5}{7}\selectfont,above left,inner sep=1pt] at (5,6) {143};
\fill (6,4) circle (1.5pt);
\node[font=\fontsize{6.5}{7}\selectfont,above left,inner sep=1pt] at (6,4) {69};
\fill (6,5) circle (1.5pt);
\node[font=\fontsize{6.5}{7}\selectfont,above left,inner sep=1pt] at (6,5) {175};
\fill (6,6) circle (1.5pt);
\node[font=\fontsize{6.5}{7}\selectfont,above left,inner sep=1pt] at (6,6) {318};
\fill (6,7) circle (1.5pt);
\node[font=\fontsize{6.5}{7}\selectfont,above left,inner sep=1pt] at (6,7) {318};
\fill (6,8) circle (1.5pt);
\node[font=\fontsize{6.5}{7}\selectfont,above left,inner sep=1pt] at (6,8) {318};
\fill (7,4) circle (1.5pt);
\node[font=\fontsize{6.5}{7}\selectfont,above left,inner sep=1pt] at (7,4) {69};
\fill (7,5) circle (1.5pt);
\node[font=\fontsize{6.5}{7}\selectfont,above left,inner sep=1pt] at (7,5) {244};
\fill (7,6) circle (1.5pt);
\node[font=\fontsize{6.5}{7}\selectfont,above left,inner sep=1pt] at (7,6) {562};
\fill (7,7) circle (1.5pt);
\node[font=\fontsize{6.5}{7}\selectfont,above left,inner sep=1pt] at (7,7) {880};
\fill (7,8) circle (1.5pt);
\node[font=\fontsize{6.5}{7}\selectfont,above left,inner sep=1pt] at (7,8) {1198};
\fill (8,6) circle (1.5pt);
\node[font=\fontsize{6.5}{7}\selectfont,above left,inner sep=1pt] at (8,6) {562};
\fill (8,7) circle (1.5pt);
\node[font=\fontsize{6.5}{7}\selectfont,above left,inner sep=1pt] at (8,7) {1442};
\fill (8,8) circle (1.5pt);
\node[font=\fontsize{6.5}{7}\selectfont,above left,inner sep=1pt] at (8,8) {2640};
\fill (8,9) circle (1.5pt);
\fill (9,6) circle (1.5pt);
\node[font=\fontsize{6.5}{7}\selectfont,above left,inner sep=1pt] at (9,6) {562};
\fill (9,7) circle (1.5pt);
\node[font=\fontsize{6.5}{7}\selectfont,above left,inner sep=1pt] at (9,7) {2004};
\fill (9,8) circle (1.5pt);
\fill (9,9) circle (1.5pt);
\fill (9,10) circle (1.5pt);
\fill (9,11) circle (1.5pt);
\fill (10,8) circle (1.5pt);
\fill (10,9) circle (1.5pt);
\fill (10,10) circle (1.5pt);
\fill (10,11) circle (1.5pt);
\fill (11,8) circle (1.5pt);
\fill (11,9) circle (1.5pt);
\fill (11,10) circle (1.5pt);
\fill (11,11) circle (1.5pt);
\fill (11,12) circle (1.5pt);
\fill (11,13) circle (1.5pt);
\fill (12,10) circle (1.5pt);
\fill (12,11) circle (1.5pt);
\fill (12,12) circle (1.5pt);
\fill (12,13) circle (1.5pt);
\fill (13,10) circle (1.5pt);
\fill (13,11) circle (1.5pt);
\fill (13,12) circle (1.5pt);
\fill (13,13) circle (1.5pt);
\fill (13,14) circle (1.5pt);
\fill (14,12) circle (1.5pt);
\fill (14,13) circle (1.5pt);
\fill (14,14) circle (1.5pt);
\fill (14,15) circle (1.5pt);
\fill (15,12) circle (1.5pt);
\fill (15,13) circle (1.5pt);
\fill (15,14) circle (1.5pt);
\fill (15,15) circle (1.5pt);
\fill (15,16) circle (1.5pt);
\fill (16,14) circle (1.5pt);
\fill (16,15) circle (1.5pt);
\fill (16,16) circle (1.5pt);
\fill (16,17) circle (1.5pt);
\fill (17,14) circle (1.5pt);
\fill (17,15) circle (1.5pt);
\fill (17,16) circle (1.5pt);
\fill (17,17) circle (1.5pt);
\node[below,font=\tiny] at (0,-0.05) {0};
\node[below,font=\tiny] at (1,-0.05) {1};
\node[below,font=\tiny] at (2,-0.05) {2};
\node[below,font=\tiny] at (3,-0.05) {3};
\node[below,font=\tiny] at (4,-0.05) {4};
\node[below,font=\tiny] at (5,-0.05) {5};
\node[below,font=\tiny] at (6,-0.05) {6};
\node[below,font=\tiny] at (7,-0.05) {7};
\node[below,font=\tiny] at (8,-0.05) {8};
\node[below,font=\tiny] at (9,-0.05) {9};
\node[below,font=\tiny] at (10,-0.05) {10};
\node[below,font=\tiny] at (11,-0.05) {11};
\node[below,font=\tiny] at (12,-0.05) {12};
\node[below,font=\tiny] at (13,-0.05) {13};
\node[below,font=\tiny] at (14,-0.05) {14};
\node[below,font=\tiny] at (15,-0.05) {15};
\node[below,font=\tiny] at (16,-0.05) {16};
\node[below,font=\tiny] at (17,-0.05) {17};
\node[left,font=\tiny] at (-0.05,0) {0};
\node[left,font=\tiny] at (-0.05,1) {1};
\node[left,font=\tiny] at (-0.05,2) {2};
\node[left,font=\tiny] at (-0.05,3) {3};
\node[left,font=\tiny] at (-0.05,4) {4};
\node[left,font=\tiny] at (-0.05,5) {5};
\node[left,font=\tiny] at (-0.05,6) {6};
\node[left,font=\tiny] at (-0.05,7) {7};
\node[left,font=\tiny] at (-0.05,8) {8};
\node[left,font=\tiny] at (-0.05,9) {9};
\node[left,font=\tiny] at (-0.05,10) {10};
\node[left,font=\tiny] at (-0.05,11) {11};
\node[left,font=\tiny] at (-0.05,12) {12};
\node[left,font=\tiny] at (-0.05,13) {13};
\node[left,font=\tiny] at (-0.05,14) {14};
\node[left,font=\tiny] at (-0.05,15) {15};
\node[left,font=\tiny] at (-0.05,16) {16};
\node[left,font=\tiny] at (-0.05,17) {17};
\node[seamtext,font=\scriptsize,rotate=-45,fill=white,inner sep=1pt] at (13.0,2.3) {seam, level 16};
\node[greentext,font=\scriptsize,rotate=-45,fill=white,inner sep=1pt] at (15.2,2.6) {centre $i+j=s$};
\end{tikzpicture}
\caption{The grid diagram of $U_0$ ($s=17$). Red cells: $x_i<y_j$. Blue cells: $y_j<x_i$. Dots: the region $\Reg(U_0)$, with the values $t_{i,j}$ printed up to level $16$. Thick blue line: the path of the linear extension $0,1,2,\dots,33$ (alternately one $x$ and one $y$). Yellow: the cell $C_{1,1}$, the most balanced pair. Hatched purple: the cell $C_{4,3}$, the runner-up; the purple arrow is the only right step in the sum for $e(U_0;x_4\prec y_3)$ in Lemma~\ref{lem:pair}. Dashed orange: seam~$1$, at level $16$ (Section~\ref{sec:transfer}). Green: the centre $i+j=s$.}
\label{fig:U0}
\end{figure}
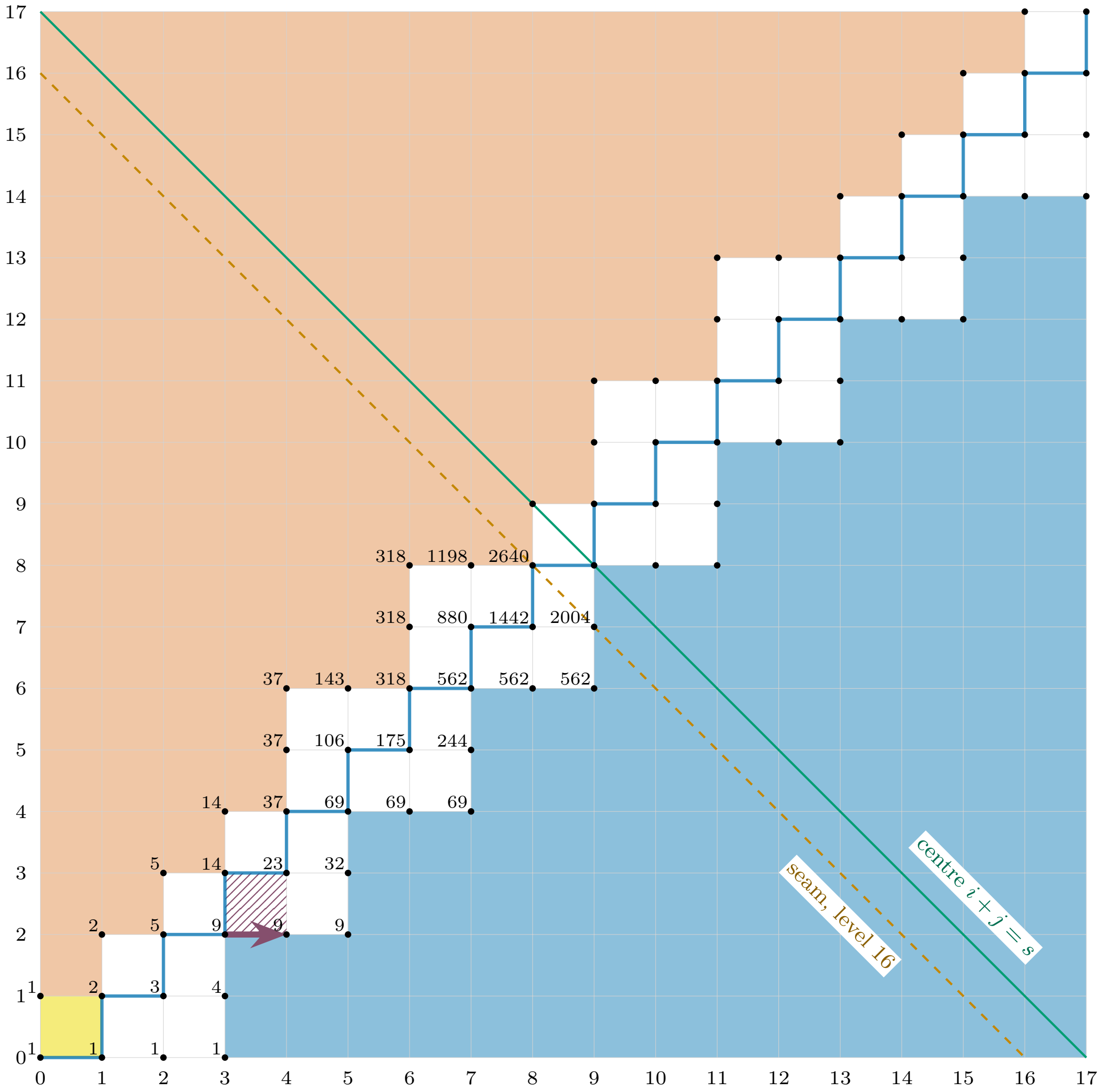

From Figure~\ref{fig:ladder U1} one concludes that 
\[
\alpha_j=\begin{cases}j-1,& j\notin M_a,\\ j-2,& j\in M_a,\end{cases}\qquad
\beta_i=\begin{cases}i-2,& i\text{ even},\ 4\le i\le s-1,\\ \beta_{i-1},&\text{otherwise}\end{cases}
\]
(with $\alpha_1=\beta_1=0$). So $\Reg(U_a)$ is a narrow band around the diagonal; see Figure~\ref{fig:U0}. Since $M_a$ is symmetric, $U_a$ is self-dual in the sense of \eqref{eq:dual}.

The anti-diagonals of $\Reg(U_a)$ contain one, two or three points (Figure~\ref{fig:ideals}).

\begin{lemma}\label{lem:seam}
For $1\le m\le a+1$ the anti-diagonal $i+j=8+8m$ meets $\Reg(U_a)$ in exactly the two points
\[
P_m=(4m+4,\,4m+4),\qquad Q_m=(4m+5,\,4m+3).
\]
\end{lemma}
\begin{proof}
 Put $k=4m+4$. A point $(i,j)$ is in $\Reg(U_a)$ exactly when $\alpha_j\le i$ and $\beta_i\le j$ (Section~\ref{sec:grid}). 
  
The two points $P_m=(k,k)$ and $Q_m=(k+1,k-1)$ satisfy $\alpha_{k-1}=\alpha_k=\beta_k=\beta_{k+1}=k-2$. 
See the first row of Figure~\ref{fig:ideals}.

\end{proof}

We call level $8+8m$, with its two points $P_m$ and $Q_m$, \emph{seam}~$m$. The part of $\Reg(U_a)$ from level $0$ to seam~$1$ is the \emph{left cap}, and for $1\le m\le a$ the part between seam~$m$ and seam~$m+1$ is the $m$-th \emph{block}; together the blocks form the \emph{core}. We borrow these names from Xu (Section~2 of his preprint), with one difference: Xu cuts the grid along rows, while we cut it along anti-diagonals, so our pieces are separated by levels. Xu also uses the word \emph{seam}, but for a different object: his central seam is the band of eleven rows around the centre of the reflection, between the two copies of the core. Our seam~$m$ is a single level, the anti-diagonal $i+j=8+8m$, where one piece of the region ends and the next begins.

Put
\[
A_m=t(P_m),\quad C_m=t(Q_m),\quad B_m=A_m+C_m,\qquad V_m=r(P_m),\quad U_m=r(Q_m).
\]
By the identity \eqref{eq:cut},
\begin{equation}\label{eq:seamcut}
e(U_a)=A_mV_m+C_mU_m\qquad(1\le m\le a+1).
\end{equation}
Every $t_{i,j}$ with $i+j\ge 8+8m$ is a fixed linear combination of $A_m$ and $C_m$; dually every $r_{i,j}$ with $i+j\le 8+8m$ is a linear combination of $V_m$ and $U_m$.

The first sixteen anti-diagonals of $\Reg(U_a)$ do not depend on $a$, and the recurrence~\eqref{eq:pascal} gives the values printed in Figure~\ref{fig:U0}; at the first seam (level $16$) they are $(A_1,C_1)=(t_{8,8},t_{9,7})=(2640,2004)$, so $B_1=4644$. These are the values at the same points of Sah's grid for $T_n$~\cite[Figure 9]{wi2}: $U_a$ and $T_n$ have the same left cap and differ only in the repeating block.

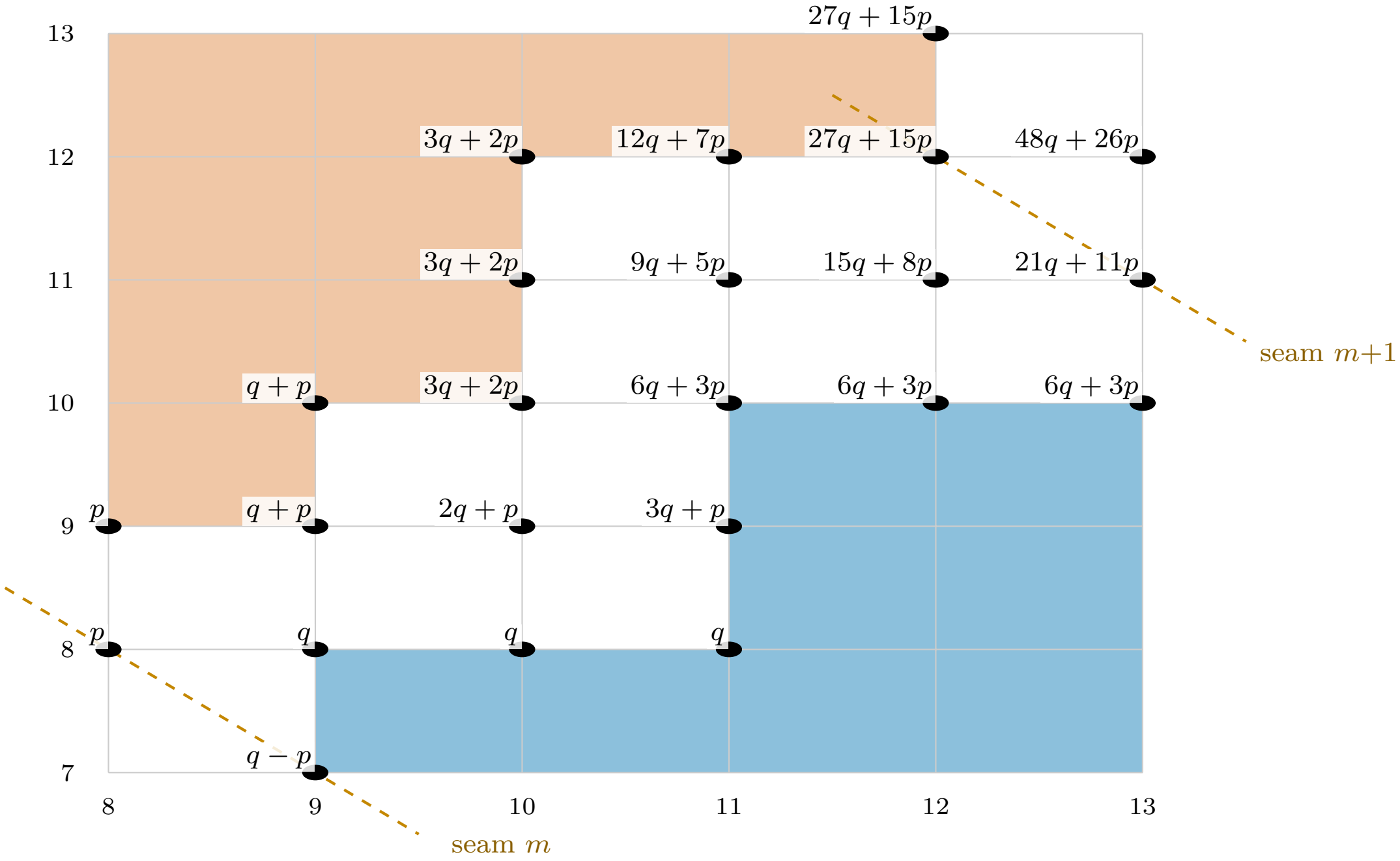
\begin{figure}[htb]
\centering
\begin{tikzpicture}[xscale=2.1,yscale=1.25]
\fill[redcell] (8,9) rectangle (9,10);
\fill[redcell] (8,10) rectangle (9,11);
\fill[redcell] (8,11) rectangle (9,12);
\fill[redcell] (8,12) rectangle (9,13);
\fill[bluecell] (9,7) rectangle (10,8);
\fill[redcell] (9,10) rectangle (10,11);
\fill[redcell] (9,11) rectangle (10,12);
\fill[redcell] (9,12) rectangle (10,13);
\fill[bluecell] (10,7) rectangle (11,8);
\fill[redcell] (10,12) rectangle (11,13);
\fill[bluecell] (11,7) rectangle (12,8);
\fill[bluecell] (11,8) rectangle (12,9);
\fill[bluecell] (11,9) rectangle (12,10);
\fill[redcell] (11,12) rectangle (12,13);
\fill[bluecell] (12,7) rectangle (13,8);
\fill[bluecell] (12,8) rectangle (13,9);
\fill[bluecell] (12,9) rectangle (13,10);
\draw[gray!40] (8,7) grid (13,13);
\draw[seamcol,thick,dashed] (7.5,8.5)--(9.5,6.5); \draw[seamcol,thick,dashed] (11.5,12.5)--(13.5,10.5);
\fill (8,8) circle (1.8pt); \node[font=\scriptsize,above left,inner sep=1pt,fill=white,fill opacity=0.85,text opacity=1] at (8,8) {$p$};
\fill (9,7) circle (1.8pt); \node[font=\scriptsize,above left,inner sep=1pt,fill=white,fill opacity=0.85,text opacity=1] at (9,7) {$q-p$};
\fill (8,9) circle (1.8pt); \node[font=\scriptsize,above left,inner sep=1pt,fill=white,fill opacity=0.85,text opacity=1] at (8,9) {$p$};
\fill (9,8) circle (1.8pt); \node[font=\scriptsize,above left,inner sep=1pt,fill=white,fill opacity=0.85,text opacity=1] at (9,8) {$q$};
\fill (9,9) circle (1.8pt); \node[font=\scriptsize,above left,inner sep=1pt,fill=white,fill opacity=0.85,text opacity=1] at (9,9) {$q+p$};
\fill (10,8) circle (1.8pt); \node[font=\scriptsize,above left,inner sep=1pt,fill=white,fill opacity=0.85,text opacity=1] at (10,8) {$q$};
\fill (9,10) circle (1.8pt); \node[font=\scriptsize,above left,inner sep=1pt,fill=white,fill opacity=0.85,text opacity=1] at (9,10) {$q+p$};
\fill (10,9) circle (1.8pt); \node[font=\scriptsize,above left,inner sep=1pt,fill=white,fill opacity=0.85,text opacity=1] at (10,9) {$2q+p$};
\fill (11,8) circle (1.8pt); \node[font=\scriptsize,above left,inner sep=1pt,fill=white,fill opacity=0.85,text opacity=1] at (11,8) {$q$};
\fill (10,10) circle (1.8pt); \node[font=\scriptsize,above left,inner sep=1pt,fill=white,fill opacity=0.85,text opacity=1] at (10,10) {$3q+2p$};
\fill (11,9) circle (1.8pt); \node[font=\scriptsize,above left,inner sep=1pt,fill=white,fill opacity=0.85,text opacity=1] at (11,9) {$3q+p$};
\fill (10,11) circle (1.8pt); \node[font=\scriptsize,above left,inner sep=1pt,fill=white,fill opacity=0.85,text opacity=1] at (10,11) {$3q+2p$};
\fill (11,10) circle (1.8pt); \node[font=\scriptsize,above left,inner sep=1pt,fill=white,fill opacity=0.85,text opacity=1] at (11,10) {$6q+3p$};
\fill (10,12) circle (1.8pt); \node[font=\scriptsize,above left,inner sep=1pt,fill=white,fill opacity=0.85,text opacity=1] at (10,12) {$3q+2p$};
\fill (11,11) circle (1.8pt); \node[font=\scriptsize,above left,inner sep=1pt,fill=white,fill opacity=0.85,text opacity=1] at (11,11) {$9q+5p$};
\fill (12,10) circle (1.8pt); \node[font=\scriptsize,above left,inner sep=1pt,fill=white,fill opacity=0.85,text opacity=1] at (12,10) {$6q+3p$};
\fill (11,12) circle (1.8pt); \node[font=\scriptsize,above left,inner sep=1pt,fill=white,fill opacity=0.85,text opacity=1] at (11,12) {$12q+7p$};
\fill (12,11) circle (1.8pt); \node[font=\scriptsize,above left,inner sep=1pt,fill=white,fill opacity=0.85,text opacity=1] at (12,11) {$15q+8p$};
\fill (13,10) circle (1.8pt); \node[font=\scriptsize,above left,inner sep=1pt,fill=white,fill opacity=0.85,text opacity=1] at (13,10) {$6q+3p$};
\fill (12,12) circle (1.8pt); \node[font=\scriptsize,above left,inner sep=1pt,fill=white,fill opacity=0.85,text opacity=1] at (12,12) {$27q+15p$};
\fill (13,11) circle (1.8pt); \node[font=\scriptsize,above left,inner sep=1pt,fill=white,fill opacity=0.85,text opacity=1] at (13,11) {$21q+11p$};
\fill (12,13) circle (1.8pt); \node[font=\scriptsize,above left,inner sep=1pt,fill=white,fill opacity=0.85,text opacity=1] at (12,13) {$27q+15p$};
\fill (13,12) circle (1.8pt); \node[font=\scriptsize,above left,inner sep=1pt,fill=white,fill opacity=0.85,text opacity=1] at (13,12) {$48q+26p$};
\node[below,font=\tiny] at (8,6.9) {8};
\node[below,font=\tiny] at (9,6.9) {9};
\node[below,font=\tiny] at (10,6.9) {10};
\node[below,font=\tiny] at (11,6.9) {11};
\node[below,font=\tiny] at (12,6.9) {12};
\node[below,font=\tiny] at (13,6.9) {13};
\node[left,font=\tiny] at (7.9,7) {7};
\node[left,font=\tiny] at (7.9,8) {8};
\node[left,font=\tiny] at (7.9,9) {9};
\node[left,font=\tiny] at (7.9,10) {10};
\node[left,font=\tiny] at (7.9,11) {11};
\node[left,font=\tiny] at (7.9,12) {12};
\node[left,font=\tiny] at (7.9,13) {13};
\node[seamtext,font=\scriptsize] at (9.9,6.4) {seam $m$};
\node[seamtext,font=\scriptsize] at (13.9,10.4) {seam $m{+}1$};
\end{tikzpicture}
\caption{One block of $\Reg(U_a)$ between seam $m$ (level $8+8m$, points $P_m$ and $Q_m$) and seam $m+1$, drawn for $m=1$. Each point carries its $t$-value in terms of $p=A_m$ and $q=B_m$; every label is the sum of the labels to its left and below, by~\eqref{eq:pascal}. The top-right labels $15p+27q$ and $26p+48q$ are $A_{m+1}$ and $B_{m+1}$. Red and blue cells are comparable pairs, as in Figure~\ref{fig:U0}.}
\label{fig:block}
\end{figure}

Fix $1\le m\le a$ and write $p=A_m$, $q=B_m$, so that $t(Q_m)=q-p$. Applying the recurrence~\eqref{eq:pascal} across the eight anti-diagonals from level $8+8m$ to $16+8m$ (we display $m=1$; for general $m$ shift every point by $(4m-4,4m-4)$) gives the values in Figure~\ref{fig:block}.

\begin{proposition}\label{prop:block}
For $1\le m\le a$,
\[
\begin{pmatrix}A_{m+1}\\ B_{m+1}\end{pmatrix}=\mathbf{M}\begin{pmatrix}A_m\\ B_m\end{pmatrix},\qquad
\mathbf{M}=\begin{pmatrix}15&27\\26&48\end{pmatrix},
\]
with $(A_1,B_1)=(2640,4644)$. The matrix $\mathbf M$ has eigenvalues $\frac{63\pm3\sqrt{433}}{2}$ and determinant $18$.

\end{proposition}
\begin{proof}
    It follows from Figure~\ref{fig:block}.
\end{proof}

The seam values do not depend on $a$, because the left cap and the blocks are the same in every $U_a$. We therefore regard $(A_m,B_m)_{m\ge1}$ as one sequence, defined for every $m\ge1$ by the recurrence of Proposition~\ref{prop:block}.

The two ideals of size one are $\{x_1\}$ and $\{y_1\}$, i.e.\ the points $(1,0)$ and $(0,1)$. The pair $(x_1,y_1)$ is incomparable, and
\[
e(U_a;y_1\prec x_1)=r_{0,1}.
\]
So $e=r_{0,0}$ and $e(U_a;y_1\prec x_1)$ differ only in the \emph{starting point} of the paths. Running the recurrence~\eqref{eq:pascal} from $(0,1)$ instead of $(0,0)$ gives numbers $A'_m,B'_m$ that obey the \emph{same} recurrence (the region above level $1$ is the same), with seed $(A'_1,B'_1)=(921,1620)$.
 
\subsection{Closed forms}\label{sec:closed}

\begin{figure}[htb]
\centering
\begin{tikzpicture}[scale=0.8]
\fill[redcell] (5,6) rectangle (6,7);
\fill[redcell] (5,7) rectangle (6,8);
\fill[redcell] (5,8) rectangle (6,9);
\fill[redcell] (5,9) rectangle (6,10);
\fill[redcell] (5,10) rectangle (6,11);
\fill[redcell] (5,11) rectangle (6,12);
\fill[redcell] (6,8) rectangle (7,9);
\fill[redcell] (6,9) rectangle (7,10);
\fill[redcell] (6,10) rectangle (7,11);
\fill[redcell] (6,11) rectangle (7,12);
\fill[bluecell] (7,5) rectangle (8,6);
\fill[redcelldark] (7,8) rectangle (8,9);
\fill[redcell] (7,9) rectangle (8,10);
\fill[redcell] (7,10) rectangle (8,11);
\fill[redcell] (7,11) rectangle (8,12);
\fill[bluecell] (8,5) rectangle (9,6);
\fill[redcell] (8,9) rectangle (9,10);
\fill[redcell] (8,10) rectangle (9,11);
\fill[redcell] (8,11) rectangle (9,12);
\fill[bluecell] (9,5) rectangle (10,6);
\fill[bluecell] (9,6) rectangle (10,7);
\fill[bluecelldark] (9,7) rectangle (10,8);
\fill[redcell] (9,11) rectangle (10,12);
\fill[bluecell] (10,5) rectangle (11,6);
\fill[bluecell] (10,6) rectangle (11,7);
\fill[bluecell] (10,7) rectangle (11,8);
\fill[redcell] (10,11) rectangle (11,12);
\fill[bluecell] (11,5) rectangle (12,6);
\fill[bluecell] (11,6) rectangle (12,7);
\fill[bluecell] (11,7) rectangle (12,8);
\fill[bluecell] (11,8) rectangle (12,9);
\fill[bluecell] (11,9) rectangle (12,10);
\draw[gray!50] (5,5) grid (12,12);
\draw[greencol,thick] (4.7,12.3)--(12.3,4.7);
\node[greentext,font=\scriptsize,anchor=west] at (12.3,4.7) {centre $i+j=17$};
\fill (5,5) circle (2pt);
\fill (5,6) circle (2pt);
\fill (6,5) circle (2pt);
\fill (6,6) circle (2pt);
\fill (6,7) circle (2pt);
\fill (6,8) circle (2pt);
\fill (7,5) circle (2pt);
\fill (7,6) circle (2pt);
\fill (7,7) circle (2pt);
\fill (7,8) circle (2pt);
\fill (8,6) circle (2pt);
\fill (8,7) circle (2pt);
\fill (8,8) circle (2pt);
\fill (8,9) circle (2pt);
\fill (9,6) circle (2pt);
\fill (9,7) circle (2pt);
\fill (9,8) circle (2pt);
\fill (9,9) circle (2pt);
\fill (9,10) circle (2pt);
\fill (9,11) circle (2pt);
\fill (10,8) circle (2pt);
\fill (10,9) circle (2pt);
\fill (10,10) circle (2pt);
\fill (10,11) circle (2pt);
\fill (11,8) circle (2pt);
\fill (11,9) circle (2pt);
\fill (11,10) circle (2pt);
\fill (11,11) circle (2pt);
\fill (11,12) circle (2pt);
\fill (12,10) circle (2pt);
\fill (12,11) circle (2pt);
\fill (12,12) circle (2pt);
\fill[greencol] (8,9) circle (3.2pt); \node[greentext,font=\scriptsize,above left,fill=white,inner sep=1pt] at (7.9,9.1) {$P\,[2640,2640]$};
\fill[greencol] (9,8) circle (3.2pt); \node[greentext,font=\scriptsize,above right,fill=white,inner sep=1pt] at (9.1,8.1) {$Q\,[4644,4644]$};
\node[font=\scriptsize,below left,fill=white,inner sep=1pt] at (7.95,7.95) {$P_1\,[2640,7284]$};
\node[font=\scriptsize,below left,fill=white,inner sep=1pt] at (8.95,6.95) {$Q_1\,[2004,4644]$};
\draw[brokencol,thick] (7,10) circle (3.2pt);
\draw[pathcol,thick] (10,7) circle (3.2pt);
\node[font=\tiny] at (7.5,8.5) {$x_8<y_9$};
\node[font=\tiny] at (9.5,7.5) {$y_8<x_{10}$};
\node[font=\tiny,below] at (5,4.95) {5};
\node[font=\tiny,below] at (6,4.95) {6};
\node[font=\tiny,below] at (7,4.95) {7};
\node[font=\tiny,below] at (8,4.95) {8};
\node[font=\tiny,below] at (9,4.95) {9};
\node[font=\tiny,below] at (10,4.95) {10};
\node[font=\tiny,below] at (11,4.95) {11};
\node[font=\tiny,below] at (12,4.95) {12};
\node[font=\tiny,left] at (4.95,5) {5};
\node[font=\tiny,left] at (4.95,6) {6};
\node[font=\tiny,left] at (4.95,7) {7};
\node[font=\tiny,left] at (4.95,8) {8};
\node[font=\tiny,left] at (4.95,9) {9};
\node[font=\tiny,left] at (4.95,10) {10};
\node[font=\tiny,left] at (4.95,11) {11};
\node[font=\tiny,left] at (4.95,12) {12};
\end{tikzpicture}
\caption{A window of the grid of $U_0$ (Figure~\ref{fig:U0}) around the centre $i+j=s=17$. On the green anti-diagonal only $P=(8,9)$ and $Q=(9,8)$ are in the region; $(7,10)$ and $(10,7)$ are removed by the dark cells, which are the rungs $14<17$ and $15<18$. The region is symmetric under the reflection in the green line, which fixes $P$ and $Q$, so $r=t$ there: $[t,r]=[2640,2640]$ and $[4644,4644]$. Every linear extension crosses the green line at $P$ or at $Q$, hence $e(U_0)=2640^2+4644^2=28536336$. One step earlier, at seam $1$, the points $P_1=(8,8)$ and $Q_1=(9,7)$ have $r(P_1)=4644+2640$ and $r(Q_1)=4644$, as in Lemma~\ref{lem:y}.}
\label{fig:centre grid}
\end{figure}
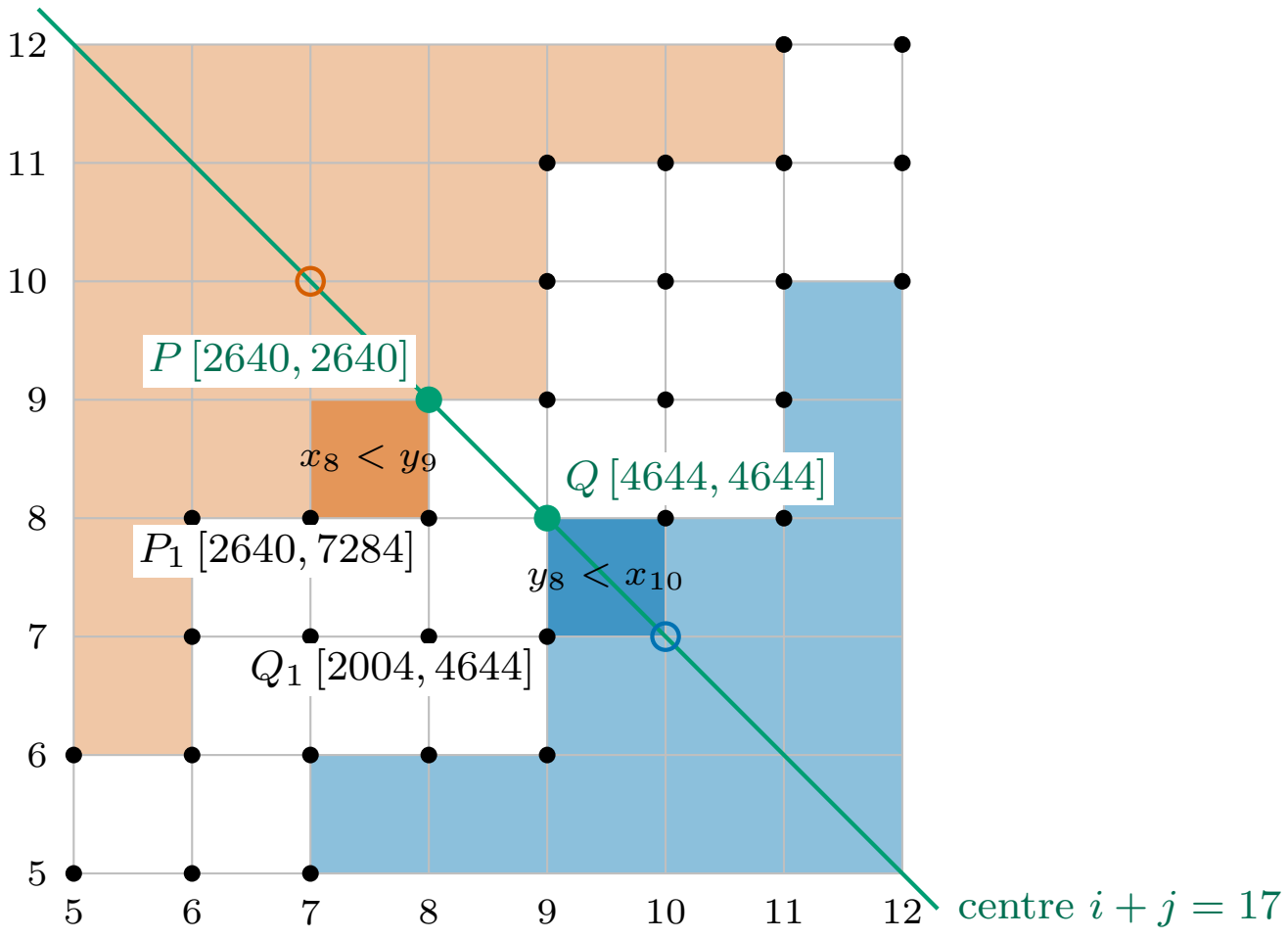

\begin{proposition}\label{prop:closed}
For every $a\ge0$,
\[
e(U_a)=A_{a+1}^2+B_{a+1}^2,\qquad e(U_a;y_1\prec x_1)=A'_{a+1}A_{a+1}+B'_{a+1}B_{a+1}.
\]
\end{proposition}
\begin{proof}
Put $c=8a+16$, so $|U_a|=2c+2$ and $s=c+1$. Stop a linear extension after its first $s$ elements. What has been placed is an ideal with $s$ elements, and the point $(i,j)$ of this ideal lies on the anti-diagonal $i+j=s$. As in the proof of Lemma~\ref{lem:seam}, the staircase formula gives $\alpha_{4a+10}=4a+9$ and $\beta_{4a+10}=4a+8$, so $(4a+7,4a+10)$, $(4a+10,4a+7)$ and every point of this anti-diagonal further out are not in the region. The remaining points $P=(4a+8,4a+9)$ and $Q=(4a+9,4a+8)$ pass the test, because $\alpha_{4a+9}=4a+8$ and $\alpha_{4a+8}=\beta_{4a+8}=\beta_{4a+9}=4a+6$ (last row of Figure~\ref{fig:ideals}).

Every linear extension passes through exactly one of $P$ and $Q$, so by the identity~\eqref{eq:cut}
\[
e(U_a)=t_P\,r_P+t_Q\,r_Q.
\]

Since $U_a$ is self-dual, \eqref{eq:dual} gives $r_{i,j}=t_{s-j,\,s-i}$. The reflection $(i,j)\mapsto(s-j,s-i)$ in the centre anti-diagonal fixes $P$ and $Q$, so $r_P=t_P$ and $r_Q=t_Q$ (Figure~\ref{fig:centre grid}).

Finally, the left neighbour of $P$ is outside the region, so~\eqref{eq:pascal} gives $t_P=t(P_{a+1})=A_{a+1}$ and $t_Q=A_{a+1}+C_{a+1}=B_{a+1}$. Hence $e=A_{a+1}^2+B_{a+1}^2$. For $e(U_a;y_1\prec x_1)$ the same cut gives $e(U_a;y_1\prec x_1)=t'_Pr_P+t'_Qr_Q$, where $t'$ counts the paths from $(0,1)$.
\end{proof}

For $a=0$ from Figure~\ref{fig:U0}: $e(U_0)=2640^2+4644^2=6969600+21566736=28536336$. For $a=1$: $164988^2+291552^2=112223608848=e(U_1)$ and $57555\cdot164988+101706\cdot291552=39148472052=e(U_1;y_1\prec x_1)$.

\begin{proposition}\label{prop:onevar}
With $f=A_{a+1}/B_{a+1}$,
\[
\frac{e(U_a;y_1\prec x_1)}{e(U_a)}=\frac{34277f^2-477f+33980}{97028\,(f^2+1)} .
\]
\end{proposition}
\begin{proof}
Let $\lambda=\frac{8603}{24257}$ and $\mu=-\frac{9}{97028}$. Then
\[
(A'_1,B'_1)=\lambda\,(A_1,B_1)+\mu\,(A_2,B_2):\qquad
921=\lambda\cdot2640+\mu\cdot164988,\quad 1620=\lambda\cdot4644+\mu\cdot291552 .
\]
Both sequences move from one seam to the next by multiplication by $\mathbf M$, so applying $\mathbf M^{m-1}$ to this identity gives
\[
(A'_m,B'_m)=\lambda\,(A_m,B_m)+\mu\,(A_{m+1},B_{m+1})\qquad(m\ge1).
\]
Write $(A,B)=(A_{a+1},B_{a+1})$. Since $A_{a+2}=15A+27B$ and $B_{a+2}=26A+48B$ (the next term of the sequence, a seam value of $U_{a+1}$ rather than of $U_a$), Proposition~\ref{prop:closed} gives
\begin{align*}
e(U_a;y_1\prec x_1)&=A'A+B'B=\lambda(A^2+B^2)+\mu\bigl(15A^2+53AB+48B^2\bigr)\\
&=\tfrac{1}{97028}\bigl(34277A^2-477AB+33980B^2\bigr),
\end{align*}
because $97028\lambda=34412$. Divide by $e=A^2+B^2$, and then numerator and denominator by $B^2$.
\end{proof}

\subsection{The limit}\label{sec:limit}

\begin{lemma}[the $f$-orbit]\label{lem:forbit}
Let $f_m=A_m/B_m$. Then $f_{m+1}=\varphi(f_m)$ with $\varphi(f)=\frac{15f+27}{26f+48}$, and
\[
f_1=\tfrac{220}{387}>f_2>f_3>\dots\ \rightarrow\ f^*=\frac{-33+3\sqrt{433}}{52}=0.5658837719\ldots
\]
\end{lemma}
\begin{proof}
$\varphi$ is a M\"obius map with determinant $18>0$, so it is increasing on $f>0$. Its fixed points are the roots of $26f^2+33f-27=0$; the positive one $f^*$ is attracting. Since $\varphi(f_1)-f_1=-\frac{24257}{9402552}<0$ and $f_1>f^*$, induction gives $f^*<f_{m+1}<f_m$, and the orbit converges to the only fixed point in $(f^*,f_1]$, namely $f^*$.
\end{proof}

\begin{theorem}\label{prop:limit}
$\delta_1(a):=e(U_a;y_1\prec x_1)/e(U_a)$ is strictly decreasing in $a$ and tends to $\rho=\frac{68257-27\sqrt{433}}{194056}$.
\end{theorem}
\begin{proof}
By Proposition~\ref{prop:onevar},
\[
\delta_1(a)=\frac{g(f_{a+1})}{97028},\qquad\text{where}\quad g(f)=\frac{34277f^2-477f+33980}{f^2+1}.
\]
So we only need to know how $g$ behaves along the sequence $f_1>f_2>\dots\to f^*$ of Lemma~\ref{lem:forbit}.

The derivative is $g'(f)=\frac{477f^2+594f-477}{(f^2+1)^2}$. The numerator is positive for $f>\frac{-66+\sqrt{15592}}{106}=0.5553\ldots$, and every $f_m$ is at least $f^*=0.5658\ldots$. Hence $g$ is strictly increasing on $[f^*,f_1]$.

 As $a$ grows, $f_{a+1}$ decreases strictly, so $g(f_{a+1})$ and hence $\delta_1(a)$ decrease strictly, and they converge to $g(f^*)/97028$.

 Since $f^*$ is a root of $26f^2+33f-27$, we have $26f^{*2}=27-33f^*$. Using this to remove $f^{*2}$ gives
\[
g(f^*)=\frac{1808959-1143543f^*}{53-33f^*},
\]
and substituting $f^*=\frac{-33+3\sqrt{433}}{52}$ and rationalizing gives $g(f^*)=\frac{68257-27\sqrt{433}}{2}$. Dividing by $97028$ gives $\rho$.
\end{proof}

\begin{theorem}\label{thm:main}
For every $a\ge0$, $\delta(U_a)=\delta_1(a)$. Hence the balance constants of the family decrease strictly to $\rho$.
\end{theorem}
\begin{proof}
Since $\delta_1(a)<\frac12$, $\delta_1(a)=\delta(U_a;x_1,y_1)$. In Appendix~\ref{sec:dominance} we prove that every other incomparable pair $\{x,y\}$ has $\delta(U_a;x,y)<c<\rho<\delta_1(a)$ (Proposition~\ref{prop:dom}). Hence $\delta(U_a)=\delta_1(a)$, and the rest follows from Theorem~\ref{prop:limit}.
\end{proof}

 \section{How we discovered the posets}\label{serendipity}
This project started by asking an AI agent for code to reproduce the tables of~\cite{table}. The AI was not familiar with the results, and we deliberately did not provide the cited paper. The AI wrote a program, \texttt{ladder\_search.c} (Algorithm~\ref{alg:search}), that searched over ladders whose broken rungs are $1$, $3$ or $4$ apart. Instead of computing the transitive closure, the program used a shortcut: it assumed that $i<i+5$ for every $i$. In a ladder this fails exactly when the rungs $i<i+3$ and $i+2<i+5$ are both broken. As a consequence, when the rungs $8<11$ and $10<13$ are both broken, the program kept $8<13$. The program therefore evaluated the poset $Q$ of Section~\ref{sec:n23} rather than the ladder $L_{23,1,5,8,9,10,11,14,18}$. We then verified with a second program, \texttt{ladder\_scan.c} (Algorithm~\ref{alg:scan}), which takes the full transitive closure, that $Q$ is below every ladder with broken rungs on $23$ elements.

After discovering the poset with $23$ points, we ran further experiments with more points until we found the member $U_2$, with $n=66$. Looking for patterns, we then realized that the posets with $34$ and $50$ points in~\cite[Table 2]{table} and $U_2$ all belong to the same family.

The C programs are available at \url{https://github.com/Rubiel1/Serendipitous_posets}, see Appendix~\ref{app:code} for their pseudocode.

\section{Tool and computational resource disclosure}

The agent Claude assisted with writing code, data processing, plotting, and manuscript revision. The authors directed this assistance, reviewed the text and code, and take full responsibility for this work.

In July 2026, the agent computed the limit of the balance constants of the family $U_a$, but its arguments were statistical, and had gaps. We chose instead to delay the publication in order to understand the arguments, and to fill the gaps using Sah's techniques.

This work was supported in part through computational resources and services provided by the Institute for Cyber-Enabled Research at Michigan State University.

\appendix
\section{The balance constant is attained at the extremes}
\label{sec:dominance}

So far we have computed $\delta(U_a;x,y)$ for \emph{one} pair, $(x_1,y_1)$. To conclude $\delta(U_a)=e(U_a;y_1\prec x_1)/e(U_a)$ we must show that no other incomparable pair is better balanced in $U_a$ (following~\cite[Appendix A]{wi2}).

We separate $(x_1,y_1)$ from all the other pairs by the constant
\[
c:=\frac{1743}{5000}=0.3486 .
\]

Comparing every other cell with $c$ instead of $e(U_a;y_1\prec x_1)/e(U_a)$ removes all dependence on $a$. So it suffices to prove:

\begin{proposition}\label{prop:dom}
For every $a\ge0$, every incomparable cell $C_{i,j}$ of $U_a$ other than $C_{1,1}$ and its dual $C_{s,s}$ has $\delta(U_a;x_i,y_j)<c=0.3486$.
\end{proposition}

By duality (Section~\ref{sec:grid}) we only consider cells with $i+j\le s+1$. The proof has four steps.
\begin{enumerate}
\item List the cells that must be examined (Section~\ref{sec:A-cells}).
\item Count the linear extensions on each side of a cell in terms of the data at one seam. We do this for one cell of each kind (Section~\ref{sec:A-count}).
\item Show that the seam data, suitably normalised, lie in a fixed box that does not depend on $a$ (Section~\ref{sec:A-box}).
\item Each fraction is monotone in each variable, so it suffices to check the four corners of the box (Section~\ref{sec:A-corner}). The remaining cells are handled in the same way (Section~\ref{sec:A-rest}).
\end{enumerate}

\subsection{Which cells must be examined?}\label{sec:A-cells}
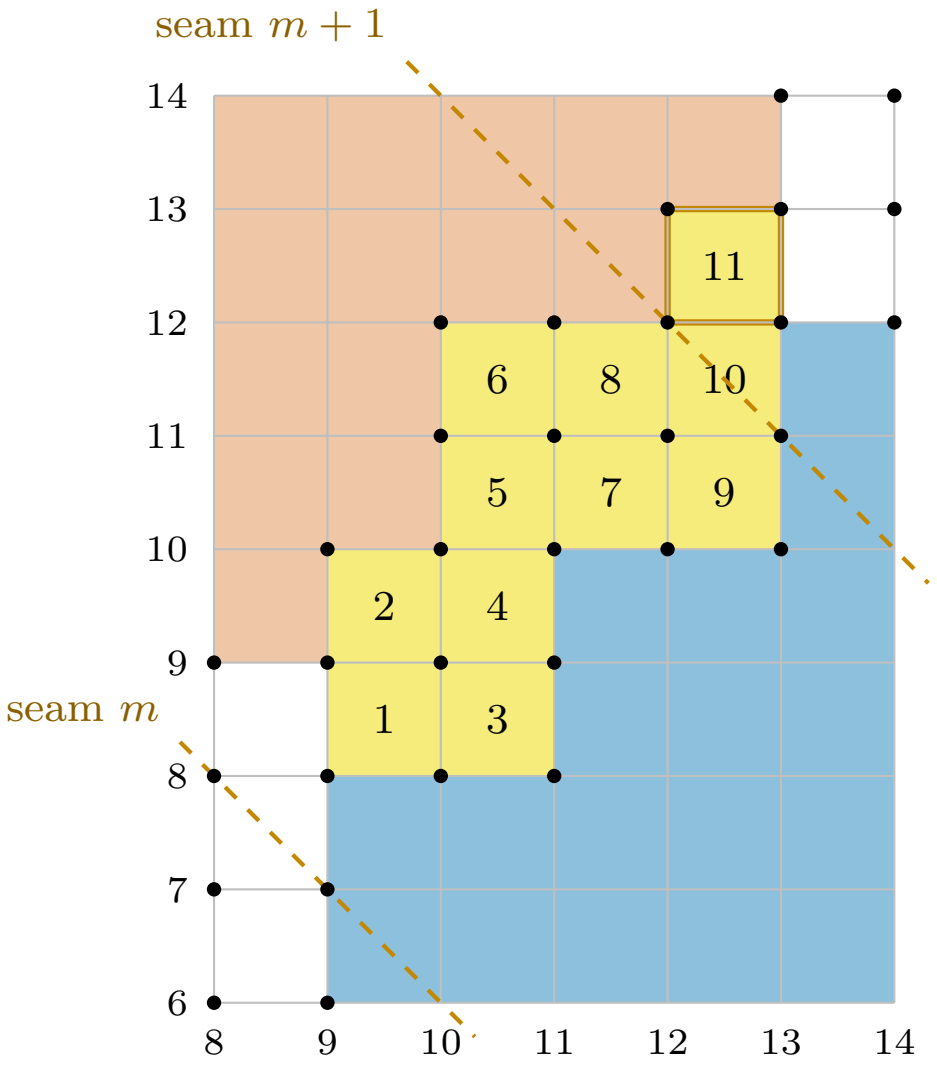
\begin{figure}[htb]
\centering
\begin{tikzpicture}[scale=0.75]
\fill[redcell] (8,9) rectangle (9,10);
\fill[redcell] (8,10) rectangle (9,11);
\fill[redcell] (8,11) rectangle (9,12);
\fill[redcell] (8,12) rectangle (9,13);
\fill[redcell] (8,13) rectangle (9,14);
\fill[bluecell] (9,6) rectangle (10,7);
\fill[bluecell] (9,7) rectangle (10,8);
\fill[redcell] (9,10) rectangle (10,11);
\fill[redcell] (9,11) rectangle (10,12);
\fill[redcell] (9,12) rectangle (10,13);
\fill[redcell] (9,13) rectangle (10,14);
\fill[bluecell] (10,6) rectangle (11,7);
\fill[bluecell] (10,7) rectangle (11,8);
\fill[redcell] (10,12) rectangle (11,13);
\fill[redcell] (10,13) rectangle (11,14);
\fill[bluecell] (11,6) rectangle (12,7);
\fill[bluecell] (11,7) rectangle (12,8);
\fill[bluecell] (11,8) rectangle (12,9);
\fill[bluecell] (11,9) rectangle (12,10);
\fill[redcell] (11,12) rectangle (12,13);
\fill[redcell] (11,13) rectangle (12,14);
\fill[bluecell] (12,6) rectangle (13,7);
\fill[bluecell] (12,7) rectangle (13,8);
\fill[bluecell] (12,8) rectangle (13,9);
\fill[bluecell] (12,9) rectangle (13,10);
\fill[redcell] (12,13) rectangle (13,14);
\fill[bluecell] (13,6) rectangle (14,7);
\fill[bluecell] (13,7) rectangle (14,8);
\fill[bluecell] (13,8) rectangle (14,9);
\fill[bluecell] (13,9) rectangle (14,10);
\fill[bluecell] (13,10) rectangle (14,11);
\fill[bluecell] (13,11) rectangle (14,12);
\fill[yellowcell] (9,8) rectangle (10,9); \node[font=\scriptsize] at (9.5,8.5) {1};
\fill[yellowcell] (9,9) rectangle (10,10); \node[font=\scriptsize] at (9.5,9.5) {2};
\fill[yellowcell] (10,8) rectangle (11,9); \node[font=\scriptsize] at (10.5,8.5) {3};
\fill[yellowcell] (10,9) rectangle (11,10); \node[font=\scriptsize] at (10.5,9.5) {4};
\fill[yellowcell] (10,10) rectangle (11,11); \node[font=\scriptsize] at (10.5,10.5) {5};
\fill[yellowcell] (10,11) rectangle (11,12); \node[font=\scriptsize] at (10.5,11.5) {6};
\fill[yellowcell] (11,10) rectangle (12,11); \node[font=\scriptsize] at (11.5,10.5) {7};
\fill[yellowcell] (11,11) rectangle (12,12); \node[font=\scriptsize] at (11.5,11.5) {8};
\fill[yellowcell] (12,10) rectangle (13,11); \node[font=\scriptsize] at (12.5,10.5) {9};
\fill[yellowcell] (12,11) rectangle (13,12); \node[font=\scriptsize] at (12.5,11.5) {10};
\fill[yellowcell] (12,12) rectangle (13,13); \draw[seamcol,line width=1.2pt] (12,12) rectangle (13,13); \node[font=\scriptsize] at (12.5,12.5) {11};
\draw[gray!50] (8,6) grid (14,14);
\draw[seamcol,dashed,thick] (7.7,8.3)--(10.3,5.7);
\node[seamtext,font=\scriptsize,anchor=south east] at (7.7,8.3) {seam $m$};
\draw[seamcol,dashed,thick] (9.7,14.3)--(14.3,9.7);
\node[seamtext,font=\scriptsize,anchor=south east] at (9.7,14.3) {seam $m+1$};
\fill (8,6) circle (1.8pt);
\fill (8,7) circle (1.8pt);
\fill (8,8) circle (1.8pt);
\fill (8,9) circle (1.8pt);
\fill (9,6) circle (1.8pt);
\fill (9,7) circle (1.8pt);
\fill (9,8) circle (1.8pt);
\fill (9,9) circle (1.8pt);
\fill (9,10) circle (1.8pt);
\fill (10,8) circle (1.8pt);
\fill (10,9) circle (1.8pt);
\fill (10,10) circle (1.8pt);
\fill (10,11) circle (1.8pt);
\fill (10,12) circle (1.8pt);
\fill (11,8) circle (1.8pt);
\fill (11,9) circle (1.8pt);
\fill (11,10) circle (1.8pt);
\fill (11,11) circle (1.8pt);
\fill (11,12) circle (1.8pt);
\fill (12,10) circle (1.8pt);
\fill (12,11) circle (1.8pt);
\fill (12,12) circle (1.8pt);
\fill (12,13) circle (1.8pt);
\fill (13,10) circle (1.8pt);
\fill (13,11) circle (1.8pt);
\fill (13,12) circle (1.8pt);
\fill (13,13) circle (1.8pt);
\fill (13,14) circle (1.8pt);
\fill (14,12) circle (1.8pt);
\fill (14,13) circle (1.8pt);
\fill (14,14) circle (1.8pt);
\node[font=\tiny,below] at (8,5.95) {8};
\node[font=\tiny,below] at (9,5.95) {9};
\node[font=\tiny,below] at (10,5.95) {10};
\node[font=\tiny,below] at (11,5.95) {11};
\node[font=\tiny,below] at (12,5.95) {12};
\node[font=\tiny,below] at (13,5.95) {13};
\node[font=\tiny,below] at (14,5.95) {14};
\node[font=\tiny,left] at (7.95,6) {6};
\node[font=\tiny,left] at (7.95,7) {7};
\node[font=\tiny,left] at (7.95,8) {8};
\node[font=\tiny,left] at (7.95,9) {9};
\node[font=\tiny,left] at (7.95,10) {10};
\node[font=\tiny,left] at (7.95,11) {11};
\node[font=\tiny,left] at (7.95,12) {12};
\node[font=\tiny,left] at (7.95,13) {13};
\node[font=\tiny,left] at (7.95,14) {14};
\end{tikzpicture}
\caption{One block of $\Reg(U_a)$, drawn for $m=1$ (in $U_2$); for general $m$ shift by $(4m-4,4m-4)$. Red and blue cells are comparable pairs, as in Figure~\ref{fig:U0}. The $11$ numbered cells are the incomparable cells in the columns $4m+6\le i\le 4m+9$ of the block: the ten off-diagonal block cells of Table~\ref{tab:blockhand} (yellow) and the diagonal cell $C_{4m+9,4m+9}$ of Lemma~\ref{lem:diag} (yellow with an orange frame).}
\label{fig:inventory}
\end{figure}

\begin{lemma}\label{lem:inventory}
Let $a\ge1$. The incomparable cells $C_{i,j}\ne C_{1,1}$ with $i+j\le s+1$ are:
\begin{enumerate}
\item the $22$ \emph{left-cap cells} with $i\le9$: the incomparable cells of Figure~\ref{fig:U0} with $i\le9$, namely the $21$ cells of Table~\ref{tab:headhand} and $C_{9,9}$;
\item for each block $1\le m\le a$, the $11$ \emph{block cells}
\begin{gather*}
C_{4m+6,\,4m+5},\ C_{4m+6,\,4m+6},\qquad C_{4m+7,\,j}\ (4m+5\le j\le 4m+8),\\
C_{4m+8,\,4m+7},\ C_{4m+8,\,4m+8},\qquad C_{4m+9,\,4m+7},\ C_{4m+9,\,4m+8},\ C_{4m+9,\,4m+9}.
\end{gather*}
\end{enumerate}
\end{lemma}
\begin{proof} The left-cap columns $i\le9$ do not depend on $a$ and are read off Figure~\ref{fig:U0}.
Between seam $1$ and seam $a+1$ every block is a translate of the block in Figure~\ref{fig:inventory}. The incomparable cells of the block are the $11$ numbered cells of the figure.

\end{proof}

\subsection{Counting the two sides of a cell}\label{sec:A-count}
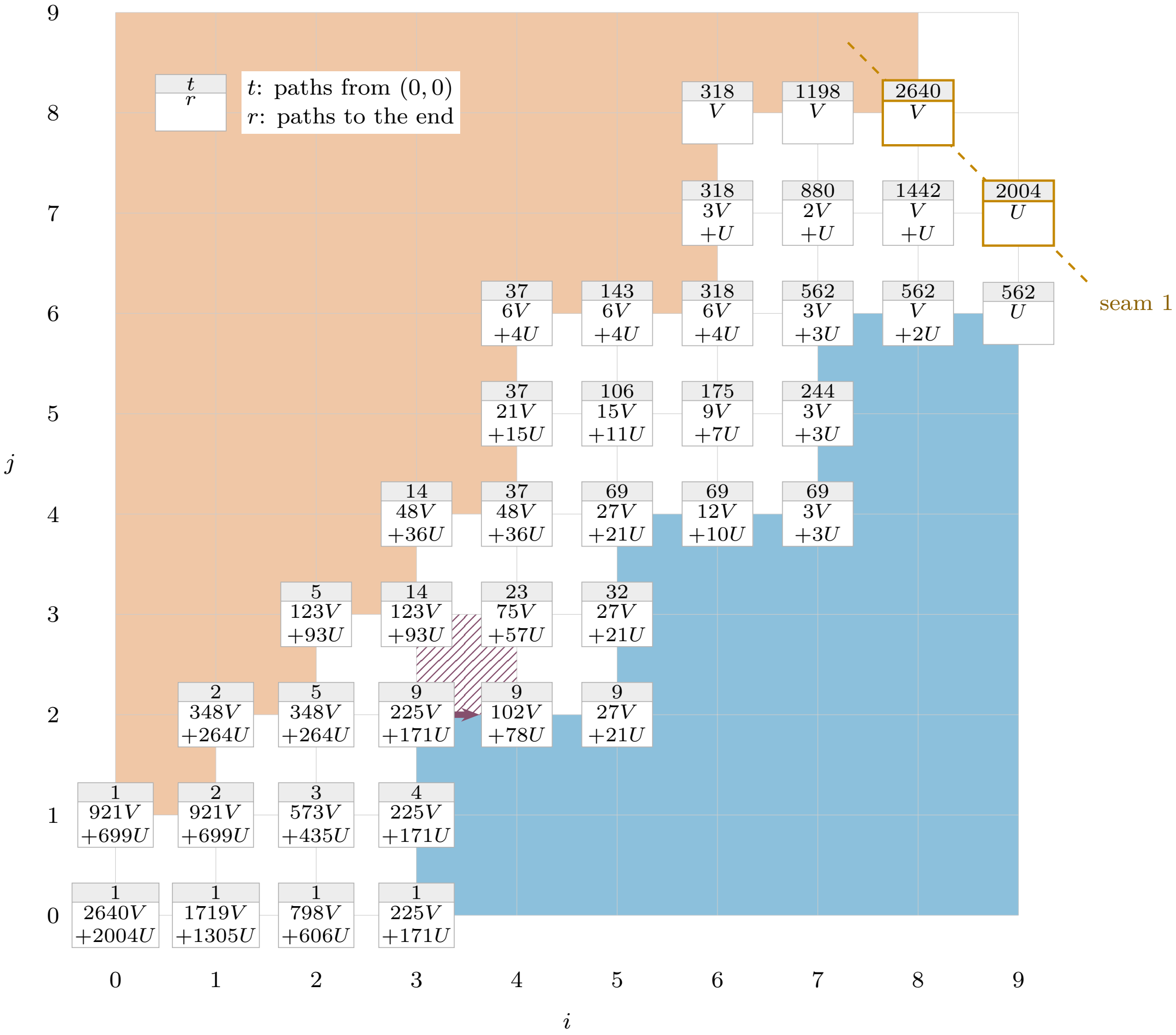
\begin{figure}[tbp]
\centering
\begin{tikzpicture}[x=1.22cm,y=1.22cm,chip/.style={rectangle split,rectangle split parts=2,draw=gray!60,line width=0.3pt,rectangle split part fill={gray!14,white},inner sep=0.9pt,minimum width=0.86cm,font=\tiny,align=center},seamchip/.style={chip,draw=seamcol,line width=0.8pt}]
\fill[redcell] (0,1) rectangle (1,2);
\fill[redcell] (0,2) rectangle (1,3);
\fill[redcell] (0,3) rectangle (1,4);
\fill[redcell] (0,4) rectangle (1,5);
\fill[redcell] (0,5) rectangle (1,6);
\fill[redcell] (0,6) rectangle (1,7);
\fill[redcell] (0,7) rectangle (1,8);
\fill[redcell] (0,8) rectangle (1,9);
\fill[redcell] (1,2) rectangle (2,3);
\fill[redcell] (1,3) rectangle (2,4);
\fill[redcell] (1,4) rectangle (2,5);
\fill[redcell] (1,5) rectangle (2,6);
\fill[redcell] (1,6) rectangle (2,7);
\fill[redcell] (1,7) rectangle (2,8);
\fill[redcell] (1,8) rectangle (2,9);
\fill[redcell] (2,3) rectangle (3,4);
\fill[redcell] (2,4) rectangle (3,5);
\fill[redcell] (2,5) rectangle (3,6);
\fill[redcell] (2,6) rectangle (3,7);
\fill[redcell] (2,7) rectangle (3,8);
\fill[redcell] (2,8) rectangle (3,9);
\fill[bluecell] (3,0) rectangle (4,1);
\fill[bluecell] (3,1) rectangle (4,2);
\fill[redcell] (3,4) rectangle (4,5);
\fill[redcell] (3,5) rectangle (4,6);
\fill[redcell] (3,6) rectangle (4,7);
\fill[redcell] (3,7) rectangle (4,8);
\fill[redcell] (3,8) rectangle (4,9);
\fill[bluecell] (4,0) rectangle (5,1);
\fill[bluecell] (4,1) rectangle (5,2);
\fill[redcell] (4,6) rectangle (5,7);
\fill[redcell] (4,7) rectangle (5,8);
\fill[redcell] (4,8) rectangle (5,9);
\fill[bluecell] (5,0) rectangle (6,1);
\fill[bluecell] (5,1) rectangle (6,2);
\fill[bluecell] (5,2) rectangle (6,3);
\fill[bluecell] (5,3) rectangle (6,4);
\fill[redcell] (5,6) rectangle (6,7);
\fill[redcell] (5,7) rectangle (6,8);
\fill[redcell] (5,8) rectangle (6,9);
\fill[bluecell] (6,0) rectangle (7,1);
\fill[bluecell] (6,1) rectangle (7,2);
\fill[bluecell] (6,2) rectangle (7,3);
\fill[bluecell] (6,3) rectangle (7,4);
\fill[redcell] (6,8) rectangle (7,9);
\fill[bluecell] (7,0) rectangle (8,1);
\fill[bluecell] (7,1) rectangle (8,2);
\fill[bluecell] (7,2) rectangle (8,3);
\fill[bluecell] (7,3) rectangle (8,4);
\fill[bluecell] (7,4) rectangle (8,5);
\fill[bluecell] (7,5) rectangle (8,6);
\fill[redcell] (7,8) rectangle (8,9);
\fill[bluecell] (8,0) rectangle (9,1);
\fill[bluecell] (8,1) rectangle (9,2);
\fill[bluecell] (8,2) rectangle (9,3);
\fill[bluecell] (8,3) rectangle (9,4);
\fill[bluecell] (8,4) rectangle (9,5);
\fill[bluecell] (8,5) rectangle (9,6);
\fill[pattern=north east lines,pattern color=purplecol] (3,2) rectangle (4,3);
\draw[gray!40,line width=0.2pt,step=1] (0,0) grid (9,9);
\draw[seamcol,dashed,thick] (7.3,8.7)--(9.7,6.3);
\node[seamtext,font=\scriptsize,anchor=north west] at (9.7,6.3) {seam 1};
\draw[purplecol,line width=2.2pt,-{Stealth[length=2.2mm]}] (3.372,2)--(3.628,2);
\node[chip] at (0,0) {$1$\nodepart{two}$2640V$\\${+}2004U$};
\node[chip] at (0,1) {$1$\nodepart{two}$921V$\\${+}699U$};
\node[chip] at (1,0) {$1$\nodepart{two}$1719V$\\${+}1305U$};
\node[chip] at (1,1) {$2$\nodepart{two}$921V$\\${+}699U$};
\node[chip] at (1,2) {$2$\nodepart{two}$348V$\\${+}264U$};
\node[chip] at (2,0) {$1$\nodepart{two}$798V$\\${+}606U$};
\node[chip] at (2,1) {$3$\nodepart{two}$573V$\\${+}435U$};
\node[chip] at (2,2) {$5$\nodepart{two}$348V$\\${+}264U$};
\node[chip] at (2,3) {$5$\nodepart{two}$123V$\\${+}93U$};
\node[chip] at (3,0) {$1$\nodepart{two}$225V$\\${+}171U$};
\node[chip] at (3,1) {$4$\nodepart{two}$225V$\\${+}171U$};
\node[chip] at (3,2) {$9$\nodepart{two}$225V$\\${+}171U$};
\node[chip] at (3,3) {$14$\nodepart{two}$123V$\\${+}93U$};
\node[chip] at (3,4) {$14$\nodepart{two}$48V$\\${+}36U$};
\node[chip] at (4,2) {$9$\nodepart{two}$102V$\\${+}78U$};
\node[chip] at (4,3) {$23$\nodepart{two}$75V$\\${+}57U$};
\node[chip] at (4,4) {$37$\nodepart{two}$48V$\\${+}36U$};
\node[chip] at (4,5) {$37$\nodepart{two}$21V$\\${+}15U$};
\node[chip] at (4,6) {$37$\nodepart{two}$6V$\\${+}4U$};
\node[chip] at (5,2) {$9$\nodepart{two}$27V$\\${+}21U$};
\node[chip] at (5,3) {$32$\nodepart{two}$27V$\\${+}21U$};
\node[chip] at (5,4) {$69$\nodepart{two}$27V$\\${+}21U$};
\node[chip] at (5,5) {$106$\nodepart{two}$15V$\\${+}11U$};
\node[chip] at (5,6) {$143$\nodepart{two}$6V$\\${+}4U$};
\node[chip] at (6,4) {$69$\nodepart{two}$12V$\\${+}10U$};
\node[chip] at (6,5) {$175$\nodepart{two}$9V$\\${+}7U$};
\node[chip] at (6,6) {$318$\nodepart{two}$6V$\\${+}4U$};
\node[chip] at (6,7) {$318$\nodepart{two}$3V$\\${+}U$};
\node[chip] at (6,8) {$318$\nodepart{two}$V$\\\mbox{}};
\node[chip] at (7,4) {$69$\nodepart{two}$3V$\\${+}3U$};
\node[chip] at (7,5) {$244$\nodepart{two}$3V$\\${+}3U$};
\node[chip] at (7,6) {$562$\nodepart{two}$3V$\\${+}3U$};
\node[chip] at (7,7) {$880$\nodepart{two}$2V$\\${+}U$};
\node[chip] at (7,8) {$1198$\nodepart{two}$V$\\\mbox{}};
\node[chip] at (8,6) {$562$\nodepart{two}$V$\\${+}2U$};
\node[chip] at (8,7) {$1442$\nodepart{two}$V$\\${+}U$};
\node[seamchip] at (8,8) {$2640$\nodepart{two}$V$\\\mbox{}};
\node[chip] at (9,6) {$562$\nodepart{two}$U$\\\mbox{}};
\node[seamchip] at (9,7) {$2004$\nodepart{two}$U$\\\mbox{}};
\node[font=\scriptsize,below] at (0,-0.45) {0};
\node[font=\scriptsize,below] at (1,-0.45) {1};
\node[font=\scriptsize,below] at (2,-0.45) {2};
\node[font=\scriptsize,below] at (3,-0.45) {3};
\node[font=\scriptsize,below] at (4,-0.45) {4};
\node[font=\scriptsize,below] at (5,-0.45) {5};
\node[font=\scriptsize,below] at (6,-0.45) {6};
\node[font=\scriptsize,below] at (7,-0.45) {7};
\node[font=\scriptsize,below] at (8,-0.45) {8};
\node[font=\scriptsize,below] at (9,-0.45) {9};
\node[font=\scriptsize,left] at (-0.45,0) {0};
\node[font=\scriptsize,left] at (-0.45,1) {1};
\node[font=\scriptsize,left] at (-0.45,2) {2};
\node[font=\scriptsize,left] at (-0.45,3) {3};
\node[font=\scriptsize,left] at (-0.45,4) {4};
\node[font=\scriptsize,left] at (-0.45,5) {5};
\node[font=\scriptsize,left] at (-0.45,6) {6};
\node[font=\scriptsize,left] at (-0.45,7) {7};
\node[font=\scriptsize,left] at (-0.45,8) {8};
\node[font=\scriptsize,left] at (-0.45,9) {9};
\node[font=\scriptsize] at (4.5,-1.05) {$i$};
\node[font=\scriptsize] at (-1.05,4.5) {$j$};
\node[chip] (key) at (0.75,8.1) {$t$\nodepart{two}$r$\\\mbox{}};
\node[font=\scriptsize,anchor=west,align=left,fill=white,inner sep=2pt] at (1.25,8.1) {$t$: paths from $(0,0)$\\ $r$: paths to the end};
\end{tikzpicture}
\caption{The left cap of $\Reg(U_a)$, levels $0$ to $16$; it is the same for every $a$. Each point of the region carries a box. Top (grey): $t_{i,j}$, as in Figure~\ref{fig:U0}. Bottom: $r_{i,j}$ in terms of $V=V_1$ and $U=U_1$, by the recurrence~\eqref{eq:pascal} run backwards from seam~$1$. Orange boxes: the two points of seam~$1$. In particular $r_{0,0}=e=2640V+2004U$ and $r_{0,1}=e(U_a;y_1\prec x_1)=921V+699U$. Hatched purple: the cell $C_{4,3}$. Purple arrow: the only right step in the sum for $e(U_a;x_4\prec y_3)$ (Lemma~\ref{lem:pair}).}
\label{fig:headr}
\end{figure}

\begin{figure}[htb]
\centering
\begin{tikzpicture}[x=1.85cm,y=1.85cm,chip/.style={rectangle split,rectangle split parts=2,draw=gray!60,line width=0.3pt,rectangle split part fill={gray!14,white},inner sep=0.9pt,minimum width=1.50cm,font=\scriptsize,align=center},seamchip/.style={chip,draw=seamcol,line width=0.8pt}]
\fill[redcell] (8,9) rectangle (9,10);
\fill[redcell] (8,10) rectangle (9,11);
\fill[redcell] (8,11) rectangle (9,12);
\fill[bluecell] (9,7) rectangle (10,8);
\fill[redcell] (9,10) rectangle (10,11);
\fill[redcell] (9,11) rectangle (10,12);
\fill[bluecell] (10,7) rectangle (11,8);
\fill[bluecell] (11,7) rectangle (12,8);
\fill[bluecell] (11,8) rectangle (12,9);
\fill[bluecell] (11,9) rectangle (12,10);
\fill[bluecell] (12,7) rectangle (13,8);
\fill[bluecell] (12,8) rectangle (13,9);
\fill[bluecell] (12,9) rectangle (13,10);
\fill[yellowcell] (9,8) rectangle (10,9);
\draw[gray!40,line width=0.2pt,step=1] (8,7) grid (13,12);
\draw[seamcol,dashed,thick] (7.55,8.45)--(9.45,6.55);
\node[seamtext,font=\scriptsize,anchor=south east] at (7.55,8.45) {seam $m$};
\draw[seamcol,dashed,thick] (11.55,12.45)--(13.45,10.55);
\node[seamtext,font=\scriptsize,anchor=north west] at (13.45,10.55) {seam $m{+}1$};
\draw[purplecol,line width=2.2pt,-{Stealth[length=2.2mm]}] (9.425,8)--(9.575,8);
\node[seamchip] at (8,8) {$A$\nodepart{two}$42V{+}32U$};
\node[chip] at (8,9) {$A$\nodepart{two}$15V{+}11U$};
\node[seamchip] at (9,7) {$C$\nodepart{two}$27V{+}21U$};
\node[chip] at (9,8) {$A{+}C$\nodepart{two}$27V{+}21U$};
\node[chip] at (9,9) {$2A{+}C$\nodepart{two}$15V{+}11U$};
\node[chip] at (9,10) {$2A{+}C$\nodepart{two}$6V{+}4U$};
\node[chip] at (10,8) {$A{+}C$\nodepart{two}$12V{+}10U$};
\node[chip] at (10,9) {$3A{+}2C$\nodepart{two}$9V{+}7U$};
\node[chip] at (10,10) {$5A{+}3C$\nodepart{two}$6V{+}4U$};
\node[chip] at (10,11) {$5A{+}3C$\nodepart{two}$3V{+}U$};
\node[chip] at (10,12) {$5A{+}3C$\nodepart{two}$V$};
\node[chip] at (11,8) {$A{+}C$\nodepart{two}$3V{+}3U$};
\node[chip] at (11,9) {$4A{+}3C$\nodepart{two}$3V{+}3U$};
\node[chip] at (11,10) {$9A{+}6C$\nodepart{two}$3V{+}3U$};
\node[chip] at (11,11) {$14A{+}9C$\nodepart{two}$2V{+}U$};
\node[chip] at (11,12) {$19A{+}12C$\nodepart{two}$V$};
\node[chip] at (12,10) {$9A{+}6C$\nodepart{two}$V{+}2U$};
\node[chip] at (12,11) {$23A{+}15C$\nodepart{two}$V{+}U$};
\node[seamchip] at (12,12) {$42A{+}27C$\nodepart{two}$V$};
\node[chip] at (13,10) {$9A{+}6C$\nodepart{two}$U$};
\node[seamchip] at (13,11) {$32A{+}21C$\nodepart{two}$U$};
\node[font=\scriptsize,below] at (8,6.70) {$4m{+4}$};
\node[font=\scriptsize,below] at (9,6.70) {$4m{+5}$};
\node[font=\scriptsize,below] at (10,6.70) {$4m{+6}$};
\node[font=\scriptsize,below] at (11,6.70) {$4m{+7}$};
\node[font=\scriptsize,below] at (12,6.70) {$4m{+8}$};
\node[font=\scriptsize,below] at (13,6.70) {$4m{+9}$};
\node[font=\scriptsize,left] at (7.58,7) {$4m{+3}$};
\node[font=\scriptsize,left] at (7.58,8) {$4m{+4}$};
\node[font=\scriptsize,left] at (7.58,9) {$4m{+5}$};
\node[font=\scriptsize,left] at (7.58,10) {$4m{+6}$};
\node[font=\scriptsize,left] at (7.58,11) {$4m{+7}$};
\node[font=\scriptsize,left] at (7.58,12) {$4m{+8}$};
\node[chip] at (14.0,12.35) {$t$\nodepart{two}$r$};
\node[font=\scriptsize,anchor=west,align=left] at (14.4,12.35) {$t$ in $A,C$\\ $r$ in $V,U$};
\end{tikzpicture}
\caption{One block, between seam $m$ and seam $m+1$, drawn for $m=1$ (in $U_2$); for general $m$ shift by $(4m-4,4m-4)$, see the proof of Proposition~\ref{prop:block}. Each point carries a box. Top (grey): $t$ in terms of $A=A_m$ and $C=C_m$, by the recurrence~\eqref{eq:pascal} forward from seam $m$ (as in Figure~\ref{fig:block}). Bottom: $r$ in terms of $V=V_{m+1}$ and $U=U_{m+1}$, backward from seam $m+1$. Orange boxes: the points of seams $m$ and $m+1$. Valid for $1\le m\le a$. Yellow: the cell $C_{4m+6,4m+5}$; purple arrow: the only right step in the sum for $e(U_a;x_{4m+6}\prec y_{4m+5})$ (Lemma~\ref{lem:pair}).}
\label{fig:blocktr}
\end{figure}
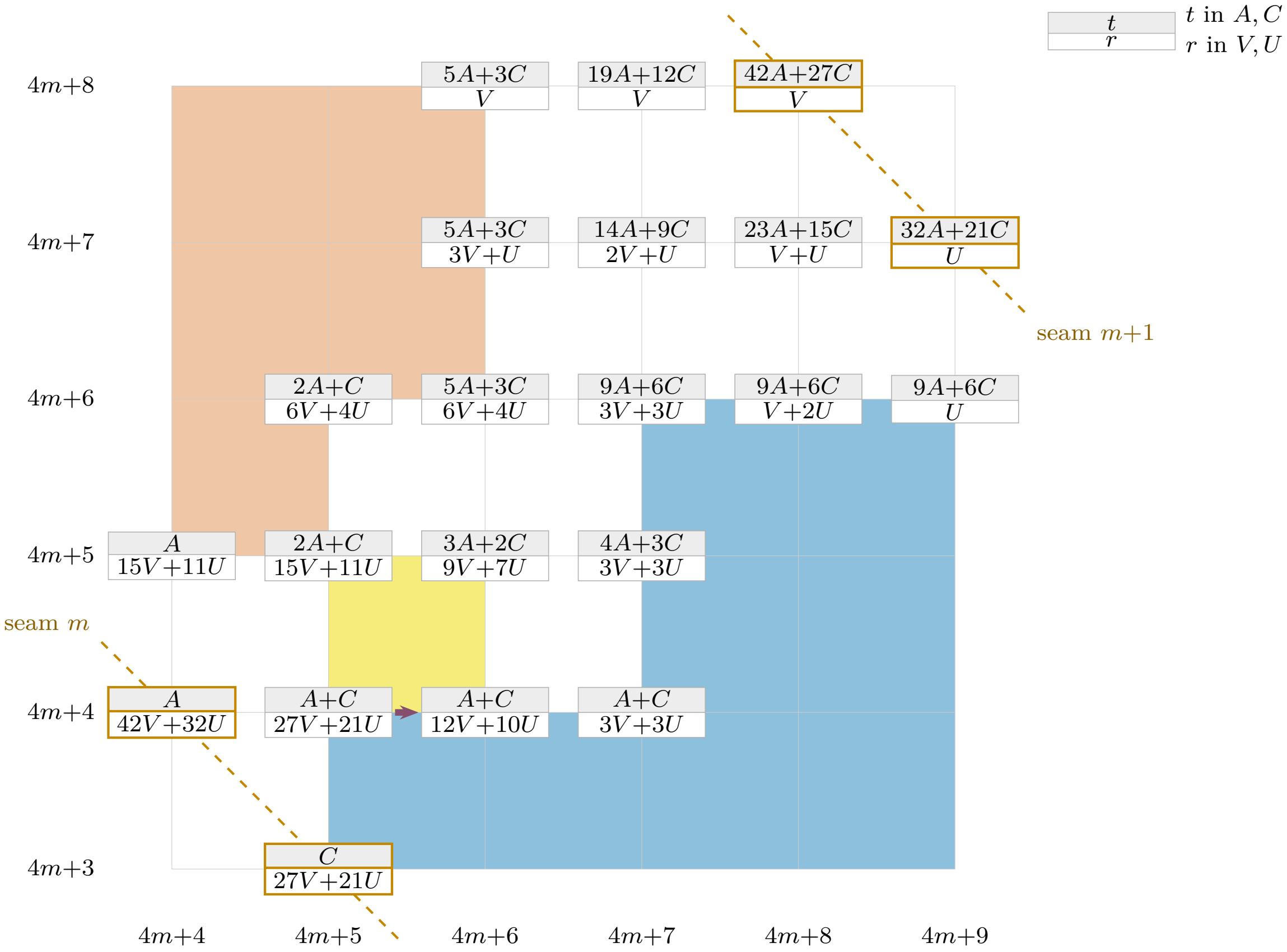

By Lemma~\ref{lem:pair}, $e(U_a;x_i\prec y_j)$ is a sum of products $t\cdot r$ over the right steps $(i-1,y)\to(i,y)$ with $y<j$. Below a seam every $r$-value is a combination of the two $r$-values at that seam, and above a seam every $t$-value is a combination of the two $t$-values at that seam (Section~\ref{sec:transfer}). Figures~\ref{fig:headr} and~\ref{fig:blocktr} show these combinations. Each label is the sum of two neighbouring labels, by the recurrence~\eqref{eq:pascal}. We record the shape of the data at seam $m$ by two ratios:
\[
\xi_m=\frac{C_m}{A_m}=\frac{t(Q_m)}{t(P_m)},\qquad \eta_m=\frac{U_m}{V_m}=\frac{r(Q_m)}{r(P_m)} .
\]
We now count one cell of each kind.

\begin{example}[a left-cap cell]\label{ex:C43}
Look at the hatched cell in Figure~\ref{fig:headr}. Of the right steps from column $3$ to column $4$ below height $3$, only $(3,2)\to(4,2)$ lies in the region, so
\[
e(U_a;x_4\prec y_3)=t_{3,2}\,r_{4,2}=9\,(102V+78U)=918V+702U,\qquad e=2640V+2004U .
\]
Dividing numerator and denominator by $V$,
\[
\frac{e(U_a;x_4\prec y_3)}{e(U_a)}=\frac{918+702\eta}{2640+2004\eta},\qquad \eta=\eta_1 .
\]
So $\delta(U_a;x_4,y_3)$ depends on $U_a$ only through the single number $\eta_1$. The same is true for every left-cap cell. 
\end{example}

\begin{example}[a block cell]\label{ex:block}
Let $1\le m\le a$. In Figure~\ref{fig:blocktr} the only right step in the sum of Lemma~\ref{lem:pair} for the yellow cell is $(4m+5,4m+4)\to(4m+6,4m+4)$, with $t=A+C$ and $r=12V+10U$, so $e(U_a;x_{4m+6}\prec y_{4m+5})=(A+C)(12V+10U)$. For the total we apply the identity~\eqref{eq:cut} to the two points of level $0$ of the block:
\begin{equation}\label{eq:eblock}
e=A(42V+32U)+C(27V+21U)=42AV+32AU+27CV+21CU .
\end{equation}
Dividing numerator and denominator by $AV$,
\[
\frac{e(U_a;x_{4m+6}\prec y_{4m+5})}{e(U_a)}=\frac{(1+\xi)(12+10\eta)}{(42+32\eta)+\xi(27+21\eta)},\qquad \xi=\xi_m,\quad \eta=\eta_{m+1} .
\]
Here two numbers enter, one from each end of the block.
\end{example}

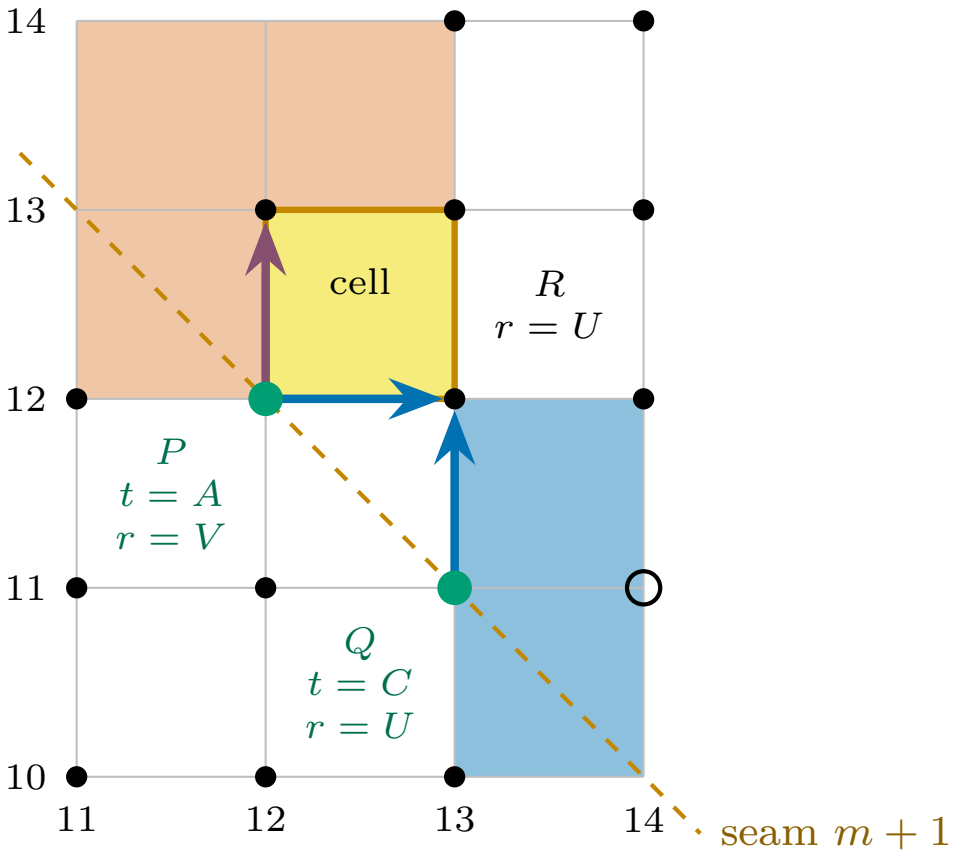
\begin{figure}[htb]
\centering
\begin{tikzpicture}[scale=1.25]
\fill[redcell] (11,12) rectangle (12,13);
\fill[redcell] (11,13) rectangle (12,14);
\fill[redcell] (12,13) rectangle (13,14);
\fill[bluecell] (13,10) rectangle (14,11);
\fill[bluecell] (13,11) rectangle (14,12);
\fill[yellowcell] (12,12) rectangle (13,13); \node[font=\tiny] at (12.5,12.62) {cell};
\draw[gray!50] (11,10) grid (14,14);
\draw[seamcol,line width=1.2pt] (12,12) rectangle (13,13);
\draw[seamcol,dashed,thick] (10.7,13.3)--(14.3,9.7); \node[seamtext,font=\scriptsize,anchor=west] at (14.3,9.7) {seam $m+1$};
\fill (11,10) circle (1.6pt);
\fill (11,11) circle (1.6pt);
\fill (11,12) circle (1.6pt);
\fill (12,10) circle (1.6pt);
\fill (12,11) circle (1.6pt);
\fill (12,12) circle (1.6pt);
\fill (12,13) circle (1.6pt);
\fill (13,10) circle (1.6pt);
\fill (13,11) circle (1.6pt);
\fill (13,12) circle (1.6pt);
\fill (13,13) circle (1.6pt);
\fill (13,14) circle (1.6pt);
\fill (14,12) circle (1.6pt);
\fill (14,13) circle (1.6pt);
\fill (14,14) circle (1.6pt);
\draw[thick] (14,11) circle (2.5pt);
\draw[line width=1.6pt,pathcol,-{Stealth}] (13,11)--(13,11.94);
\draw[line width=1.6pt,pathcol,-{Stealth}] (12,12)--(12.94,12);
\draw[line width=1.6pt,purplecol,-{Stealth}] (12,12)--(12,12.94);
\fill[greencol] (12,12) circle (2.6pt); \node[greentext,font=\tiny,align=center] at (11.5,11.5) {$P$\\ $t=A$\\ $r=V$};
\fill[greencol] (13,11) circle (2.6pt); \node[greentext,font=\tiny,align=center] at (12.5,10.5) {$Q$\\ $t=C$\\ $r=U$};
\node[font=\tiny,align=center] at (13.5,12.5) {$R$\\ $r=U$};
\node[font=\tiny,below] at (11,9.95) {11};
\node[font=\tiny,below] at (12,9.95) {12};
\node[font=\tiny,below] at (13,9.95) {13};
\node[font=\tiny,below] at (14,9.95) {14};
\node[font=\tiny,left] at (10.95,10) {10};
\node[font=\tiny,left] at (10.95,11) {11};
\node[font=\tiny,left] at (10.95,12) {12};
\node[font=\tiny,left] at (10.95,13) {13};
\node[font=\tiny,left] at (10.95,14) {14};
\end{tikzpicture}
\caption{The diagonal cell $C_{4m+9,4m+9}$ (yellow with an orange frame) next to seam $m+1$, drawn for $m=1$. Every path crosses the seam at $P=(4m+8,4m+8)$ or $Q=(4m+9,4m+7)$. Blue arrows: the steps of the paths that pass below the cell, that is, place $x_{4m+9}$ before $y_{4m+9}$. They all go through $R=(4m+9,4m+8)$. Purple arrow: the paths that pass above it. The right neighbour of $Q$ (hollow) is not in the region, so every path from $Q$ continues through $R$, and $r(R)=r(Q)=U$.}
\label{fig:diag}
\end{figure}

\begin{lemma}[diagonal cells]\label{lem:diag}
Let $0\le m\le a-1$, and let $A,C,V,U$ be the data at seam $m+1$. The cell $C_{4m+9,4m+9}$ has
\[
\delta(U_a;x_{4m+9},y_{4m+9})=\frac{A(V-U)}{e}=\frac{1-\eta_{m+1}}{1+\xi_{m+1}\eta_{m+1}} .
\]
The centre cell $C_{4a+9,4a+9}$ has
\[
\delta(U_a;x_{4a+9},y_{4a+9})=\frac{A_{a+1}^2}{A_{a+1}^2+B_{a+1}^2}=\frac{f_{a+1}^2}{1+f_{a+1}^2} .
\]
\end{lemma}
\begin{proof}
See Figure~\ref{fig:diag}. Every path crosses seam $m+1$ at $P$ or at $Q$. A path through $Q$ has already placed $x_{4m+9}$, so it passes below the cell; its only next step is up, to $R$, so $r(R)=r(Q)=U$. A path through $P$ passes below the cell if and only if its next step goes right, to $R$. Hence $e(U_a;x_{4m+9}\prec y_{4m+9})=CU+AU$ and $e(U_a;y_{4m+9}\prec x_{4m+9})=AV+CU-AU-CU=A(V-U)$. Divide by $e=AV+CU$, and then numerator and denominator by $AV$. For the centre cell ($m=a$) the same argument applies, except that $R=(4a+9,4a+8)$ lies on the centre anti-diagonal, where $r=t=A+C=B$ by self-duality (Figure~\ref{fig:centre grid}). Since $R$ is the only successor of $Q_{a+1}$, also $U_{a+1}=r(R)=B$. So $e(U_a;x_{4a+9}\prec y_{4a+9})=CB+AB=B^2$ and $e(U_a;y_{4a+9}\prec x_{4a+9})=A^2$, with $e=A^2+B^2$ (Proposition~\ref{prop:closed}).
\end{proof}
The case $m=0$ of the lemma is the left-cap cell $C_{9,9}$.

In every case $\delta(U_a;x_i,y_j)$ is a ratio of two expressions that are affine in $\xi$ for fixed $\eta$ and affine in $\eta$ for fixed $\xi$. It remains to see where $\xi$ and $\eta$ can lie.

\subsection{The seam data lie in a fixed box}\label{sec:A-box}

\begin{lemma}\label{lem:x}The ratios satisfy 
$\xi_1=\frac{167}{220}$ and $\xi_{m+1}=\frac{32+21\xi_m}{42+27\xi_m}$. The sequence $(\xi_m)$ increases strictly to the positive root $\xi^*=\frac{-7+\sqrt{433}}{18}=0.76714\ldots$ of $27\xi^2+21\xi-32$. In particular
\[
\tfrac34\le \xi_m\le\tfrac79\qquad\text{for all }m\ge1 .
\]\label{lem:y}
For $1\le m\le a+1$:
\begin{enumerate}
\item (backward step) $\eta_m=\frac{27+21\eta_{m+1}}{42+32\eta_{m+1}}$ for $m\le a$;
\item (centre) $(V_{a+1},U_{a+1})=(2A_{a+1}+C_{a+1},\,A_{a+1}+C_{a+1})$, so $\eta_{a+1}=\frac{1+\xi_{a+1}}{2+\xi_{a+1}}$;
\item $\tfrac35\le \eta_m\le\tfrac23$.
\end{enumerate}
\end{lemma}
\begin{proof}
The value $\xi_1=2004/2640=167/220$ comes from Figure~\ref{fig:U0} (level $16$). The recursions for $\xi_m$ and $\eta_m$ are read off Figure~\ref{fig:blocktr}: at level $8$ of the block (seam $m+1$) the $t$-labels are $42A+27C$ and $32A+21C$, and at level $0$ (seam $m$) the $r$-labels are $42V+32U$ and $27V+21U$. Both are M\"obius maps with determinant $42\cdot21-27\cdot32=18>0$, hence increasing on $[0,\infty)$.

For $\xi$: the map $\varphi(\xi)=\frac{32+21\xi}{42+27\xi}$ satisfies $\varphi(\xi)>\xi$ exactly when $27\xi^2+21\xi-32<0$, i.e.\ for $0\le \xi<\xi^*$. Since $\xi_1<\xi^*$, induction gives $\xi_1<\xi_2<\dots<\xi^*$. Finally $\frac34\le\frac{167}{220}$ because $4\cdot167=668\ge660$, and $\xi^*<\frac79$ because $27\cdot\frac{49}{81}+21\cdot\frac79-32=\frac23>0$.

For $\eta$, the centre formula can be read off Figure~\ref{fig:centre grid}, which shows the case $a=0$. The two successors of $P_{a+1}$ are the points $P$ and $Q$ of the centre anti-diagonal, where $r=t$; so $r(P_{a+1})=t_Q+t_P=(A+C)+A$. The right neighbour of $Q_{a+1}$ is not in the region, so its only successor is $Q$, and $r(Q_{a+1})=t_Q=A+C$ (with $A,C$ at seam $a+1$). Since $\xi\mapsto\frac{1+\xi}{2+\xi}$ is increasing, $\eta_{a+1}\in[\frac{1+3/4}{2+3/4},\frac{1+7/9}{2+7/9}]=[\frac7{11},\frac{16}{25}]\subset[\frac35,\frac23]$. The backward map $\psi(\eta)=\frac{27+21\eta}{42+32\eta}$ is increasing and maps $[\frac35,\frac23]$ into itself: $\psi(\frac35)=\frac{198}{306}=0.647\ldots$ and $\psi(\frac23)=\frac{123}{190}=0.647\ldots$, both in $[\frac35,\frac23]$. By induction downwards from $m=a+1$, every $\eta_m$ lies in $[\frac35,\frac23]$.
\end{proof}

Write $\mathcal X=[\frac34,\frac79]$ and $\mathcal Y=[\frac35,\frac23]$. So in Examples~\ref{ex:C43} and~\ref{ex:block} and in Lemma~\ref{lem:diag}, the point $(\xi,\eta)$ always lies in the box $\mathcal X\times\mathcal Y$, whatever $a$ and $m$ are.

\subsection{Corners suffice}\label{sec:A-corner}

\begin{lemma}\label{lem:corner}
Let $h(\xi,\eta)$ be a ratio of two functions that are affine in $\xi$ for fixed $\eta$ and affine in $\eta$ for fixed $\xi$, with positive denominator on a box $[\xi_0,\xi_1]\times[\eta_0,\eta_1]$. Then the maximum and the minimum of $h$ on the box are attained at its four corners.
\end{lemma}
\begin{proof}
For fixed $\eta$, $h(\cdot,\eta)$ is a M\"obius function $\xi\mapsto(\kappa \xi+\lambda)/(\mu \xi+\nu)$ without pole on $[\xi_0,\xi_1]$, hence monotone, because its derivative $(\kappa\nu-\lambda\mu)/(\mu \xi+\nu)^2$ has constant sign. So the maximum of $h$ on the box is the larger of the maxima of $h(\xi_0,\cdot)$ and $h(\xi_1,\cdot)$ on $[\eta_0,\eta_1]$. Each of these is again a M\"obius function without pole, now in $\eta$, so its maximum is attained at $\eta_0$ or at $\eta_1$. The same argument applies to the minimum.
\end{proof}

In practice we evaluate at the corners with integer weights: $\xi=\frac34$ and $\xi=\frac79$ correspond to the weight vectors $(4,3)$ and $(9,7)$ for $(A,C)$, and $\eta=\frac35$, $\eta=\frac23$ to $(5,3)$ and $(3,2)$ for $(V,U)$. We finish the three examples.

\emph{The runner-up $C_{4,3}$ (Example~\ref{ex:C43}).} Only $\eta=\eta_1$ enters, so the two ends of $\mathcal Y$ suffice. The fraction is
\[
\frac{5\cdot918+3\cdot702}{5\cdot2640+3\cdot2004}=\frac{6696}{19212}=0.34853\ldots\qquad\text{and}\qquad\frac{3\cdot918+2\cdot702}{3\cdot2640+2\cdot2004}=\frac{4158}{11928}=0.348591\ldots .
\]
Both are below $c$: for the larger one, $4158\cdot5000=20\,790\,000<20\,790\,504=1743\cdot11928$. This is the closest competitor of $(x_1,y_1)$ in every $U_a$, and its true value tends to $0.3485746971\ldots$ as $a$ grows (it equals $0.3485661\ldots$ for $U_0$, and agrees with the limit to ten digits from $a=3$ on). This is the same number as the runner-up in Xu's families (Section~3 of his preprint): the end segments of his ladders, which he calls caps (Section~2 of his preprint), begin with the same broken rungs $\{1,5,8,9,12,13,17,20,21,25,\dots\}$ as ours.

\emph{The block cell $C_{4m+6,4m+5}$ (Example~\ref{ex:block}).} At the four corners the denominator~\eqref{eq:eblock} becomes
\[
G=\begin{pmatrix}42&32\\27&21\end{pmatrix}:\qquad
\begin{aligned}
(4,3)\,G\,(5,3)^{\mathsf T}&=1818, & (4,3)\,G\,(3,2)^{\mathsf T}&=1129,\\
(9,7)\,G\,(5,3)^{\mathsf T}&=4140, & (9,7)\,G\,(3,2)^{\mathsf T}&=2571,
\end{aligned}
\]
and the numerator $(A+C)(12V+10U)$ becomes $7\cdot90=630$, $7\cdot56=392$, $16\cdot90=1440$ and $16\cdot56=896$. The largest quotient is at the corner $(\frac79,\frac23)$: $896/2571=0.34850\ldots<c$, because $896\cdot5000=4\,480\,000<4\,481\,253=1743\cdot2571$. 

\emph{The diagonal cells (Lemma~\ref{lem:diag}).} The expression $\frac{1-\eta}{1+\xi\eta}$ decreases in both variables, so on the box it is at most its value at $(\frac34,\frac35)$:
\[
\frac{1-\frac35}{1+\frac34\cdot\frac35}=\frac{8}{29}=0.2758\ldots
\]
For the centre cell, $f\mapsto\frac{f^2}{1+f^2}$ is increasing and $f_{a+1}\le f_1=\frac{220}{387}$ by Lemma~\ref{lem:forbit}, so
\[
\delta(U_a;x_{4a+9},y_{4a+9})\le\frac{220^2}{220^2+387^2}=\frac{48400}{198169}=0.2442\ldots
\]

\subsection{The remaining cells}\label{sec:A-rest}
For a left-cap cell the right steps in the sum of Lemma~\ref{lem:pair} lie below seam~$1$, so its count is $\sum t\cdot r$ with $t$ and $r$ from Figure~\ref{fig:headr}, a linear form $\gamma V+\delta U$ in $(V,U)=(V_1,U_1)$; and $e=2640V+2004U$. As in the first example, it suffices to evaluate at $\eta=\frac35$ and $\eta=\frac23$, where the denominators become
\[
5\cdot2640+3\cdot2004=19212,\qquad 3\cdot2640+2\cdot2004=11928 .
\]
(These two numbers also appear in Sah's Figure~9.) For every left-cap cell, Table~\ref{tab:headhand} gives the number of linear extensions in the less likely order and its fraction at the two ends $\eta=\frac35$ and $\eta=\frac23$ of $\mathcal Y$.

\begin{longtable}{@{}lllll@{}}
\caption{Left-cap cells. Column 3: number of linear extensions in the less likely order, as $\sum t\cdot r$ from Figure~\ref{fig:headr}. Columns 4 and 5: its fraction at $\eta=\frac35$ and $\eta=\frac23$. Every entry is below $c=0.3486$.}\label{tab:headhand}\\
\toprule
cell & less likely order & count & at $\eta=\frac35$ & at $\eta=\frac23$ \\
\midrule
\endfirsthead
\toprule
cell & less likely order & count & at $\eta=\frac35$ & at $\eta=\frac23$ \\
\midrule
\endhead
$C_{2,1}$ & $x_i\prec y_j$ & $798V+606U$ & $5808/19212$ & $3606/11928$ \\
$C_{2,2}$ & $y_j\prec x_i$ & $696V+528U$ & $5064/19212$ & $3144/11928$ \\
$C_{3,1}$ & $x_i\prec y_j$ & $225V+171U$ & $1638/19212$ & $1017/11928$ \\
$C_{3,2}$ & $x_i\prec y_j$ & $900V+684U$ & $6552/19212$ & $4068/11928$ \\
$C_{3,3}$ & $y_j\prec x_i$ & $615V+465U$ & $4470/19212$ & $2775/11928$ \\
$C_{4,3}$ & $x_i\prec y_j$ & $918V+702U$ & $6696/19212$ & $4158/11928$ \\
$C_{4,4}$ & $y_j\prec x_i$ & $672V+504U$ & $4872/19212$ & $3024/11928$ \\
$C_{5,3}$ & $x_i\prec y_j$ & $243V+189U$ & $1782/19212$ & $1107/11928$ \\
$C_{5,4}$ & $x_i\prec y_j$ & $864V+672U$ & $6336/19212$ & $3936/11928$ \\
$C_{5,5}$ & $y_j\prec x_i$ & $777V+555U$ & $5550/19212$ & $3441/11928$ \\
$C_{5,6}$ & $y_j\prec x_i$ & $222V+148U$ & $1554/19212$ & $962/11928$ \\
$C_{6,5}$ & $x_i\prec y_j$ & $828V+690U$ & $6210/19212$ & $3864/11928$ \\
$C_{6,6}$ & $y_j\prec x_i$ & $858V+572U$ & $6006/19212$ & $3718/11928$ \\
$C_{7,5}$ & $x_i\prec y_j$ & $207V+207U$ & $1656/19212$ & $1035/11928$ \\
$C_{7,6}$ & $x_i\prec y_j$ & $732V+732U$ & $5856/19212$ & $3660/11928$ \\
$C_{7,7}$ & $y_j\prec x_i$ & $954V+318U$ & $5724/19212$ & $3498/11928$ \\
$C_{7,8}$ & $y_j\prec x_i$ & $318V+0U$ & $1590/19212$ & $954/11928$ \\
$C_{8,7}$ & $x_i\prec y_j$ & $562V+1124U$ & $6182/19212$ & $3934/11928$ \\
$C_{8,8}$ & $y_j\prec x_i$ & $1198V+0U$ & $5990/19212$ & $3594/11928$ \\
$C_{9,7}$ & $x_i\prec y_j$ & $0V+562U$ & $1686/19212$ & $1124/11928$ \\
$C_{9,8}$ & $x_i\prec y_j$ & $0V+2004U$ & $6012/19212$ & $4008/11928$ \\
\bottomrule
\end{longtable}

For the block cells other than $C_{4m+9,4m+9}$, every right step in the sum of Lemma~\ref{lem:pair} lies between seam $m$ and seam $m+1$, so Lemma~\ref{lem:pair} and Figure~\ref{fig:blocktr} give the count as a sum of products (Table~\ref{tab:blockhand}, column 2). As in the second example, the fraction is a ratio of two functions affine in each of $\xi=\xi_m\in\mathcal X$ and $\eta=\eta_{m+1}\in\mathcal Y$, so Lemma~\ref{lem:corner} applies, with the four denominators $1818$, $1129$, $4140$ and $2571$ computed above. Its value $\delta(U_a;x_i,y_j)$ is below $c$ as soon as each numerator is less than $c$ times the matching denominator, that is, less than $633.75$, $393.56$, $1443.20$ and $896.25$, respectively.

\begin{table}[htb]
\centering\footnotesize
\renewcommand{\arraystretch}{1.25}
\begin{tabular}{@{}lp{0.47\textwidth}ll@{}}
\toprule
cell & count of $x_i\prec y_j$, as $\sum t\cdot r$ & less likely order & corner numerators\\
\midrule
$C_{4m+6,4m+5}$ & $(A+C)(12V+10U)$ & $x\prec y$ & 630, 392, 1440, 896 \\
$C_{4m+6,4m+6}$ & $(A+C)(12V+10U) + (2A+C)(9V+7U)$ & $y\prec x$ & 462, 286, 1050, 650 \\
$C_{4m+7,4m+5}$ & $(A+C)(3V+3U)$ & $x\prec y$ & 168, 105, 384, 240 \\
$C_{4m+7,4m+6}$ & $(A+C)(3V+3U) + (3A+2C)(3V+3U)$ & $x\prec y$ & 600, 375, 1368, 855 \\
$C_{4m+7,4m+7}$ & $(A+C)(3V+3U) + (3A+2C)(3V+3U) + (5A+3C)(3V+3U)$ & $y\prec x$ & 522, 319, 1188, 726 \\
$C_{4m+7,4m+8}$ & $(A+C)(3V+3U) + (3A+2C)(3V+3U) + (5A+3C)(3V+3U) + (5A+3C)(2V+U)$ & $y\prec x$ & 145, 87, 330, 198 \\
$C_{4m+8,4m+7}$ & $(9A+6C)(V+2U)$ & $x\prec y$ & 594, 378, 1353, 861 \\
$C_{4m+8,4m+8}$ & $(9A+6C)(V+2U) + (14A+9C)(V+U)$ & $y\prec x$ & 560, 336, 1275, 765 \\
$C_{4m+9,4m+7}$ & $(9A+6C)(U)$ & $x\prec y$ & 162, 108, 369, 246 \\
$C_{4m+9,4m+8}$ & $(9A+6C)(U) + (23A+15C)(U)$ & $x\prec y$ & 573, 382, 1305, 870 \\
\bottomrule
\end{tabular}
\caption{The ten off-diagonal block cells, with $A,C$ at seam $m$ and $V,U$ at seam $m+1$. ``Corner numerators'' are the counts of the less likely order at $(\xi,\eta)=(\frac34,\frac35),(\frac34,\frac23),(\frac79,\frac35),(\frac79,\frac23)$, to be divided by $1818,1129,4140,2571$.}
\label{tab:blockhand}
\end{table}

By Lemma~\ref{lem:inventory}, every cell other than $C_{1,1}$ and $C_{s,s}$ is, up to duality, a left-cap cell (Table~\ref{tab:headhand}), an off-diagonal block cell (Table~\ref{tab:blockhand}) or a diagonal cell (Lemma~\ref{lem:diag} and Section~\ref{sec:A-corner}). In all cases $\delta(U_a;x_i,y_j)$ is below $c=0.3486$. The largest bounds are $0.348591\ldots$ for $C_{4,3}$ and $0.348502\ldots$ for $C_{4m+6,4m+5}$. This proves Proposition~\ref{prop:dom} for every $a\ge1$. For $a=0$ there are no blocks, and the left-cap cells with $i\le9$ together with their duals are all the cells; Table~\ref{tab:headhand} still applies with $\eta=\eta_1$, which lies in $\mathcal Y$ by Lemma~\ref{lem:y}. This completes the proof of Proposition~\ref{prop:dom}, and hence of Theorem~\ref{thm:main}.

\FloatBarrier
\section{Pseudocode of the C programs}\label{app:code}
Algorithms~\ref{alg:search} and~\ref{alg:scan} give the pseudocode of the two C programs of Section~\ref{serendipity}. We write $[\,\cdot\,]$ for $1$ if the statement inside holds and $0$ otherwise.

Algorithm~\ref{alg:search} is the program that found the poset $Q$. It does not compute the transitive closure. Instead, lines~\ref{ln:short-a}--\ref{ln:short-b} set the staircases by a formula that is correct only if $i<i+5$ for every label $i$. As explained in Section~\ref{serendipity}, for $n=23$ and $S=\{1,5,8,9,10,11,14,18\}$ this adds the braces $8<13$ and $9<14$, so the program evaluates $Q$. The program counts with exact integers. It also splits the gap words into shards, so that the search can run in parallel, and it stops evaluating a set $S$ as soon as its value cannot enter the list.

Algorithm~\ref{alg:scan} is the program used in the proof of Theorem~\ref{Thm:Q}. It computes the full transitive closure (lines~\ref{ln:tc-a}--\ref{ln:tc-b}), with $\mathrm{below}(x_0)=\mathrm{below}(y_0)=\emptyset$. It works in double precision and lists every $B$ whose value is within $10^{-9}$ of the minimum.

\begin{algorithm}[H]
\caption{\texttt{ladder\_search.c} (discovery program)}\label{alg:search}
\begin{algorithmic}[1]
\Require $n$; allowed gaps $\mathrm{PARTS}=\{1,3,4\}$; list length $M=10$ \Comment{defaults}
\ForAll{words $(g_1,\dots,g_k)$ over $\mathrm{PARTS}$ with $g_1=g_k=4$ and $g_1+\dots+g_k=n-6$}
  \State $S\gets\{1,\ 1+g_1,\ 1+g_1+g_2,\ \dots,\ n-5\}$ \Comment{intended broken rungs}
  \For{$j=1,\dots,t$} \label{ln:short-a}
    \State $\alpha_j\gets\max\bigl(0,\ (j-1)-[\,2j-4\in S\,]\bigr)$ \Comment{shortcut; $\alpha_1=0$}
  \EndFor
  \For{$i=1,\dots,s$}
    \State $\beta_i\gets\max\bigl(0,\ (i-2)-[\,2i-5\in S\,]\bigr)$ \Comment{shortcut; $\beta_1=\beta_2=0$} \label{ln:short-b}
  \EndFor
  \State $F(0,0)\gets1$,\quad $F(i,j)\gets[\beta_i\le j]\,F(i-1,j)+[\alpha_j\le i]\,F(i,j-1)$ \Comment{paths from $(0,0)$}
  \State $R(s,t)\gets1$,\quad $R(i,j)\gets[\beta_{i+1}\le j]\,R(i+1,j)+[\alpha_{j+1}\le i]\,R(i,j+1)$ \Comment{paths to $(s,t)$}
  \State $e\gets F(s,t)$;\quad $m\gets0$
  \ForAll{pairs $(x_i,y_j)$ with $\alpha_j<i$ and $\beta_i<j$} \Comment{incomparable pairs}
    \State $N\gets\sum_{u\ge i}F(u,j-1)\,R(u,j)$ \Comment{$N=e(P;x_i\prec y_j)$}
    \State $m\gets\max\bigl(m,\ \min(N,\ e-N)\bigr)$
  \EndFor
  \If{$m>0$}
    \State insert $(m/e,\ S)$ into the list of the $M$ smallest values \Comment{exact comparison of fractions}
  \EndIf
\EndFor
\State \Return the list
\end{algorithmic}
\end{algorithm}

\begin{algorithm}[H]
\caption{\texttt{ladder\_scan.c} (verification program)}\label{alg:scan}
\begin{algorithmic}[1]
\Require $n$
\ForAll{subsets $B\subseteq\{0,1,\dots,n-4\}$} \Comment{the $2^{n-3}$ ladders $L_{n,B}$}
  \For{$v=0,\dots,n-1$} \label{ln:tc-a} \Comment{transitive closure}
    \State $\mathrm{below}(v)\gets\emptyset$
    \If{$v\ge2$} \State $\mathrm{below}(v)\gets\mathrm{below}(v)\cup\mathrm{below}(v-2)\cup\{v-2\}$ \EndIf
    \If{$v\ge3$ and $v-3\notin B$} \State $\mathrm{below}(v)\gets\mathrm{below}(v)\cup\mathrm{below}(v-3)\cup\{v-3\}$ \label{ln:tc-b} \EndIf
  \EndFor
  \State $(i,j)\in\Reg\iff\mathrm{below}(x_i)\cup\mathrm{below}(y_j)\subseteq\{x_1,\dots,x_i,y_1,\dots,y_j\}$ \Comment{ideal}
  \State $F\gets$ paths from $(0,0)$ in $\Reg$,\quad $R\gets$ paths to $(s,t)$ in $\Reg$,\quad $e\gets F(s,t)$
  \If{some level $k$ with $0<k<s+t$ has exactly one point of $\Reg$}
    \State $\mathit{value}(B)\gets1$ and go to the next $B$ \Comment{ordinal sum: skipped}
  \EndIf
  \State $\mathit{best}\gets0$
  \For{$i=1,\dots,s$}
    \State $N\gets0$
    \For{$j=1,\dots,t$}
      \If{$(i-1,j-1)\in\Reg$ and $(i,j-1)\in\Reg$} \State $N\gets N+F(i-1,j-1)\,R(i,j-1)$ \EndIf
      \State $p\gets N/e$ \Comment{$p=e(L_{n,B};x_i\prec y_j)/e$}
      \If{$10^{-12}<p<1-10^{-12}$} \State $\mathit{best}\gets\max\bigl(\mathit{best},\min(p,1-p)\bigr)$ \EndIf
    \EndFor
  \EndFor
  \State $\mathit{value}(B)\gets\mathit{best}$ \Comment{$=\delta(L_{n,B})$}
\EndFor
\State \Return $\min_B\mathit{value}(B)$, and the sets $B$ (at most $20$) with $\mathit{value}(B)<\min_B\mathit{value}(B)+10^{-9}$
\end{algorithmic}
\end{algorithm}

\FloatBarrier
\bibliographystyle{alpha}
\bibliography{refs}

@article{merging,
 author = {Aigner, Martin},
 title = {A note on merging},
 fjournal = {Order},
 journal = {Order},
 issn = {0167-8094},
 volume = {2},
 pages = {257--264},
 year = {1985},
 language = {English},
 zbMATH = {3931071},
 Zbl = {0582.06003}
}

@article{BFT,
 author = {Brightwell, G. R. and Felsner, S. and Trotter, W. T.},
 title = {Balancing pairs and the cross product conjecture},
 fjournal = {Order},
 journal = {Order},
 issn = {0167-8094},
 volume = {12},
 number = {4},
 pages = {327--349},
 year = {1995},
 language = {English},
 doi = {10.1007/BF01110378},
 zbMATH = {852894},
 Zbl = {0839.06002}
}

@article{family,
 author = {Chen, Evan},
 title = {A family of partially ordered sets with small balance constant},
 fjournal = {The Electronic Journal of Combinatorics},
 journal = {Electron. J. Comb.},
 issn = {1077-8926},
 volume = {25},
 number = {4},
 pages = {13},
 note = {Id/No p4.43},
 year = {2018},
 language = {English},
 url = {www.combinatorics.org/ojs/index.php/eljc/article/view/v25i4p43},
 zbMATH = {6989244},
 Zbl = {1507.06002}
}

@article{DeLoof,
 author = {De Loof, K. and De Baets, B. and De Meyer, H.},
 title = {Counting linear extension majority cycles in partially ordered sets on up to 13 elements},
 fjournal = {Computers \& Mathematics with Applications},
 journal = {Comput. Math. Appl.},
 issn = {0898-1221},
 volume = {59},
 number = {4},
 pages = {1541--1547},
 year = {2010},
 language = {English},
 doi = {10.1016/j.camwa.2009.12.021},
 zbMATH = {5727596},
 Zbl = {1189.06001}
}

@article{lexsum,
 author = {Dolores-Cuenca, Eric and Guzm{\'a}n-S{\'a}enz, Aldo and Kim, Sangil},
 title = {The gold partition conjecture and the lexicographic sum of posets},
 fjournal = {Order},
 journal = {Order},
 issn = {0167-8094},
 volume = {43},
 number = {3},
 pages = {8},
 note = {Id/No 34},
 year = {2026},
 language = {English},
 doi = {10.1007/s11083-026-09747-y},
 zbMATH = {8269565}
}

@article{Fredman,
 author = {Fredman, Michael L.},
 title = {How good is the information theory bound in sorting?},
 fjournal = {Theoretical Computer Science},
 journal = {Theor. Comput. Sci.},
 issn = {0304-3975},
 volume = {1},
 pages = {355--361},
 year = {1976},
 language = {English},
 doi = {10.1016/0304-3975(76)90078-5},
 zbMATH = {3513338},
 Zbl = {0327.68056}
}

@inproceedings{NX,
  author    = {Hagberg, Aric A. and Schult, Daniel A. and Swart, Pieter J.},
  title     = {Exploring Network Structure, Dynamics, and Function using {NetworkX}},
  booktitle = {Proceedings of the 7th Python in Science Conference ({SciPy2008})},
  editor    = {Varoquaux, Ga{\"e}l and Vaught, Travis and Millman, Jarrod},
  address   = {Pasadena, CA USA},
  pages     = {11--15},
  month     = aug,
  year      = {2008}
}

@article{KS,
 author = {Kahn, Jeff and Saks, Michael},
 title = {Balancing poset extensions},
 fjournal = {Order},
 journal = {Order},
 issn = {0167-8094},
 volume = {1},
 pages = {113--126},
 year = {1984},
 language = {English},
 doi = {10.1007/BF00565647},
 zbMATH = {3893257},
 Zbl = {0561.06004}
}

@article{Kislitsyn,
 author = {Kislitsyn, S. S.},
 title = {Finite partially ordered sets and their corresponding permutation sets},
 fjournal = {Mathematical Notes},
 journal = {Math. Notes},
 issn = {0001-4346},
 volume = {4},
 pages = {798--801},
 year = {1969},
 language = {English},
 doi = {10.1007/BF01111312},
 zbMATH = {3363564},
 Zbl = {0229.05016}
}

@article{Linial,
 author = {Linial, Nathan},
 title = {The information-theoretic bound is good for merging},
 fjournal = {SIAM Journal on Computing},
 journal = {SIAM J. Comput.},
 issn = {0097-5397},
 volume = {13},
 pages = {795--801},
 year = {1984},
 language = {English},
 doi = {10.1137/0213049},
 zbMATH = {3874634},
 Zbl = {0548.68065}
}

@article{table,
 author = {Peczarski, Marcin},
 title = {The worst balanced partially ordered sets-ladders with broken rungs},
 fjournal = {Experimental Mathematics},
 journal = {Exp. Math.},
 issn = {1058-6458},
 volume = {28},
 number = {2},
 pages = {181--184},
 year = {2019},
 language = {English},
 doi = {10.1080/10586458.2017.1368050},
 zbMATH = {7068033},
 Zbl = {1490.06002}
}

@article{wi2,
 author = {Sah, Ashwin},
 title = {Improving the {{\(\frac{1}{3}\)}}-{{\(\frac{2}{3}\)}} conjecture for width two posets},
 fjournal = {Combinatorica},
 journal = {Combinatorica},
 issn = {0209-9683},
 volume = {41},
 number = {1},
 pages = {99--126},
 year = {2021},
 language = {English},
 doi = {10.1007/s00493-020-4091-3},
 zbMATH = {7364752},
 Zbl = {1474.06006}
}

@misc{finite,
  title={A finite roadmap to the $\frac{1}{3}$--$\frac{2}{3}$ Conjecture},
  author={{Swee Hong Chan}},
  key={hexagon:2612.01981v3},
  howpublished={Hexagon preprint hexagon:2612.01981v3},
  year={2026},
  note={Contributor credit: Swee Hong Chan. Text origin: A mix of human-written and AI-generated. Some parts of this contribution, but not all, have been checked and understood by a human. Declared AI tools: OpenAI ChatGPT 6.2 Astra, 6.3 Astra},
  url={https://hexagonmath.org/2612.01981v3}
}

@misc{early,
  title={The 1/3--2/3 conjecture by early prefixes and conditional insertion},
  author={{Steven Heilman}},
  key={hexagon:2612.02085v2},
  howpublished={Hexagon preprint hexagon:2612.02085v2},
  year={2026},
  note={Contributor credit: Steven Heilman. Text origin: Primarily AI-generated. None of this contribution has been checked and understood by any human. Declared AI tools: OpenAI ChatGPT 6.3},
  url={https://hexagonmath.org/2612.02085v2}
}

@misc{barrier,
      title={Breaking the Infinite Barrier in the $\frac{1}{3}$--$\frac{2}{3}$ Conjecture}, 
      author={Max Aires and Swee Hong Chan and Igor Pak and Greta Panova},
      year={2026},
      eprint={2609.30888},
      archivePrefix={arXiv},
      primaryClass={math.CO},
      url={https://arxiv.org/abs/2609.30888}, 
}

@misc{verification,
  title={A formal verification of the $1/3$--$2/3$ Conjecture and the Brightwell--Sah Conjecture},
  author={{Max Aires} and {Minhao Bai} and {Swee Hong Chan} and {Steven Heilman}},
  key={hexagon:2612.03278v1},
  howpublished={Hexagon preprint hexagon:2612.03278v1},
  year={2026},
  note={Contributor credit: Max Aires; Minhao Bai; Swee Hong Chan; Steven Heilman. Text origin: A mix of human-written and AI-generated. Some parts of this contribution, but not all, have been checked and understood by a human. Declared AI tools: OpenAI ChatGPT 6.2 Astra, 6.3 Astra},
  url={https://hexagonmath.org/2612.03278v1}
}

@misc{large,
      title={Balancing Extensions in Posets of Large Width}, 
      author={Max Aires and Jeff Kahn},
      year={2025},
      eprint={2509.11549},
      archivePrefix={arXiv},
      primaryClass={math.CO},
      url={https://arxiv.org/abs/2509.11549}, 
}

@misc{cycles,
      title={Balance Constants, Majority Cycles, and the Gold Partition Conjecture through Fourteen Elements}, 
      author={Anish Gupta},
      year={2026},
      eprint={2607.23926},
      archivePrefix={arXiv},
      primaryClass={math.CO},
      url={https://arxiv.org/abs/2607.23926}, 
}

@misc{small,
  author = {Neil Xu},
  title  = {Small Balance Constants for Width-Two Posets},
  year   = {2026},
  note   = {Preprint, https://github.com/neardws/one-third-two-thirds}
}

\end{document}